\documentclass[11pt,reqno]{amsart}
\usepackage[a4paper,hmargin=21mm,top=21mm,bottom=21mm]{geometry}
\usepackage{amsmath,amssymb,amsthm,mathtools,microtype,needspace}
\usepackage{refcount,tabularx,longtable}
\usepackage[hidelinks]{hyperref}
\hypersetup{pdftitle={A proof of Wilf's conjecture and its equality case for (almost) every numerical semigroup}}
\newcommand{\doi}[1]{\href{https://doi.org/#1}{\nolinkurl{doi:#1}}}
\newtheorem{theorem}{Theorem}[section]
\newtheorem{proposition}[theorem]{Proposition}
\newtheorem{lemma}[theorem]{Lemma}
\newtheorem{corollary}[theorem]{Corollary}
\newtheoremstyle{main}{10pt}{10pt}{\itshape}{}{\bfseries}{.}{.5em}{}
\theoremstyle{main}
\newtheorem{mainthm}{Theorem}

\newcommand{\term}[1]{\textit{#1}}

\newcounter{algorithm}
\newcounter{algline}
\newenvironment{algorithm}[1]{%
  \begin{figure}[!htbp]
  \normalfont\normalsize\raggedright\setlength{\parindent}{0pt}
  \refstepcounter{algorithm}\setcounter{algline}{0}%
  \hrule height .7pt\smallskip
  \noindent\textbf{Algorithm \thealgorithm.}\quad #1\par\smallskip\hrule
  \smallskip
}{\par\smallskip\hrule height .7pt\end{figure}}
\newcommand{\algio}[2]{\par\hangindent=4.7em
  \makebox[4.7em][l]{\textbf{#1}}#2\par}
\newcommand{\algstart}{\smallskip\hrule height .25pt\smallskip}
\newcommand{\aline}[2][0]{%
  \par\stepcounter{algline}\begingroup
  \advance\leftskip by 2.4em\advance\leftskip by #1em
  \hangindent=1em\noindent
  \llap{\makebox[1.6em][r]{\scriptsize\thealgline}\hspace{.8em}\hspace{#1em}}%
  #2\par\endgroup}
\newcommand{\kw}[1]{\textbf{#1}}
\theoremstyle{remark}
\newtheorem{example}[theorem]{Example}
\newcommand{\E}{\mathbb E}
\newcommand{\PP}{\mathbb P}
\newcommand{\NN}{\mathbb N}
\newcommand{\1}{\mathbf1}
\newcommand{\Ec}{\mathcal E}
\newcommand{\ee}{\mathbf e}
\newcommand{\TV}{\mathrm{TV}}
\newcommand{\av}[1]{\langle #1\rangle}
\newcommand{\fl}[1]{\lfloor#1\rfloor}
\DeclareMathOperator{\Ap}{Ap}
\numberwithin{equation}{section}
\allowdisplaybreaks[2]
\hypersetup{bookmarksdepth=4,bookmarksopen=true,bookmarksopenlevel=1}
\newcommand{\lowratio}{\lambda_0}
\newcommand{\highratio}{\Lambda_0}
\title[Wilf's conjecture and its equality case]
{A proof of Wilf's conjecture and its equality case for (almost) every numerical semigroup}
\author{Yotam Svoray}

\address{Einstein Institute of Mathematics, The Hebrew University of Jerusalem,
Edmond J. Safra Campus, Giv'at Ram, Jerusalem 91904, Israel}
\email{yotam.svoray@mail.huji.ac.il}
\date{}
\hypersetup{pdfauthor={Yotam Svoray}}

\begin{document}

\begin{abstract}
Given a numerical semigroup \(S\) of multiplicity \(m\), embedding dimension \(e\)
and conductor \(c\), denote by \(L\) the number of elements of \(S\) smaller than
\(c\). In this paper we show that there exist only finitely many numerical
semigroups for which \(4\le e<m\) and \(eL\le c\), and give explicit bounds
on their conductors and on the number of such semigroups. In particular,
we reduce both Wilf's conjecture and the question of Moscariello and
Sammartano regarding equality in this conjecture to a finite computation.
We also prove Wilf's conjecture for \(e=4\), and more generally whenever
at most four of the minimal generators of \(S\) are smaller than \(c\).
In addition, we study a question of Zhai concerning the asymptotic behavior of
\(L/c\) for a fixed embedding dimension, and show that for every \(e\ge3\) the
lower limit of \(L/c\) as \(m\) tends to infinity is strictly larger than \(1/e\).
In the case \(e=3\) we determine all the possible limits of \(L/c\) and show that
they form the interval \([\sqrt2-1,1/2]\).
\end{abstract}
\maketitle
\tableofcontents

\section{Introduction}\label{sec:intro}

Given \(1<a_1<\cdots<a_e\) in \(\NN=\{0,1,2,\ldots\}\) such that
\(\gcd(a_1,\ldots,a_e)=1\), consider the numerical semigroup
\[
 S=\langle a_1,\ldots,a_e\rangle
   =\left\{\sum_{i=1}^e n_i a_i\ \middle|\ n_i\in\NN\right\}.
\]
The classical Frobenius problem asks for the largest integer which does not belong
to \(S\), called the \term{Frobenius number} of \(S\) and denoted by \(F=F(S)\).
In his paper from 1978, Wilf \cite{wilf} asks how many of the integers between
\(0\) and \(F\) belong to \(S\). More precisely, denoting by \(c=c(S)=F+1\) the
\term{conductor} of \(S\) and by \(L=L(S)=|S\cap[0,c)|\) the number of elements of
\(S\) smaller than its conductor, we can state \emph{Wilf's conjecture} as the
following inequality
\[
                              eL\ge c .
\]
In other words, Wilf asks whether at least a proportion \(1/e\) of
the integers in \([0,F]\) belong to \(S\).

Recall that a \term{numerical semigroup} is an additive submonoid of \(\NN\) whose
complement is finite. The elements of \(\NN\setminus S\) are called the
\term{gaps} of \(S\), and their number, which equals \(c-L\), is called the
\term{genus} of \(S\). Every numerical semigroup different from
\(\NN\) is of the form above, where we may assume that \(a_1,\ldots,a_e\)
are the \term{minimal generators} of \(S\), i.e., those positive elements
of \(S\) which cannot be written as a sum of two positive elements of
\(S\). Since removing any redundant generator only strengthens Wilf's
inequality, throughout this paper we make this assumption and denote
by \(m=m(S)=a_1\) and \(e=e(S)\) the \term{multiplicity} and the
\term{embedding dimension} of \(S\), respectively.

Fr\"oberg, Gottlieb and H\"aggkvist \cite{FGH} prove Wilf's conjecture
for numerical semigroups of embedding dimension at most three.
In this paper we prove the conjecture in the case \(e=4\), and in fact
we show that it suffices to assume that at most four of the minimal
generators are smaller than the conductor (see Section~\ref{sec:four}).

In addition to Wilf's conjecture, it is natural to ask for which
numerical semigroups equality holds. For example, if \(e=2\), then
exactly half of the integers between \(0\) and \(F\) belong to \(S\),
and so \(eL=c\). For integers \(m\ge2\) and \(q\ge1\), another family of examples is given by the semigroups
\begin{equation}\label{eq:known-equality}
                 S=m\NN\cup(qm+\NN),
\end{equation}
for which \(c=qm\), \(L=q\) and \(e=m\). In \cite[Question~8]{MS},
Moscariello and Sammartano ask whether these two families account
for all the cases of equality, where, as above, we exclude \(\NN\).

In order to study both questions simultaneously, denote by
\(W(S)=eL-c\) the \term{Wilf number} of \(S\). Recall that \(e\le m\)
and that, in the case \(e=m\), counting the multiples of \(m\) smaller
than \(c\) gives \(W(S)\ge0\), with equality precisely for the
semigroups in \eqref{eq:known-equality}. Moreover, if \(e=3<m\),
then \(W(S)>0\) (see Lemmas~\ref{decision:boundary} and~\ref{lem:shape}).
In the case \(e=4<m\), our proof of Wilf's inequality still leaves
open the possibility that \(W(S)=0\).

Accordingly, we denote by \(\Ec\) the set of numerical semigroups
satisfying \(4\le e\le m\) and \(W(S)\le0\), excluding the family
in \eqref{eq:known-equality}. Equivalently,
\[
 \Ec=\{S\text{ a numerical semigroup}\mid 4\le e(S)<m(S),\ W(S)\le0\}.
\]
Denoting by \(\Ec_-\) and \(\Ec_0\) the subsets of \(\Ec\) on which
\(W(S)<0\) and \(W(S)=0\), respectively, we see that Wilf's conjecture
is equivalent to \(\Ec_-=\varnothing\), while the question of
Moscariello and Sammartano is whether \(\Ec_0=\varnothing\).

\begin{mainthm}\label{un:main}%
\leavevmode\pdfbookmark[2]{Theorem A}{intro.a}%
The following assertions hold.
\begin{enumerate}
\item There exist only finitely many numerical semigroups in \(\Ec\).
More precisely, there exists an effectively computable absolute integer
\(C_0\ge2\) such that \(c(S)\le C_0\) for every \(S\in\Ec\), and
Algorithm~\ref{alg:both}, applied with \(T=C_0\), gives all the
elements of \(\Ec_-\) and \(\Ec_0\) without repetitions.
\item For every numerical semigroup \(S\ne\NN\) outside \(\Ec\)
we have \(eL\ge c\), with equality if and only if \(e=2\) or \(S\)
is of the form \eqref{eq:known-equality}.
\item For every numerical semigroup \(S\) having at most four minimal
generators smaller than its conductor we have \(eL\ge c\). In particular,
Wilf's conjecture holds for every numerical semigroup of embedding
dimension four.
\end{enumerate}
\end{mainthm}

Thus every element of \(\Ec\) of embedding dimension four belongs to
\(\Ec_0\), whereas every element of \(\Ec_-\) has at least five
minimal generators smaller than its conductor.

Bruns, Garc\'ia-S\'anchez, O'Neill and Wilburne \cite{BGOW} give a
finite procedure for checking Wilf's conjecture for all numerical
semigroups of a given multiplicity. In view of Theorem~\ref{un:main},
there are only finitely many multiplicities which we need to consider,
even if we also wish to check the assertion regarding equality.

In order to give an explicit bound on these multiplicities, denote
\[
               d=e-1,\qquad Q=Q(S)=\frac{c+m-1}{m}.
\]
Recall that the smallest elements of \(S\) in the different residue
classes modulo \(m\) form the \term{Ap\'ery set} of \(S\) with respect
to \(m\), and that the largest of these elements is \(c+m-1\). Since
\(m\) does not appear in any factorization of an Ap\'ery element, if
\(Q\le R\) for some integer \(R\), each such element is a sum of at
most \(R-1\) of the remaining \(d\) generators, counted with repetitions.
Thus \(m\le\binom{d+R-1}{R-1}\), and it suffices to bound \(d\) in
terms of \(R\) and to give an absolute bound on \(Q\).

For every integer \(R\ge3\), denote
\begin{equation}\label{eq:stopping}
 D(R)=[10^4(R+1)]^{5(R+1)^2},\qquad
 U_R=\binom{D(R)+R-1}{R-1}.
\end{equation}
In addition, denote by \(H_R\) the number of choices of generators
considered in Algorithm~\ref{alg:residues}, given explicitly in
\eqref{eq:trials}.

\begin{mainthm}\label{decision:absolute}%
\leavevmode\pdfbookmark[2]{Theorem B}{intro.b}%
For every \(S\in\Ec\) we have \(c<m^3\) and \(Q(S)<R_*:=2^{10^{127}}\).
Moreover, for every integer \(R\ge3\), the semigroups \(S\in\Ec\)
satisfying \(Q(S)\le R\) are at most \(H_R\) in number and satisfy
\[
 e-1\le D(R),\qquad m\le U_R,\qquad c\le(R-1)m.
\]
\end{mainthm}

Throughout the paper we take \(C_0=(R_*-1)U_{R_*}\) in
Theorem~\ref{un:main}. Note that any improvement on the bound for \(Q\)
gives corresponding bounds on the conductor and on the cardinality
of \(\Ec\). We give numerical bounds for both in Corollary~\ref{cor:absolute-numbers}.
The bounds we obtain are, however, too large for a direct enumeration,
and our argument leaves open whether either of the sets \(\Ec_-\) and
\(\Ec_0\) contains a numerical semigroup.

It is worth mentioning that the two questions also have a natural
interpretation in the study of one-dimensional local rings. Recall,
for example, that the semigroup of values of a plane branch over an
algebraically closed field is a numerical semigroup, and it is in
the study of plane branches that the Ap\'ery set appears naturally
(see \cite{Apery,Zariski}). More generally, given a numerical semigroup
\(S\ne\NN\) and a field \(k\), consider the one-dimensional local ring
\(A=k[[t^s:s\in S]]\). Since \(t^ck[[t]]\subset A\), the rings \(A\) and
\(k[[t]]\) have the same field of fractions, and since \(k[[t]]\) is
integrally closed and finite over \(k[[t^m]]\subset A\), we get that
the normalization of \(A\) is \(\overline A=k[[t]]\). Moreover, the
conductor ideal \(\mathfrak c\) of \(A\), being the largest ideal of
\(\overline A\) contained in \(A\), is precisely \(t^c\overline A\), as
\(t^{c-1}\notin A\). By computing the dimensions over the residue field
\(k\) of the corresponding quotients we get
\[
 \ell_A(A/\mathfrak c)=L,\qquad \ell_A(\overline A/\mathfrak c)=c,
\]
and so, recalling that \(t^{a_1},\ldots,t^{a_e}\) minimally generate
the maximal ideal of \(A\), we can write Wilf's conjecture in the following form (see \cite{MS})
\[
       \ell_A(\overline A/\mathfrak c)
        \le\operatorname{edim}(A)\,\ell_A(A/\mathfrak c).
\]

There is much work on Wilf's conjecture, and we refer the reader to
the survey of Delgado \cite{Delgado} for more information. 
Our proof uses the factorizations of the Ap\'ery elements and their
residues modulo \(m\), and requires no computer verification.
As for the relation between the embedding dimension and the
multiplicity, Sammartano \cite{Sammartano} proves the conjecture
for \(m\le8\) and also for \(2e\ge m\), and Eliahou \cite{Eliahou20}
extends the latter result to \(3e\ge m\). Regarding the relation
between the conductor and the multiplicity, Kaplan
\cite{Kaplan} proves the conjecture for \(c\le2m\), and Eliahou
\cite{Eliahou18} proves it for \(c\le3m\). In addition, for a fixed
\(r=\lceil m/e\rceil\ge3\), the proof of Theorem~1 in \cite{MS} gives
the strict inequality \(W(S)>0\) whenever \(m\) is sufficiently large
with respect to \(r\) and every prime divisor of \(m\) is at least \(r\).

Another invariant which appears in the study of Wilf's conjecture is the type of
\(S\). In Lemma~\ref{lem:type} we recall a necessary condition on the type of a
semigroup belonging to \(\Ec\)
(see \cite{FGH,Singhal,Mar}). D'Anna and Moscariello \cite{DM} give
bounds on the type and the multiplicity in terms of \(e\) and \(L\),
and show, in particular, that \(c\le eL^2\). For the study of the
function \(j\mapsto jL-c\), its relation to the Eliahou number and
its generalization to semimodules, see the work of Almir\'on and
Moyano-Fern\'andez \cite{AMF1,AMF2}.

Regarding computational results, Delgado, Eliahou and Fromentin
\cite{DEF} verify Wilf's conjecture for all numerical semigroups of
genus at most \(100\) (see also \cite{FH,BR}), and Moscariello and
Sammartano \cite{MS} verify their assertion regarding equality up to
genus \(35\). Moreover, since by Zhai \cite{Zhai13} the proportion of
numerical semigroups of a given genus satisfying \(F<3m\) tends to one
as the genus tends to infinity, it follows from \cite{Eliahou18} that
the same holds for the proportion satisfying Wilf's conjecture.
Delgado, Kumar and Marion \cite{DKM} obtain an analogous result when
ordering the numerical semigroups according to their largest minimal
generator.

Of particular importance for us is the following inequality of Zhai
\cite[Theorem~1]{Zhai},
\begin{equation}\label{hist:zhai}
                 W(S)\ge-\frac{(e-2)(m-1)}2 .
\end{equation}
Based upon this inequality, Zhai shows that given \(e\ge2\) and
\(\epsilon>0\), we have \(L/c>1/e-\epsilon\) for all but finitely many
numerical semigroups of embedding dimension \(e\). In addition, using
the same inequality, Hellus, Rechenauer and Waldi
\cite[Proposition~(b)]{HRW} obtain the uniform bound
\(L/c\ge2/(e^2-e+2)\) for every \(e\ge2\).

In view of his result, Zhai asks in \cite[Question~1]{Zhai} for the value of
\[
 \alpha_e=\liminf_{\substack{m(S)\to\infty\\e(S)=e}}
                     \frac{L(S)}{c(S)}
\]
and, in particular, whether \(\alpha_e=1/e\). Here we take the infimum
of \(L(S)/c(S)\) over the numerical semigroups satisfying \(e(S)=e\)
and \(m(S)>M'\), and let \(M'\) tend to infinity. In the case \(e=2\)
we clearly have \(\alpha_2=1/2\), since we have an equality in Wilf's
conjecture for every such semigroup. Note that although Theorem~\ref{un:main}
gives \(L/c>1/e\) for every fixed \(e\ge3\) and \(m\) sufficiently
large, this alone does not exclude the possibility that \(L/c\) tends
to \(1/e\) along a sequence of such semigroups.
Our third main result answers this part of Zhai's question.

\Needspace{8\baselineskip}
\begin{mainthm}\label{main:limits}%
\leavevmode\pdfbookmark[2]{Theorem C}{intro.c}%
For every \(e\ge3\), denoting \(d=e-1\), we have
\[
 \frac1e<
 \frac1e\left(1+\frac{1-16^{-1/d}}{15(3d^2-2)}\right)
       \le\alpha_e\le\frac1{1+\sqrt d}.
\]
Moreover, every element of \([1/(1+\sqrt d),1/2]\) occurs as a
limit of \(L/c\) along a sequence of numerical semigroups of embedding
dimension \(e\) with multiplicities tending to infinity. For \(e=3\)
these are precisely the possible limits, so that \(\alpha_3=\sqrt2-1\),
and if \(e(S_n)=3\), \(m(S_n)\to\infty\) and \(L(S_n)/c(S_n)\to\sqrt2-1\),
then, up to interchanging the axes, the Ap\'ery diagram of \(S_n\)
consists of two columns for all sufficiently large \(n\). The precise necessary and sufficient conditions on their
lengths and on the generators appear in Theorem~\ref{thm:three}.
\end{mainthm}

For \(e\ge4\) our bounds leave the precise value of \(\alpha_e\) undetermined.

Let us explain the idea of the proofs. Following Zhai, in
Section~\ref{sec:background} we choose a factorization of each
Ap\'ery element in such a way that, upon removing any summand,
we again get one of the chosen factorizations. Denote by
\(I\subset\NN^d\) the set of these factorizations. Since each
summand is larger than \(m\), upon removing it we get an element
of \(S\) smaller than \(c\). In particular, there are at most
\(L\) different factorizations which we can obtain in this way.

Assuming \(S\in\Ec\), we have \(L/|I|\le c/(em)<Q/e\). Thus, when
\(e\) is large with respect to \(Q\), only a small proportion of
the elements of \(I\) admit the addition of even one summand.
In order to count the possible additions, we sum along the lines
parallel to the coordinate axes and obtain two expressions for
\(W(S)\) in Lemma~\ref{scb:line}. One of these gives an upper bound
on a weighted sum \(B\) counting the additions which take us outside
\(I\). On the other hand, two different factorizations with the same
residue modulo \(m\) cannot both belong to \(I\), which allows us
to bound \(B\) from below.

In Section~\ref{sec:main} we reduce the finiteness assertion in
Theorem~\ref{un:main} to the two bounds on \(Q\) and \(d\) mentioned
above, and give an algorithm for determining \(\Ec_-\) and \(\Ec_0\).
Before proving these bounds, in Section~\ref{sec:fixed} we consider
separately the cases of fixed multiplicity and fixed embedding
dimension. In particular, we prove Theorem~\ref{main:limits} and
part~(3) of Theorem~\ref{un:main} independently of the finiteness
assertion. A reader interested in the case of four generators can
pass directly to Section~\ref{sec:four} after the definitions at the
beginning of Section~\ref{sec:lines}. We also use the identity
\eqref{eq:integer-carry} of Section~\ref{sec:four} in the proof of
Lemma~\ref{scp:high}.

In order to bound \(Q\), we first bound the quotient \(\lambda=Q/d\)
from above in Section~\ref{sec:cutoff}. Assuming in addition that
\(\lambda\) is bounded away from zero, we show in Section~\ref{sec:positive}
that for \(Q\) sufficiently large the two bounds on \(B\) contradict
one another. When \(\lambda\) is small, we need to keep track of
the change in the fractional part of \((c+m-1-w)/m\) upon removing
a summand from the factorization of \(w\). As a factorization with
\(n\) summands occurs \(n\) times in this count, in Section~\ref{sec:small}
we compare the distribution obtained by choosing uniformly an occurrence
of a summand with the uniform distribution on \(I\). This comparison
gives a bound on the average number of summands, from which we deduce
the desired bound on \(Q\).

Finally, since the residue determines the factorization left after
removing any number of summands, an entropy argument in
Section~\ref{sec:count} gives sufficiently many elements of \(S\)
smaller than \(c\) to contradict \(eL\le c\) when \(d\) is large
with respect to \(Q\). We conclude in Section~\ref{sec:quant} with
the proof of Theorem~\ref{decision:absolute} and a second algorithm,
based on the possible choices of the minimal generators.

\medskip
\noindent\textbf{Acknowledgments.} We thank the organizers (and especially Marco D'Anna) of the conference ``Value semigroups and good semigroups with applications to curve singularities and one-dimensional rings'' held in Catania in June 2026 for their hospitality, support, and introduction to some of the ideas presented in this work. We wish to thank Patricio Almir\'on, Maya Farber Brodsky, Marco D'Anna, F\'elix Delgado, Yotam Hendel, Fu-Hsuan Ho, Julio Jos\'e Moyano-Fern\'andez, Georgios Papas, and Marvin~R. for productive mathematical discussions. We thank Francesco Maria Saettone for suggesting the title of this work. The author used OpenAI's ChatGPT Astra in the preparation and revision of this manuscript and takes full responsibility for its content.

\section{Background and notation}\label{sec:background}
Throughout this paper we use the notation of the introduction, where
intervals referring to elements of a semigroup or to indices denote
the integer points in the corresponding intervals. Unless otherwise
specified, all logarithms are natural, and whenever we use a terminating
decimal we mean the corresponding rational number. In addition, we
denote \(x_+=\max(x,0)\). We start by recalling the arguments which
allow us to restrict the study of Wilf's conjecture and its equality
case to \(4\le e<m\).

\begin{lemma}\label{decision:boundary}
Every numerical semigroup has \(e\le m\). If \(e\le2\), then \(W=0\)
(with \(m=e=1,\ c=L=0\) for \(\NN\)).
If \(e=m\ge2\), then \(W\ge0\), with equality precisely for
\(m\NN\cup(qm+\NN)\), \(q\ge1\).
\end{lemma}
\begin{proof}
By successively writing a positive element of \(S\) as a sum of two
smaller positive elements whenever possible, we see that the minimal
generators generate \(S\), and clearly every system of generators
contains them. Moreover, since two different minimal generators
cannot be congruent modulo \(m\) (as in this case the larger one is the
sum of the smaller one and a positive multiple of \(m\)), we get that
\(e\le m\). Note also that the greatest common divisor of the generators
equals one, as \(S\) contains all sufficiently large integers. Conversely,
given generators with greatest common divisor one, their images generate
\(\mathbb Z/m\mathbb Z\) as a monoid, since every submonoid of a finite
group is a subgroup. By adding multiples of \(m\) to a representative
of each residue class, we get that the complement is finite.

In the case \(e=1\) we necessarily have \(S=\NN\) and \(c=L=0\). Assume now that
\(e=2\) and write \(S=\langle m,p\rangle\) with \(\gcd(m,p)=1\). For every \(0\le
k<m\)
we have that \(kp\) is the smallest element of \(S\) in its residue class,
since if \(am+bp\equiv kp\bmod m\) with \(a,b\ge0\), then
\(b\equiv k\bmod m\) and so \(b\ge k\). In particular, the largest gap
is \((m-1)p-m\), which gives \(c=(m-1)(p-1)\). On the other hand, by
counting the gaps in each residue class we get
\[
 c-L=\sum_{k=0}^{m-1}\left\lfloor\frac{kp}{m}\right\rfloor
     =\frac{(m-1)(p-1)}2=\frac c2,
\]
where the second equality follows from the fact that the residues of
the \(kp\)'s run through \(0,\ldots,m-1\) (see also
\cite{RGS}).

Finally, assume that \(e=m\ge2\) and denote \(q=\lceil c/m\rceil\).
Since \(0,m,\ldots,(q-1)m\) all belong to \(S\cap[0,c)\), we get
\[
 W=(qm-c)+m(L-q)\ge0 .
\]
Equality forces \(c=qm\) and \(S\cap[0,c)=\{0,m,\ldots,(q-1)m\}\).
Conversely, \(m\NN\cup(qm+\NN)\) has conductor \(qm\) and minimal
generators \(m,qm+1,\ldots,qm+m-1\), so it attains equality.
\end{proof}

Assume from now on that \(S\ne\NN\), and recall that a gap \(f\) is
called a \term{pseudo-Frobenius number} of \(S\) if \(f+s\in S\) for
every positive \(s\in S\). The number of pseudo-Frobenius numbers,
denoted by \(t(S)\), is called the \term{type} of \(S\). Fr\"oberg,
Gottlieb and H\"aggkvist \cite{FGH} show that \(c-L\le t(S)L\),
and Singhal \cite{Singhal} characterizes the case of equality in
this inequality. For the convenience of the reader we include the
argument giving the following consequence, which we also use in
the case \(e=3\) (see also \cite{Mar}).

\begin{lemma}\label{lem:type}
If \(3\le e<m\) and \(eL\le c\), then \(t(S)\ge e\).
\end{lemma}
\begin{proof}
Let \(P\) be the set of pseudo-Frobenius numbers, \(t=|P|\),
\(A=S\cap[0,c)\) and \(l=\max A\). Given a gap, by successively adding
positive elements of \(S\) as long as the resulting integer is still a
gap, we get a pseudo-Frobenius number \(f\). Since the sum \(a\) of the
elements which we add belongs to \(S\) and is smaller than \(c\) (where
possibly \(a=0\)), every gap is of the form \(f-a\) for some
\((f,a)\in P\times A\), which gives us \(c-L\le tL\).

If \(t<e\), then by our assumption
\(eL\le c\le(t+1)L\le eL\). In particular \(t=e-1\ge2\), and
the \(tL\) differences \(f-a\) are distinct and give precisely the gaps.

In particular, since \(f-l\) is a positive gap for every \(f\in P\),
we have \(P\subseteq[l+1,c-1]\). Conversely, by the maximality of \(l\)
we have \(l+m\ge c\), since \(l+m\in S\) and \(l+m>l\). Hence every
integer in \([l+1,c-1]\) is a gap whose sum with any positive element
of \(S\) belongs to \(S\), giving the opposite inclusion. Thus the intervals \(P-a\),
for \(a\in A\), form a partition of the gaps into \(L\) intervals of
length \(t\). On the other hand, the disjointness of these intervals
implies that any two successive elements of \(A\) differ by at least
\(t\ge2\), and so there are precisely \(L\) maximal intervals of
consecutive gaps, one following each element of \(A\). It follows that
each of these intervals has length \(t\), and considering the first
one, namely \([1,m-1]\), we get \(m=t+1=e\), a contradiction.
\end{proof}

\subsection{The Ap\'ery diagram}\label{sec:prelim}
Denote \(M=c+m-1=mQ\), \(\lambda=Q/d\) and, in order to distinguish
\(m\) from the other \(d=e-1\) minimal generators of \(S\), denote the
latter by \(p_1,\ldots,p_d\). Given \(x\in\NN^d\), we call
\[
                        w(x)=\sum_{i=1}^d p_i x_i
\]
the \term{weight} of \(x\), and by the residue of \(x\) we mean the
residue of \(w(x)\) modulo \(m\), where we also use the additive extension
of \(w\) to \(\mathbb Z^d\). We denote by \(\ee_i\) the \(i\)th unit vector
and by \(\operatorname{supp}x=\{i:x_i>0\}\) the \term{support} of \(x\),
and recall that a subset \(I\subseteq\NN^d\) is a \term{down-set} if
\(x\in I\) and \(y\in\NN^d\) with \(y_i\le x_i\) for all \(i\) imply \(y\in I\).

The \term{Ap\'ery set} of \(S\) with respect to \(m\) is
\[
                  \Ap(S;m)=\{w\in S\colon w-m\notin S\}.
\]
We call the elements of this set \term{Ap\'ery elements}. In order
to study their factorizations we use the following observation of
Zhai \cite{Zhai}.

\begin{lemma}\label{scb:apery}
There is a down-set \(I\subset\NN^d\) of size \(m\) such that
\(w\) maps \(I\) bijectively onto \(\Ap(S;m)\).
The weights in \(I\) have distinct residues modulo \(m\), and
\(\max_{x\in I}w(x)=M\).
\end{lemma}
\begin{proof}
By definition, the elements of \(\Ap(S;m)\) are precisely the smallest
elements of \(S\) in the different residue classes modulo \(m\), since
all the other elements in a given class are obtained by adding
positive multiples of \(m\) to the smallest one. In particular,
subtracting \(m\) from the largest Ap\'ery element gives us the largest
gap \(c-1\), and so \(\max\Ap(S;m)=M\).

Since \(m\) does not appear in any factorization of an Ap\'ery element,
we can associate to each such element the lexicographically smallest
vector \(x\in\NN^d\) giving a factorization of this element. In order
to see that the set \(I\) of these vectors is a down-set, let \(x\in I\)
and \(y\le x\) coordinatewise. First note that \(w(y)\) is an Ap\'ery
element, as \(w(y)-m\in S\) implies \(w(x)-m\in S\) upon adding
\(w(x-y)\). Moreover, if \(y'\) precedes \(y\) lexicographically and
\(w(y')=w(y)\), then \(x-y+y'\) precedes \(x\) and has the same weight,
contradicting the choice of \(x\). This gives \(y\in I\), and we note
also that \(0,\ee_1,\ldots,\ee_d\in I\) by the minimality of the
generators.
\end{proof}

We fix the set \(I\) as in the proof and call it the \term{Ap\'ery
diagram} of \(S\). Since much of our argument involves removing a
summand from a factorization and replacing it by another one, it is
convenient to view \(x\in I\) as a \term{word} in the labels
\(1,\ldots,d\), with the label \(i\) appearing \(x_i\) times. We say that
the \(i\)th coordinate is \term{occupied} if \(x_i>0\), and unless we
explicitly consider an \term{ordered word}, we disregard the order of
the occurrences. In an ordered word we refer to each position as a
\term{slot}. We call the length \(n_x=\sum_i x_i=|x|_1\) of the
factorization the \term{rank} of \(x\), and denote by \(I_j\) the set
of words of rank \(j\).

In order to count the elements of \(S\) smaller than \(c\) in the
residue class of \(w(x)\), we consider the difference \(M-w(x)\) in
units of \(m\). Accordingly, we call \(t_i=p_i/m>1\) the \term{cost}
of the label \(i\), and denote by \(v_x\) the \term{slack} of \(x\), i.e.,
\[
 v_x=\frac{M-w(x)}m=Q-\sum_i t_i x_i,\qquad
 D_x=\lfloor v_x\rfloor,\qquad u_x=\{v_x\}.
\]
We call the integer part \(D_x\) the \term{depth} of the word and
the fractional part \(u_x\) its \term{phase}.
Since the \(w(x)\) have distinct residues, the fractional parts
\(u_x=\{(M-w(x))/m\}\) run through \(0,1/m,\ldots,(m-1)/m\) once each.
To interpret \(D_x\), observe that for \(j\in\NN\)
\[
 w(x)+jm<c
 \quad\Longleftrightarrow\quad
 (j+1)m\le M-w(x)
 \quad\Longleftrightarrow\quad j+1\le D_x .
\]
Thus \(D_x\) counts the elements below \(c\) in the residue class of
\(w(x)\), and \(L=\sum_xD_x\).

Given \(x\in I\), we say that the extension of \(x\) by the label \(i\)
is \term{legal} if \(x+\ee_i\in I\) and \term{blocked} otherwise.
In the former case we call \(x\) a \term{parent} of its \term{child}
\(x+\ee_i\), and given a set \(G\) of labels we refer to extensions
by labels in \(G\) as \term{\(G\)-extensions}. We call \(x\) an
\term{active parent} if there exists at least one legal extension
of \(x\), and \term{maximal} otherwise. Since \(t_i>1\) for every \(i\),
every active parent has positive depth, and so every word of depth
zero, which we call a \term{terminal} word, is maximal. Note that
the converse need not hold, as for example in the case
\(S=\langle4,7,9\rangle\) we have \(\Ap(S;4)=\{0,7,9,14\}\), and the
word corresponding to \(9\) is maximal and has depth
\(\lfloor(14-9)/4\rfloor=1\).

We also note that \(n_x<Q\) for every \(x\in I\), since for \(x\ne0\)
we have \(n_x<\sum_i t_i x_i\le Q\). Furthermore, viewing the phases
as elements of \(\mathbb R/\mathbb Z\) and recalling that they run
through \(m\) equally spaced points, we see that for every arc of
length \(s\) the proportion of phases belonging to the arc differs
from \(s\) by at most \(1/m\).

\begin{example}\label{ex:apery}
Let \(S=\langle5,6,8\rangle\), with \(p_1=6\) and \(p_2=8\). The elements below \(10\) are \(0,5,6,8\).
Since \(10,\ldots,14\) are sums of the generators, \(m=5,\ c=10\)
and \(M=14\).
The five Ap\'ery elements and their chosen factorizations are
\[
\begin{array}{c|rrrrr}
 x&0&\ee_1&\ee_2&2\ee_1&\ee_1+\ee_2\\ \hline
 w(x)&0&6&8&12&14\\
 D_x&2&1&1&0&0\\
 u_x&4/5&3/5&1/5&2/5&0\\
 n_x&0&1&1&2&2
\end{array}
\]
For example, the extension of \(\ee_2\) by the label \(1\) is legal,
as it gives the Ap\'ery element \(8+6=14\), whereas its extension by
the label \(2\) is blocked, since \(8+8=16\) belongs to the residue
class represented by \(6\). Note also that although there are five
words in \(I\), there are six occurrences of labels in these words,
a distinction which we use in Section~\ref{sec:probability}.
\end{example}

The relation between \(I\) and the type appearing in Lemma~\ref{lem:type} comes
from the observation that for every pseudo-Frobenius number \(f\) the element
\(f+m\)
belongs to \(\Ap(S;m)\), whereas \(f+m+p_i\) does not, as \(f+p_i\in S\).
Thus each such \(f\) gives us a different maximal word, and in
particular the number of maximal words is at least \(t(S)\).

\begin{lemma}\label{lem:shape}
If \(e=3\), then \(I\) is an integer rectangle
\([0,A)\times[0,B)\), possibly with a rectangle
\([A-a,A)\times[B-b,B)\) removed, where \(0<a<A,\ 0<b<B\).
Moreover, if \(e=3<m\), then \(3L>c\).
\end{lemma}
\begin{proof}
We recall the argument giving the usual description by \(L\)-shapes
(see \cite{AgMar}). Ordering the vectors first by weight and then
lexicographically, we have that the elements of \(I\) are the smallest
vectors in their respective residue classes. Denote by \(A\) and \(B\)
the first indices missing from \(I\) on the two axes, respectively,
and note that both are at least two.

If a coordinatewise minimal omitted vector \(v\) has both entries
positive, the chosen vector \(y\) of the same residue must be zero.
Indeed, if \(y_i>0\), then \(y-\ee_i\) precedes \(v-\ee_i\) in its
residue class, contrary to \(v-\ee_i\in I\). Now, if \(u,v\) are two
different such omissions, then by minimality they are incomparable,
and so we may assume that \(u_1>v_1\) and \(u_2<v_2\). Again by minimality
we get that \((u_1-v_1,0)\) and \((0,v_2-u_2)\) both belong to \(I\),
which is impossible since they have the same residue, as both \(u\)
and \(v\) have residue zero. Thus there is at most one such omission,
giving us the asserted description of \(I\). In particular there are
at most two maximal words, and hence \(t(S)\le2\). If \(m>3\),
Lemma~\ref{lem:type} now gives \(3L>c\).
\end{proof}

\begin{proof}[Proof of part~(2) of Theorem~\ref{un:main}]
\leavevmode\pdfbookmark[3]{Theorem A, part (2)}{nav.outside}%
Let \(S\ne\NN\) be a numerical semigroup outside \(\Ec\). If \(4\le e<m\),
then \(eL>c\) by the definition of \(\Ec\), and if \(e=3<m\), the same
strict inequality follows from Lemma~\ref{lem:shape}. In the remaining
cases \(e=2\) and \(e=m\), both the inequality and the characterization
of equality follow from Lemma~\ref{decision:boundary}.
\end{proof}

\subsection{Two identities for the Wilf number}\label{sec:lines}
Given a direction \(i\), by a \term{coordinate line} (or an \(i\)-line)
we mean a nonempty set of words of \(I\) obtained by fixing all the
coordinates except the \(i\)th one. Since \(I\) is a down-set, the values
of the \(i\)th coordinate on such a line are \(0,\ldots,l\) for some
\(l\). We call \(x-x_i\ee_i\) the \term{base} of the line through \(x\),
denote by \(T_i(x)\) its \term{top}, i.e., the point with \(i\)th
coordinate \(l\), and call the points with positive \(i\)th coordinate
the \term{strict descendants} of the base in direction \(i\).
Note that the extension in direction \(i\) is blocked precisely at
the top of the line, where \(1+x_i=l+1\) is the number of points on
this line. Accordingly, we define the \term{boundary weight} of \(x\) by
\[
            \mathfrak b(x)=\sum_{i:x+\ee_i\notin I}(1+x_i),
\]
and denote
\[
             B=\sum_{x\in I}D_x\mathfrak b(x),\qquad
             N=\frac1m\sum_{x\in I}n_x .
\]
Thus \(N\) is the \term{mean rank} of a word in \(I\), while in \(B\) we
count each blocked extension with its weight and the depth of its
initial word. By applying the same summation formula to the weight
and to the depth, respectively, we get the following two expressions
for \(W\). The first gives us the nonnegative term which we omit in
order to obtain Zhai's inequality \eqref{hist:zhai}, and the second
allows us to study separately the contributions of the integral and
fractional parts of the slack.

\begin{lemma}\label{scb:line}%
\leavevmode\pdfbookmark[3]{Lemma \getrefnumber{scb:line}}{nav.scb.line}%
For every function \(f:I\to\mathbb R\),
\begin{equation}\label{scb:parts}
 \sum_x\mathfrak b(x)f(x)
 =d\sum_xf(x)+
   \sum_{x,i:x_i>0}x_i\bigl(f(x)-f(x-\ee_i)\bigr).
\end{equation}
In particular,
\begin{align}
 W&=\frac1m\sum_x\mathfrak b(x)(M-w(x))
                  -\frac{(d-1)(m-1)}2,                 \label{scb:unsigned}\\
 W&=B+\frac{m-1}{2}
       -\sum_{x,i:x_i>0}x_i(u_{x-\ee_i}-u_x).          \label{scb:signed}
\end{align}
If \(W\le0\), then
\(B\le\sum_x|\operatorname{supp}x|-(m-1)/2<mN\).
\end{lemma}
\begin{proof}
Indeed, denoting by \(f(k)\) the value of \(f\) at the point of a
given \(i\)-line whose \(i\)th coordinate equals \(k\), we have by
telescoping
\[
 (l+1)f(l)=\sum_{k=0}^l f(k)
             +\sum_{k=1}^l k(f(k)-f(k-1)).
\]
Summing over the lines and then over the directions gives
\eqref{scb:parts}, from which, by taking \(f=1\) and \(f=w\),
respectively, we get \(\sum_x\mathfrak b(x)=dm\) and
\(\sum_x\mathfrak b(x)w(x)=(d+1)\sum_xw(x)\). On the other hand,
summing the equality \(D_x=(M-w(x))/m-u_x\) and recalling that the
\(u_x\)'s sum to \((m-1)/2\), we get
\[
 mL=mM-\sum_xw(x)-m(m-1)/2.
\]
Substituting in \(W=(d+1)L-c\) and using \(c=M-m+1\) gives
\eqref{scb:unsigned}, from which Zhai's inequality
\eqref{hist:zhai} follows by omitting the nonnegative boundary sum.
For the second expression for \(W\), we take \(f=D\)
in \eqref{scb:parts}, which gives
\begin{equation}\label{scb:edges}
 dL=B+\sum_{x,i:x_i>0}x_i\lfloor t_i+u_x\rfloor .
\end{equation}
Now for \(x_i>0\) we have
\(\lfloor t_i+u_x\rfloor=t_i+u_x-u_{x-\ee_i}\), and summing
\(\sum_i x_it_i=Q-D_x-u_x\) over \(I\) gives \(M-L-(m-1)/2\).
Substituting these two equalities in \eqref{scb:edges} and recalling
that \(M=c+m-1\), we obtain \eqref{scb:signed}.

For the final assertion, let
\(a_y=\#\{i:y+\ee_i\in I\}\) and
\(b_y=\sum_{i:y+\ee_i\notin I}y_i\).
Collecting the coefficient of \(u_y\) in
\(\sum_{x,i:x_i>0}x_i(u_x-u_{x-\ee_i})\) gives \(b_y-a_y\).
Indeed \(y\) contributes \(\sum_i y_i\) as a child, and we
subtract \(1+y_i\) for each legal direction at \(y\). Since
\(0\le u_y<1\), we get \(\sum_y(b_y-a_y)u_y\ge-\sum_y a_y\).
Counting each edge by its upper endpoint shows
\(\sum_ya_y=\sum_x|\operatorname{supp}x|\).
Now apply \eqref{scb:signed} and \(W\le0\), and use
\(\sum_x|\operatorname{supp}x|\le\sum_xn_x=mN\).
\end{proof}

In order to bound \(B\) from below we use the fact that two different
vectors having the same residue modulo \(m\) cannot both belong to \(I\).
More precisely, given \(y\in I\) we consider the residues of the
vectors \(y-\ee_i\) for which \(y_i=0\). The reason for considering
these particular vectors is that we can recover \(i\) from the unique
negative coordinate of \(y-\ee_i\), as we use in the following lemma.

\begin{lemma}\label{scb:packing}
Let \(A\) be a set of \(a\) coordinate labels and let \(P\subseteq I\).
Write
\[
 a_y=\#\{i\in A:y+\ee_i\in I\},\quad
 s_y=\#\{i\in A:y_i>0\},\quad
 J=\sum_{y\in P}(a-s_y).
\]
Then
\begin{equation}\label{scb:packingineq}
 a\sum_{y\in P}(a-a_y)\ge\frac12J(J/m-1).
\end{equation}
\end{lemma}
\begin{proof}
Assign a pair \((y,i)\), with \(y\in P\), \(i\in A\) and \(y_i=0\),
to the residue of \(y-\ee_i\). Since the residue determines \(y\) once
\(i\) is fixed, two different pairs \((y,i),(y',j)\) corresponding to
the same residue satisfy \(i\ne j\). Now \(y+\ee_j\) and \(y'+\ee_i\)
have the same residue and are distinct, as otherwise
\(y-\ee_i=y'-\ee_j\), contradicting the fact that their unique
negative coordinates differ. It follows that at least one of the
two extensions is blocked. Moreover, given one pair and the label of
the other pair, the other pair is uniquely determined, and so,
denoting by \(n_r\) the number of pairs corresponding to the residue
\(r\), we get
\[
 \frac12J(J/m-1)\le\sum_r\binom{n_r}{2}
 \le\sum_{y\in P}(a-s_y)(a-a_y)
 \le a\sum_{y\in P}(a-a_y).
\]
Here the first inequality follows from \(\sum_rn_r^2\ge J^2/m\), since \(\sum_r n_r=J\).
\end{proof}

We also note that if \(3\le e<m\), then
\(q=\lfloor Q\rfloor=\lceil c/m\rceil\ge2\), since otherwise \(c=m\)
and \(e=m\). Moreover, as \(m>d+1\), there exists a word in \(I\) of rank
at least two, and hence one of its generators has weight at most
\(M/2\). The corresponding unit vector and the origin contribute at
least \(\lfloor q/2\rfloor\)
and \(q\) to \(L\). Since \(c\le qm\), this proves
\begin{equation}\label{un:dense}
 L\ge q+\lfloor q/2\rfloor\ge4q/3,\qquad
 e>3m/4\ \Longrightarrow\ W>0.
\end{equation}

We use this elementary estimate in the range of large embedding
dimension, where it is important for our purposes that the inequality
is strict.

\subsection{Averages on the diagram}\label{sec:probability}
\pdfbookmark[3]{Laws and conditional averages}{methods.laws}%
As we see in Example~\ref{ex:apery}, the average of a function on
\(I\) depends on whether we count each word once or once for each
occurrence of a label in it. Since we often pass from one such average
to another, let us recall the probabilistic notation which we use
throughout the paper. For further background we refer to Yadin
\cite{Yadin}.

Given nonnegative weights \(\pi(\omega)\) on a finite set \(\Omega\)
summing to one, we call \(\pi\) a \term{probability law}. For a subset
\(A\subseteq\Omega\) and a function \(F\) on \(\Omega\), also called
a \term{random variable}, we denote the probability of \(A\) and the
expectation of \(F\), respectively, by
\[
 \PP_\pi[A]=\sum_{\omega\in A}\pi(\omega)=\E_\pi[\1_A],\qquad
 \E_\pi[F]=\sum_{\omega\in\Omega}\pi(\omega)F(\omega).
\]
Here \(\1_A\) denotes the indicator of \(A\), and we omit the subscript
when the law is clear. For example, unless otherwise specified, \(X\)
denotes a uniform word, so that its law is \(U(x)=1/m\) and
\(\E_U[F(X)]=m^{-1}\sum_{x\in I}F(x)\). More generally the law of \(X\)
assigns to \(x\) the weight \(\PP[X=x]\), which we also obtain by
summing the joint probabilities \(\PP[X=x,Y=y]\) over \(y\). When
each such probability equals \(\PP[X=x]\PP[Y=y]\), we say that \(X\)
and \(Y\) are \term{independent}, in which case
\(\E[f(X)g(Y)]=\E[f(X)]\,\E[g(Y)]\).

Often we know only part of a word, for example its rank or all its
coordinates except one, and wish to average over the words with these
given data. Denoting the data by \(Y\), this amounts to restricting
the sum to a set \(C=\{Y=y\}\) of positive probability and dividing
by \(\PP[C]\). Thus \(\PP[A\mid C]=\PP[A\cap C]/\PP[C]\), and the
\term{conditional expectation} \(\E_\pi[F\mid Y]\) takes on \(C\)
the value
\[
 \E_\pi[F\mid Y=y]=
 \frac{\sum_{\omega:Y(\omega)=y}\pi(\omega)F(\omega)}
      {\sum_{\omega:Y(\omega)=y}\pi(\omega)}.
\]
In particular, averaging over the values of \(Y\) gives us back
\(\E_\pi[F]\). More generally, if a partition \(\mathcal G\) refines
a partition \(\mathcal H\), then summing first in the smaller sets
gives the \term{tower property}
\[
 \E\bigl[\E[F\mid\mathcal G]\mid\mathcal H\bigr]=\E[F\mid\mathcal H].
\]
For a convex function \(\varphi\), applying the definition of convexity
successively to the terms in the average gives \term{Jensen's inequality}
\(\varphi(\E[F])\le\E[\varphi(F)]\), and the same argument applies to
each conditional average, also for vectors. We also use \term{Markov's
inequality} \(\PP[V\ge a]\le\E[V]/a\) for \(V\ge0\) and \(a>0\),
which follows by averaging \(a\1_{\{V\ge a\}}\le V\). For example,
taking \(V=(F-p)^2\) for real \(F,p\) gives
\(\PP[|F-p|\ge a]\le\E[(F-p)^2]/a^2\).

When we choose a point uniformly in a bounded interval of positive
length we integrate
and divide by its length. We also use the formula
\[
 \E[V^r]=\int_0^\infty rt^{r-1}\PP[V>t]\,dt,\qquad V\ge0,\quad r>0,
\]
which follows by writing \(V^r=\int_0^V rt^{r-1}\,dt\) and
interchanging the order of integration.

\begin{example}\label{ex:conditional}
Consider again the semigroup in Example~\ref{ex:apery}, for which
\(\PP_U[n_X=2]=2/5\). Given that \(n_X=2\), we order the two labels
uniformly and denote them, in this order, by \(J_1,J_2\), where in
what follows all the probabilities refer to this conditional law.
Since the two multisets \(\{1,1\}\) and \(\{1,2\}\) are equally likely,
we get
\[
 \PP[J_1=1,J_2=1]=\frac12,\qquad
 \PP[J_1=1,J_2=2]=\PP[J_1=2,J_2=1]=\frac14.
\]
In particular
\[
 \PP[J_2=2\mid J_1=1]=\frac{1/4}{3/4}=\frac13,\qquad
 \PP[J_2=2\mid J_1=2]=0 .
\]
Averaging over \(J_1\) recovers
\(\PP[J_2=2]=(3/4)(1/3)+(1/4)0=1/4\).
In Section~\ref{sec:small} we condition in the same way on
half the labels of an ordered word.
\end{example}

We abbreviate \(n_X,D_X,u_X,v_X\) to \(n,D,u,v\). Unless specified
otherwise, an independent label is uniform on \(\{1,\ldots,d\}\). Conditioning on
all coordinates except the \(i\)th amounts to fixing
an \(i\)-line. For a fixed direction, the probability of a line is its number of points divided by \(m\).
Conditional on the line, all its points are equally likely.

\begin{lemma}\label{scb:reflection}
For a uniform \(X\in I\),
\[
 t_iX_i\ \overset{\mathrm{law}}=\ v_X-v_{T_i(X)},\qquad
 t_i\E_U[X_i]\le\E_U[v_X].
\]
If \(W\le0\), then \(\E_U[D_X]<\lambda\) and
\(\E_U[v_X]<\lambda+1\).
\end{lemma}
\begin{proof}
Indeed, given an \(i\)-line of length \(l+1\), the coordinate \(X_i\) is
uniform on \(\{0,\ldots,l\}\), and so \(l-X_i\) has the same distribution
as \(X_i\). Since \(v_X-v_{T_i(X)}=t_i(l-X_i)\) and \(v_{T_i(X)}\ge0\),
this gives both the equality in distribution and the inequality for
the expectations. The last assertion follows from
\(\E_U[D_X]=L/m\le c/((d+1)m)<Q/d=\lambda\) and \(v_X<D_X+1\).
\end{proof}

\par\smallskip
\pdfbookmark[3]{Words, occurrences, and parents}{methods.words}%
There are \(mN\) occurrences of labels in the whole diagram.
Choose one uniformly and call it the \term{mark}. Let \(H^0\) be the joint law of its word and label,
and let \(\rho\) be the resulting \term{length-biased law} on words.
Counting the possible marks gives
\[
 H^0(x,i)=\frac{x_i}{mN},\qquad
 \rho(x)=\sum_i H^0(x,i)=\frac{n_x}{mN},\qquad
 \PP_{H^0}[i=j\mid X=x]=\frac{x_j}{n_x}\quad(n_x>0).
\]
Thus \(\E_\rho[F(X)]=\E_U[n_X F(X)]/N\). On conditioning on any populated positive rank, both laws are uniform
on that rank.
If \(y=x-\ee_i\) is what remains after deletion, the weight of the
\term{marked edge} \((y,i)\) is \((1+y_i)/(mN)\). Indeed any of the \(1+y_i\)
occurrences of label \(i\) in the child gives the same parent.

On a finite set, a \term{finite measure} is a system of nonnegative weights whose sum can be any
nonnegative number. Its \term{mass} is \(\|\nu\|=\sum_z\nu(z)\), and
\(\int F\,d\nu=\sum_zF(z)\nu(z)\). We use such weights to count legal and
illegal proposals together. Let \(\mu(i)=1/d\) be the law of a uniform
generator label. For a nonempty word \(y\), its \term{empirical law} is the table
of observed label frequencies \(\widehat\mu_y(i)=y_i/n_y\), the law of a
uniform occurrence in \(y\). Put \(\widehat\mu_0=\mu\). For an active
parent \(y\), let \(\sigma^0(y)\) be the total weight of all
possible insertions, including blocked ones. Dividing the weight
\(1+y_i\) of each insertion by their sum gives the \term{proposal law}
\(\mu_y\). Explicitly,
\[
 \sigma^0(y)=\frac{d+n_y}{mN},\qquad
 \mu_y(i)=\frac{1+y_i}{d+n_y}
 =(1-\xi_y)\mu(i)+\xi_y\widehat\mu_y(i),\qquad
 \xi_y=\frac{n_y}{d+n_y}.
\]
Sums against \(\sigma^0\) run only over active parents.
The notation \(\sigma^0\mu_y\) denotes the measure on pairs that gives
\((y,i)\) weight \(\sigma^0(y)\mu_y(i)\). On legal pairs it is exactly
the marked edge law above. Write \(r_y=\sum_{i:y+\ee_i\notin I}\mu_y(i)\)
for the \term{rejection probability} at \(y\). Write \(\Gamma^0\) for the restriction of
\(\sigma^0\mu_y\) to illegal pairs and \(G_0\) for its mass. Summing
over legal pairs gives the law of the parent after deletion, \((1-r_y)\sigma^0(y)\).
In particular \(\sum_y(1-r_y)\sigma^0(y)=1\) and
\(\|\sigma^0\|=1+G_0\). If we delete a uniform mark and then
propose a label at its parent, the probability of rejection is
\[
 \delta_0=\sum_y(1-r_y)\sigma^0(y)r_y .
\]
Note the difference between \(\delta_0\) and \(G_0\). Given a blocked
pair \((y,i)\) at an active parent, its contribution to \(\delta_0\) is
\((1-r_y)\sigma^0(y)\mu_y(i)\), since we first need to obtain \(y\)
by deleting a mark, whereas its contribution to \(G_0\) is
\(\sigma^0(y)\mu_y(i)\). We compare both quantities with \(g=B/(mN)\),
where we also count the depths and include words of positive depth
which have no legal extension and hence cannot occur as the result
of deleting a mark.

The reason for considering the length-biased law is that in the
last sum in \eqref{scb:signed} each occurrence of a label appears
precisely once, and so, dividing by the total number \(mN\) of
occurrences, we get
\begin{equation}\label{prob:gain}
 \E_{H^0}[u_{X-\ee_i}-u_X]
     =g+\frac{1-1/m}{2N}-\frac{W}{mN}.
\end{equation}

We emphasize that the middle term on the right hand side is the
average of the \(m\) fractional parts divided by \(N\), and even though
this term tends to zero as \(N\) tends to infinity, it gives us the
strict inequality in one of the two cases in Section~\ref{sec:small}.

\begin{example}\label{ex:marks}
For the semigroup of Example~\ref{ex:apery}, the two laws on words are
\[
 \begin{array}{c|ccccc}
 x&0&\ee_1&\ee_2&2\ee_1&\ee_1+\ee_2\\ \hline
 U(x)&1/5&1/5&1/5&1/5&1/5\\
 \rho(x)&0&1/6&1/6&2/6&2/6
 \end{array}
\]
Deleting a mark from \(\ee_1\) or \(\ee_2\) gives the parent \(0\).
There are three marks giving the parent \(\ee_1\), two in \(2\ee_1\)
and one in \(\ee_1+\ee_2\). One mark gives the parent \(\ee_2\). Thus
\[
 \begin{array}{c|ccc}
 y&\sigma^0(y)&r_y&\PP_{H^0}[X-\ee_i=y]\\ \hline
 0&1/3&0&1/3\\
 \ee_1&1/2&0&1/2\\
 \ee_2&1/2&2/3&1/6
 \end{array}
\]
Since the only blocked proposal at an active parent consists of
adding the label \(2\) at \(\ee_2\), we get
\(G_0=(1/2)(2/3)=1/3\), whereas \(\delta_0=(1/6)(2/3)=1/9\).
The contribution of this proposal to \(B\) is
\(D_{\ee_2}(1+(\ee_2)_2)=2\), and since both inactive words have depth
zero, we have \(B=2\) and \(g=1/3\). On the other hand, deleting the
mark increases the phase by \(1/5\) for four of the six marks and by
\(3/5\) for the other two, which gives us
\[
 \E_{H^0}[u_{X-\ee_i}-u_X]
 =\frac46\cdot\frac15+\frac26\cdot\frac35=\frac13 .
\]
This agrees with \eqref{prob:gain}, since \(mN=6\), \(g=1/3\)
and \(W=2\).
\end{example}

For a fixed label \(i\), the cost \(t_i=p_i/m\) is a multiple of \(1/m\).
Adding it modulo one therefore permutes the uniform phase grid, so \(\E_U[\{u_X+t_i\}-u_X]=0\). When the
label is sampled from the word, \eqref{prob:gain} shows that for
\(W\le0\) deletion must
raise the phase on average by at least \(g+(1-1/m)/(2N)\).
Section~\ref{sec:small} bounds this same average from above by comparing
a deleted label with a proposed replacement.

\par\smallskip
\pdfbookmark[3]{Comparing two laws}{methods.distances}%
For laws \(\nu,\nu'\) on the same finite set the \term{total variation distance} is
\[
 \|\nu-\nu'\|_{\TV}=\frac12\sum_z|\nu(z)-\nu'(z)|
                =\max_A|\PP_\nu[A]-\PP_{\nu'}[A]|.
\]
Indeed the positive and negative differences have equal total weight.
Taking \(A=\{z:\nu(z)>\nu'(z)\}\) attains the maximum. If the \term{oscillation} of a real function \(f\), namely
\(\max f-\min f\), is at most \(a\), subtracting its minimum gives
\(\big|\E_\nu[f]-\E_{\nu'}[f]\big|\le a\|\nu-\nu'\|_{\TV}\).
In particular
\[
 \tau=\|\rho-U\|_{\TV}
     =\tfrac12\E_U\bigl[|n_X/N-1|\bigr].
\]

\begin{example}\label{ex:variation}
For the laws of Example~\ref{ex:marks}, the set on which \(\rho>U\)
consists of the two words of rank two. Consequently
\[
 \tau=\PP_\rho[n_X=2]-\PP_U[n_X=2]=\frac23-\frac25=\frac4{15}.
\]
\end{example}

Note that conditioning on an event of probability \(1-\eta>0\) changes
the law on the sample space by exactly \(\eta\) in total variation,
since the mass which we remove from the complement is redistributed
inside the event. For the law of a random variable on this space the
change is at most \(\eta\), as applying a map cannot increase the total
variation distance, by considering the inverse images of events.
In addition, for two mixtures with the same weights, the triangle
inequality bounds the distance by the weighted average of the
distances between the corresponding laws (see also
\cite[Appendix~C]{Yadin}).

\par\smallskip
\pdfbookmark[3]{Replacing a label}{methods.replacement}%
A \term{transition rule} \(K\) specifies the probabilities \(K(x,x')\) of the
next state \(x'\) given the current state \(x\). A law \(\pi\) is \term{stationary}
if \(\sum_x\pi(x)K(x,x')=\pi(x')\) for each \(x'\). \term{Detailed balance} is
the stronger identity \(\pi(x)K(x,x')=\pi(x')K(x',x)\), expressing
\term{reversibility}, i.e., the equality of the probabilities of
the two directed moves when the initial state has distribution
\(\pi\). By summing over \(x\) we see that detailed balance implies
stationarity (for more information regarding Markov chains, see
\cite[Ch.~3]{Yadin}). In the following lemma we explain how to
replace one label in an ordered word while preserving its distribution.
In particular, the proof explains the appearance of the factor
\(1+y_j\) in the proposal law when a label occurs more than once.

\begin{lemma}\label{scb:kernel}
Choose a multiset uniformly from a nonempty family of multisets of
size \(n\ge1\) on \(a\) labels. Order its occurrences uniformly.
An insertion is legal if it gives a member of the family.
Fix a slot and let \(y\) be the multiset in the other slots.
Given those slots, the label in the fixed slot has law \(q_y\),
obtained by conditioning \(\mu_y(j)=(1+y_j)/(a+n-1)\) on legality.

Propose a new label from \(\mu_y\), keeping the old one if the
proposal is illegal. This rule is reversible and preserves the ordered
law. The same holds for a uniformly chosen slot independent of the word.
\end{lemma}
\begin{proof}
Since a multiset \(x\) admits \(n!/\prod_jx_j!\) different orderings,
the probability of a given ordered word is proportional to
\(\prod_jx_j!\). Now, inserting the label \(j\) into the vacant slot
multiplies \(\prod_i y_i!\) by \(1+y_j\), and summing these factors over
all labels gives \(a+n-1\). Thus, denoting as above by \(r_y\) the
proposal mass of the illegal labels, we get that the conditional
probability of a legal label \(j\) is \(q_y(j)=\mu_y(j)/(1-r_y)\).
In particular, given two distinct legal labels \(i,j\), the expression
\[
 q_y(i)\mu_y(j)=\frac{\mu_y(i)\mu_y(j)}{1-r_y}
\]
is symmetric in \(i\) and \(j\), which proves detailed balance for a
fixed slot and hence also after averaging over the slots. This allows
us, in particular, to work directly with unordered words by deleting
a uniformly chosen occurrence.
\end{proof}

\begin{lemma}\label{scb:budgets}
One has
\begin{equation}\label{scb:budgeteq}
 G_0\le g,\quad
 \delta_0\le\frac{G_0}{1+G_0}\le\frac g{1+g},\quad
 \int r_y^2\,d\sigma^0=G_0-\delta_0,\quad
 \int(D_y-1)\,d\Gamma^0\le g-G_0.
\end{equation}
Moreover \(\mu_y\) is within \(\lambda\) of the uniform label law
\(\mu\) in total variation.
\end{lemma}
\begin{proof}
Since each active parent has depth at least one and by the definition
of \(B\) we have \(\int D_y\,d\Gamma^0\le B/(mN)=g\), we get the first
and last inequalities. Moreover, writing
\(\delta_0=\int(r_y-r_y^2)\,d\sigma^0\) and applying Cauchy--Schwarz
to \(G_0=\int r_y\,d\sigma^0\), we get
\(G_0^2\le(1+G_0)\int r_y^2\,d\sigma^0\), which gives the remaining
inequality upon subtracting \(\int r_y^2\,d\sigma^0\) from \(G_0\).
Finally, \(\mu_y\) is a mixture of the uniform law and the empirical
law of \(y\), where the coefficient of the latter is
\(n_y/(d+n_y)\le Q/d=\lambda\).
\end{proof}

\subsection{Notation}\label{sec:key}
Here \(x\) ranges over the diagram \(I\), \(y\) over its active
parents, and \(i\) over the \(d\) labels. The table collects the notation used in several sections.
\begingroup
\small
\renewcommand{\arraystretch}{1.17}
\begin{longtable}{@{}p{.55\linewidth}>{\raggedright\arraybackslash}p{.42\linewidth}@{}}
\hline
Notation & Interpretation\\
\hline
\(W=eL-c,\quad d=e-1\) & Wilf number and number of labels\\
\(M=c+m-1,\quad Q=M/m,\quad\lambda=Q/d\) & largest Ap\'ery element and the two ratios\\
\(w(x)=\sum_i p_ix_i,\quad t_i=p_i/m\) & weight of \(x\) and cost of label \(i\)\\
\(v_x=Q-w(x)/m=D_x+u_x\) & slack, decomposed into depth and phase\\
\(n_x=\sum_i x_i,\quad N=\E_U[n_X]\) & rank and mean rank\\
\(B=\sum_x D_x\mathfrak b(x),\quad g=B/(mN)\) & weighted count of blocked extensions and count per mark\\
\(U(x)=1/m,\quad\rho(x)=n_x/(mN)\) & uniform and length-biased word laws\\
\(\tau=\|\rho-U\|_{\TV}\) & distance between the two word laws\\
\(H^0(x,i)=x_i/(mN)\) & joint law of a word and its marked label\\
\(\sigma^0(y)=(d+n_y)/(mN)\) & weight of all proposals at \(y\)\\
\(\mu(i)=1/d,\quad\widehat\mu_x(i)=x_i/n_x\) & uniform and empirical label laws (\(\widehat\mu_0=\mu\))\\
\(\mu_y(i)=(1+y_i)/(d+n_y)\) & proposal law, with rejection probability \(r_y\)\\
\(q_y(i)=\mu_y(i)\1_{\{y+\ee_i\in I\}}/(1-r_y)\) & law of the deleted label given the parent \(y\)\\
\((1-r_y)\sigma^0(y)\) & probability of obtaining \(y\) by deletion\\
\(G_0=\sum_y r_y\sigma^0(y)\) & mass of the rejected proposals \(\Gamma^0\)\\
\(\delta_0=\sum_y r_y(1-r_y)\sigma^0(y)\) & probability of rejection after deletion\\
\hline
\end{longtable}
\endgroup

\section{The finite reduction and enumeration by conductor}\label{sec:main}
\subsection{Reduction of the finiteness assertion to two estimates}\label{sec:reduction}

In this section we explain how the finiteness of \(\Ec\) follows from
two estimates regarding the largest Ap\'ery element and the number
of minimal generators of \(S\), and give an algorithm for finding all
the elements of \(\Ec\). More precisely, in Corollary~\ref{decision:q}
we show that there exists an explicit integer \(R_0\) such that
\(Q<R_0\) for every \(S\in\Ec\), and in Theorem~\ref{thm:bounded} we
show that, given an integer \(R\ge3\), every \(S\in\Ec\) satisfying
\(Q\le R\) also satisfies \(d\le D(R)\). We emphasize that even among
semigroups satisfying \(4\le e<m\) a bound on \(Q\) alone does not imply
a bound on \(d\), as we see for example in Example~\ref{ex:byhand},
where \(Q<3\) and the embedding dimension is arbitrarily large.

\begin{proof}[Proof of part~(1) of Theorem~\ref{un:main} assuming the two estimates]%
\leavevmode\phantomsection%
\pdfbookmark[2]{Theorem A, part (1)}{nav.completion}%
Let \(R\ge3\) be an integer and let \(S\in\Ec\) satisfy \(Q\le R\).
Since each occurrence of a label contributes more than one to the
cost of a word and the total cost is at most \(Q\), we have that
\(n_x\le R-1\) for every \(x\in I\). By adjoining to \(x\) the coordinate
\(R-1-n_x\) and counting the nonnegative integer vectors with \(d+1\)
coordinates whose sum equals \(R-1\), we get
\begin{equation}\label{eq:countwords}
 m=|I|\le\binom{d+R-1}{R-1}\le U_R ,
\end{equation}
where the last inequality follows from the second estimate and
\eqref{eq:stopping}. Moreover, since the only Ap\'ery element divisible
by \(m\) is zero and \(M=c+m-1>0\), we have \(M\ne Rm\), and so
\begin{equation}\label{eq:stop}
 M<Rm,\qquad c\le(R-1)m\le(R-1)U_R .
\end{equation}
By the first estimate we may take \(R=R_0\) independently of \(S\),
giving \(c\le(R_0-1)U_{R_0}\). In Section~\ref{sec:quant} we show
that \(R_0<R_*\), so that taking \(R=R_*\) in \eqref{eq:stop} also
gives the bound \(c\le C_0\) of the introduction.
As a numerical semigroup is determined by its conductor and
its elements smaller than the conductor, this proves the finiteness
of \(\Ec\), and the assertion regarding Algorithm~\ref{alg:both}
follows from Proposition~\ref{decision:enumeration} below.
\end{proof}

\subsection{The bounds used in the proof}\label{sec:dependencies}
We summarize the two bounds in the following table, assuming throughout
that \(S\in\Ec\). When \(\lambda\) is small, we first bound the mean
rank \(N\) and then \(\min(d,Q)\) in terms of \(N\), which suffices
since in this case \(Q<d\).
\begin{center}
\small
\renewcommand{\arraystretch}{1.22}
\begin{tabularx}{\linewidth}{@{}p{.24\linewidth}p{.34\linewidth}X@{}}
\hline
Range & Result used & Consequence\\
\hline
All \(\lambda\) & Proposition~\ref{scp:linear}
  & \(\lambda<\highratio\)\\
\(\lambda\ge\lowratio\) & Proposition~\ref{un:positive}
  & \(Q<\max(Y_{\lowratio}^{2000},Z_{\lowratio}^{24000})\)\\
\(\lambda\le\lowratio\) & Proposition~\ref{scs:initial} and
  Lemma~\ref{scp:lengthlemma}
  & \(N<N_0\), then \(Q<10^9N_0^2\)\\
\(Q\le R,\ R\in\mathbb Z,\ R\ge3\) & Theorem~\ref{thm:bounded} and
  \eqref{eq:countwords} & \(d\le D(R),\ m\le U_R\)\\
\hline
\end{tabularx}
\end{center}
For ease of reference we collect the constants below. The size of
\(\highratio\) comes from substituting a large dimension in a bound
for fixed \(d\). The size of \(1/\lowratio\) comes from the factor
\(1/\log(1/\lambda)\) in the estimate comparing the two ways of
choosing a word (Lemma~\ref{scs:rank}).
\begin{center}
\small
\renewcommand{\arraystretch}{1.22}
\begin{tabularx}{\linewidth}{@{}p{.15\linewidth}>{\raggedright\arraybackslash}p{.29\linewidth}>{\raggedright\arraybackslash}X@{}}
\hline
Symbol & Value & Definition and role\\
\hline
\(\highratio\) & \(10^{10^{30}}\)
 & Upper bound on \(\lambda\) (Proposition~\ref{scp:linear}).\\
\(\lowratio\) & \(2^{-10^{120}}\)
 & Threshold between the two ranges (Proposition~\ref{scs:initial}).\\
\(N_0\) & \(10^{500}\)
 & Bound on the mean rank for small \(\lambda\) (Proposition~\ref{scs:initial}).\\
\(K_0\) & \(10^{100}\)
 & Value separating the two cases for \(Ng\) (Section~\ref{sec:small-bound}).\\
\(Y_\delta,Z_\delta\) & Defined in Proposition~\ref{un:positive}
 & Bounds used when \(\lambda\ge\delta\).\\
\(R_0\) & Defined in Corollary~\ref{decision:q}
 & Uniform integer bound on \(Q\).\\
\(D(R),U_R\) & Defined in \eqref{eq:stopping}
 & Bounds on dimension and multiplicity at a given \(R\).\\
\(R_*\) & \(2^{10^{127}}\)
 & Explicit upper bound for \(R_0\) (Section~\ref{sec:quant}).\\
\hline
\end{tabularx}
\end{center}

\subsection{Enumeration by conductor}\label{sec:computation}

Given a conductor \(c\), we denote by \(A\) the set of positive elements
of \(S\) smaller than \(c\), so that \(S=\{0\}\cup A\cup(c+\NN)\).
Since \(m-1\) and \(c-1\) are gaps, we have \(c\ge m\ge2\) and
\(A\subseteq[1,c-2]\). We determine the possible sets \(A\) by considering the integers \(s\) in this interval in increasing order,
denoting by \(\mathcal A\) the collection of sets which we retain at
each step. If \(s\) belongs to \(A+A=\{a+b\colon a,b\in A\}\), then
necessarily \(s\in A\), whereas otherwise we consider both possibilities.
At the end we exclude those sets for which \(c-1\in A+A\).

In the following algorithm we impose the two conditions \(4\le e<m\)
and \(eL\le c\) defining \(\Ec\). We also include the inequality
\(t(S)\ge e\) of Lemma~\ref{lem:type} as an additional check. For the complete lists we take
\(T=C_0\), or \(T=(R_*-1)U_{R_*}\) by Theorem~\ref{decision:absolute}.

\begin{algorithm}{Enumeration by conductor}\label{alg:both}%
\pdfbookmark[3]{Algorithm 1. Enumeration by conductor}{nav.enumeration}%
\algio{Input}{An integer \(T\ge2\).}
\algio{Output}{The members of \(\Ec_-\) and \(\Ec_0\) of conductor at most \(T\),
represented by pairs \((c,A)\).}
\algstart
\aline{Start with two empty lists \(\mathcal L_-,\mathcal L_0\).}
\aline{\kw{For} \(c=2,\ldots,T\) \kw{do}}
\aline[1.3]{Set \(\mathcal A=\{\varnothing\}\).}
\aline[1.3]{\kw{For} \(s=1,\ldots,c-2\) \kw{do}}
\aline[2.6]{Replace \(\mathcal A\) by
\(\{A\cup\{s\}\colon A\in\mathcal A\}\ \cup\
 \{A\in\mathcal A\colon s\notin A+A\}\).}
\aline[1.3]{\kw{For each} \(A\in\mathcal A\) with \(c-1\notin A+A\) \kw{do}}
\aline[2.6]{Set \(S=\{0\}\cup A\cup(c+\NN)\), \(m=\min(A\cup\{c\})\) and \(L=1+|A|\).}
\aline[2.6]{Let \(P\) consist of those \(s\in S\cap[m,c+m)\) for which
\(s-a\notin S\) whenever \(a\in S\) and \(m\le a\le s/2\).}
\aline[2.6]{Set \(e=|P|\). Skip this \(A\) unless \(4\le e<m\) and \(eL\le c\).}
\aline[2.6]{Count the gaps \(f<c\) such that \(f+p\in S\) for every \(p\in P\).
If there are fewer than \(e\), skip this \(A\).}
\aline[2.6]{\kw{If} \(eL<c\), append \((c,A)\) to \(\mathcal L_-\).
\kw{Otherwise} append it to \(\mathcal L_0\).}
\aline{\kw{Return} \(\mathcal L_-\) and \(\mathcal L_0\).}
\end{algorithm}

\begin{proposition}\label{decision:enumeration}
Algorithm~\ref{alg:both} terminates and returns the indicated lists
without repetitions.
\end{proposition}
\begin{proof}
Since in any decomposition of \(s\) as a sum of two positive integers
both summands are smaller than \(s\), at the stage in which we consider
\(s\) we already know whether it belongs to \(A+A\). Hence the first
inner loop checks closure under addition for all sums smaller than
\(c-1\), and by excluding \(c-1\in A+A\) we get precisely the numerical
semigroups of conductor \(c\), as all integers greater than or equal
to \(c\) belong to \(S\). Conversely, given such a semigroup, its
intersection with \([1,c-2]\) determines uniquely the choice at each
step.

Note that \(P\) is precisely the minimal system of generators of \(S\),
since every \(s\ge c+m\) decomposes as \(m+(s-m)\) and in any
decomposition of a smaller element at least one summand is at most
\(s/2\). Moreover, to check whether a gap is a pseudo-Frobenius number it suffices to add the members of
\(P\), since every positive element of \(S\) is the sum of a generator
and an element of \(S\). Thus, by the definition of \(\Ec\) and
Lemma~\ref{lem:type}, the algorithm retains precisely the required
semigroups.
Finally, there are at most
\(\sum_{c=2}^T2^{c-2}=2^{T-1}-1\) choices of \((c,A)\) even before
imposing closure.
\end{proof}

If we only wish to determine \(\Ec_-\), we can omit every \(A\)
in the second inner loop of Algorithm~\ref{alg:both} for which
\(|A\setminus(A+A)|\le4\). Indeed, \(A\setminus(A+A)\) consists
precisely of the minimal generators smaller than \(c\), so in this
case part~(3) of Theorem~\ref{un:main} applies even before we determine the
remaining generators.
\begin{example}\label{ex:byhand}
Consider, for example, the case \(c=2m\), and assume first that \(m\ge4\)
and \(A=\{m,\ldots,2m-2\}\). Since the sums of two elements of \(A\)
cover \([2m,3m)\), we have that \(A\) is precisely the minimal system
of generators of \(S\). In particular, although \(Q=3-1/m\) is bounded,
\(e=m-1\) tends to infinity with \(m\). On the other hand, \(L=m\) in
this example, and so \(W=m(m-3)>0\), i.e., none of these semigroups
belongs to \(\Ec\).

Now allow any \(m\ge2\) and suppose \(A\) contains at most two elements.
Since \(m<c\), we have \(m\in A\). If \(A=\{m\}\), then \(e=m\) and \(W=0\) by
Lemma~\ref{decision:boundary}. Otherwise write \(A=\{m,m+r\}\),
where \(1\le r\le m-2\), since \(2m-1\) must be a gap. Each such
choice gives a semigroup, as the sum of two positive elements is
at least \(2m\). We have \(L=3\), and both elements of \(A\)
are minimal generators.

In \([2m,3m)\) the sums of two positive elements are
\(2m,2m+r\) and, if \(2r<m\), also \(2m+2r\). Indeed both
summands must be below \(2m\). Thus
\[
 e=m-\mathbf1_{\{2r<m\}},\qquad
 W=m-3\cdot \mathbf1_{\{2r<m\}} .
\]
Since \(m\ge3\), the only equality here is \(m=3,r=1\), which
gives \(\langle3,4\rangle\). None of these branches contributes
to either list.

For comparison, in Example~\ref{ex:apery} we have \(m=5\),
\(c=10\) and \(A=\{5,6,8\}\). All five integers from \(10\)
through \(14\) are sums of two members of \(A\), so \(e=3\)
and \(W=3\cdot4-10=2\). A branch containing \(4\) and \(5\)
at this conductor is discarded by the test at \(c-1\),
since \(4+5=9\).
\end{example}

\section{Fixed multiplicity and fixed embedding dimension}\label{sec:fixed}

Before proving the uniform bounds on \(Q\) and \(d\), we consider
what we can say about \(S\in\Ec\) when we fix either the multiplicity
or the embedding dimension. In the first case we bound \(c\) in terms
of \(m\), and in the second we bound \(m\) itself in terms of \(e\).
The latter argument also gives a lower bound on \(\alpha_e\) which
answers the question of sharpness in \cite[Question~1]{Zhai}.

Until Section~\ref{sec:four} we assume \(3\le e<m\). In order to
compare semigroups of different multiplicities we divide the weights
by the largest Ap\'ery element \(M\) and denote
\[
 b_i=p_i/M,\qquad \mathcal B=\sum_i b_i,\qquad
 Z(x)=v_x/Q=1-w(x)/M,\qquad Z=Z(X).
\]
Write \(\nu_i=b_i\E[X_i]\), \(\Delta_i=\E[Z(T_i(X))]\) and
\(\Delta=\sum_i\Delta_i\). Reflection on a line
(Lemma~\ref{scb:reflection}) gives \(\nu_i=\E[Z]-\Delta_i\).
Summing over \(i\), using \(\sum_i\nu_i=1-\E[Z]\) and recalling
\eqref{scb:unsigned}, we get
\begin{equation}\label{scp:normalizedidentities}
 \E[Z]=\frac{1+\Delta}{d+1},\qquad
 \nu_i=\frac{1+\Delta}{d+1}-\Delta_i,\qquad
 W=M\Delta-\frac{(d-1)(m-1)}2 .
\end{equation}

\subsection{Deficits on the axes and in the simplex}
Note that \(\Delta\) measures how far the weights at the tops of the
coordinate lines are from \(M\). More precisely, if we count each line
with its length, then the sum of these differences is \(mM\Delta\).
For our first application we obtain a lower bound on this sum by considering just
the plane corresponding to the smallest and largest of the \(p_i\)'s.

\begin{lemma}\label{lem:axis-deficit}
Suppose \(3\le e<m\), and put \(H=mM\Delta\),
\(a=\min_i p_i\), and \(P=\max_i p_i\). Then
\[
 a\le H,\qquad P\le2H,\qquad M<2mH/e.
\]
If \(S\in\Ec\), then
\begin{equation}\label{fixed:axes}
 \max_i p_i\le(e-2)m(m-1),\qquad
 M<\frac{e-2}{e}\,m^2(m-1)<m^3.
\end{equation}
\end{lemma}
\begin{proof}
Since \(H=mM\Delta\) is the sum of the nonnegative integers
\(M-w(T_i(x))\) over all \(x\) and \(i\), the difference between \(M\) and
the weight of any line top is at most \(H\). We first show that
\(a\le H\).

Let \(s\) be the last index in \(I\) on the \(a\)-axis. In the plane of the
\(a\)- and \(P\)-axes, let \(h_j\) be the greatest second coordinate
above first coordinate \(j\). For \(0\le j\le s\),
\[
 E_j=M-ja-h_jP\in[0,H],\qquad 0\le M-sa\le H.
\]
Here the two inequalities for the deficits come from the tops
in the \(P\)-direction and on the \(a\)-axis, respectively.
Note that \(h_j\) is nonincreasing, as \(I\) is a down-set. Assume by
contradiction that \(H<a\), so that \(M<(s+1)a\), and in particular
every word has rank at most \(s\) and \(h_s=0\). Since
\[
 E_{j+1}-E_j=-a+(h_j-h_{j+1})P
\]
has absolute value smaller than \(a\), we get \(0<(h_j-h_{j+1})P<2a\),
which, together with \(P>a\), gives \(h_j-h_{j+1}=1\). In particular,
\(h_0=s\) and \(M\ge sP\). Now every word of rank smaller than \(s\) has
weight at most \((s-1)P\), and hence its difference from \(M\) is at
least \(P>H\). It follows that no such word is the last point of a
coordinate line, i.e., we can add any unit vector to it and remain
in \(I\). Thus \(I\) consists of all words of rank at most \(s\), where
\(s\ge2\) since \(m>d+1\).

To exclude this simplex, put \(\ee_0=0\) and consider the distinct
vectors \(\ee_j-y\), where \(y\in\NN^d\), \(|y|_1\le s-1\), and either
\(j=0\) or \(1\le j\le d\) and \(y_j=0\).
If two such vectors have the same residue, then \(\ee_j+y'\) and
\(\ee_{j'}+y\) have the same residue and both belong to \(I\), and so
they coincide, giving \(\ee_j-y=\ee_{j'}-y'\). On the other hand,
the number of these vectors is
\[
 \binom{d+s-1}{d}+d\binom{d+s-2}{d-1}>
 \binom{d+s}{d}=m ,
\]
where the excess is \(\binom{d+s-2}{d-1}(d-1)(s-1)/s\).
This proves \(a\le H\).

If some \(h_j>h_{j+1}\), the difference formula gives \(P\le a+H\).
Otherwise \(h_s=h_0\ge1\), so the point \((s,1)\) lies in \(I\).
Thus \(sa+P\le M\), giving \(P\le M-sa\le H\).
In either case \(P\le2H\).

The \(a\)-axis also bounds \(M\). We have \(H>0\) and
\(M\le sa+H\le(s+1)H\). Summing its deficits and using
\eqref{scp:normalizedidentities} gives
\[
 \frac{mM+H}{e}
 =\sum_{x\in I}(M-w(x))
 \ge\sum_{j=0}^s(M-ja)
 \ge\sum_{j\ge0}(M-jH)_+
 \ge\frac{M^2}{2H}+\frac M2 .
\]
In the penultimate inequality the terms past \(s\) vanish since
\(M\le(s+1)H\). The last inequality follows by integrating the convex function
\((M-tH)_+\) on each unit interval and bounding it by its chord.
If \(M\ge H\), then \(H/e<M/2\), giving \(M<2mH/e\).
The same bound holds immediately when \(M<H\).
For \(W\le0\), \eqref{scp:normalizedidentities} gives
\(H\le m(e-2)(m-1)/2\), proving \eqref{fixed:axes}.
\end{proof}

In order to study \(\alpha_e\), we need a lower bound for \(\Delta\)
which, for a fixed \(e\), stays positive as \(m\) tends to infinity.
The idea is to associate to each point of \(I\) a box in such a way
that, after rescaling, all these boxes lie in a simplex and their
union tiles the space by translations belonging to a lattice.
Since a simplex of dimension at least two does not tile the space
in this manner, it is natural to ask how much of the simplex is
missing from this union. By considering three translates and
maximizing the expression \(3s-2s^2\) which appears in the proof,
we show that at least \(1/16\) of the volume is missing. In passing
from volume to the average of the sum of the coordinates, it is useful
to retain the dependence on this proportion. Accordingly, denote
\[
                \theta_d=\frac{1-16^{-1/d}}{15}.
\]

\begin{lemma}\label{lem:geometric-deficit}
With the above notation we have
\begin{equation}\label{scp:coarsemesh}
 \Delta+\frac{d-1}{2}\mathcal B\ge\theta_d.
\end{equation}
\end{lemma}
\begin{proof}
Replace \(x\in I\) by the box
\(\prod_i[b_ix_i,b_i(x_i+1))\).
Their union is a \term{fundamental domain} for a lattice, meaning
that its lattice translates partition \(\mathbb R^d\). In fact \(I\) represents
the cosets of the kernel of \(x\mapsto w(x)\bmod m\) in \(\mathbb Z^d\).
Indeed, before scaling coordinate \(i\) by \(b_i\), translating
the boxes by that kernel gives all the half-open unit cubes exactly once.
Dividing all coordinates by \(1+\mathcal B\), we obtain a down-set \(K\)
which is still a fundamental domain for a lattice and which is contained
in the unit simplex \(T=\{z\in\mathbb R_{\ge0}^d:|z|_1\le1\}\).
Denote by \(\alpha=1-|K|/|T|\) the proportion of \(T\) missing from \(K\).

Consider now \(K,K+t\ee_1,K+t\ee_2\) for \(0<t<1/2\). Note that any
two points which belong to at least two of these three sets lie in
one of the sets together. Since each set is a fundamental domain for
the same lattice, the difference of two distinct such points cannot
belong to the lattice. Thus, by intersecting the region covered at
least twice with the lattice translates of \(K\) and translating the
pieces back into \(K\), we get disjoint subsets of \(K\), and hence
the volume of this region is at most \(|K|\).

On the other hand, if we consider the corresponding translates of
\(T\), then each pairwise intersection is a translate of \((1-t)T\),
whereas the intersection of all three is \(t(\ee_1+\ee_2)+(1-2t)T\).
Since in the sum of the volumes of the pairwise intersections we
count each point of the triple intersection three times, the volume
covered at least twice is \([3(1-t)^d-2(1-2t)^d]|T|\). Passing from
the translates of \(T\) to those of \(K\) decreases this volume by at
most \(3\alpha|T|\), and so, denoting \(s=(1-t)^d\) and using
\(1-2t\le(1-t)^2\), we obtain
\[
 1+2\alpha\ge3s-2s^2=\frac98-2(s-3/4)^2 .
\]
Taking \(t=1-(3/4)^{1/d}\in(0,1/2)\), which corresponds to the
maximizing value \(s=3/4\), we get \(\alpha\ge1/16\).

We next compare the missing set \(T\setminus K\) with the cap
\(z_1\ge1-\alpha^{1/d}\) in \(T\), of the same volume. At total
degree \(u=\sum_i z_i\), use the first \(d-1\) coordinates to measure
sections. The change from \(z_d\) to \(u\) has Jacobian one.
Write the missing section volume as \(g(u)^{d-1}/(d-1)!\).
For \(u<v\le1\) and \(g(u)>0\), the missing section at \(v\) contains
the sum of the missing section at \(u\) and the projected simplex of
degree \(v-u\), by the down-set property. Indeed adding any nonnegative
vector of degree \(v-u\) keeps the point in \(T\) and outside \(K\).
The projected simplex has volume \((v-u)^{d-1}/(d-1)!\).
Applying Brunn--Minkowski \cite{Gardner} in \(\mathbb R^{d-1}\)
and multiplying by \(((d-1)!)^{1/(d-1)}\) gives
\(g(v)\ge g(u)+v-u\). One may first use compact subsets of
the missing section and then take the supremum of their volumes.
The corresponding function for the cap is \((u-1+\alpha^{1/d})_+\).
Once the missing section exceeds the cap section it stays at least
as large. Equal total volumes therefore imply that the missing set
has mean degree at least that of the cap. Indeed, if \(f(u)\)
is the difference of the two section volumes, there is a crossing
point \(u_0\) with \((u-u_0)f(u)\ge0\) almost everywhere. Since
\(\int f=0\), we have \(\int uf(u)\,du=\int(u-u_0)f(u)\,du\ge0\).

The means on \(T\) and on the cap are \(d/(d+1)\) and
\((d+1-\alpha^{1/d})/(d+1)\), respectively. Indeed the portion of \(T\) of degree at most \(u\)
has relative volume \(u^d\) for \(0\le u\le1\), and the cap is
\((1-\alpha^{1/d})\ee_1+\alpha^{1/d}T\).
Writing \(\E_K[\cdot]\) for the uniform volume average and subtracting first
moments gives
\[
 d-(d+1)\E_K[|z|_1]
 \ge\frac{\alpha(1-\alpha^{1/d})}{1-\alpha}
 =\left(\sum_{j=1}^d\alpha^{-j/d}\right)^{-1}\ge\theta_d,
\]
since the last expression in \(\alpha\) is increasing on \((0,1)\)
and \(1/16\le\alpha<1\). Evaluating the sum at \(1/16\) also gives
\(1/(16d)\le\theta_d\le1/d\). On the other hand, averaging over the
boxes of equal volume, we get
\[
 \E_K[|z|_1]=\frac{\sum_i\nu_i+\mathcal B/2}{1+\mathcal B}.
\]
As \(d-(d+1)\sum_i\nu_i=\Delta\), substituting in the preceding
inequality gives \(\Delta+(d-1)\mathcal B/2\ge(1+\mathcal B)\theta_d\),
as desired.
\end{proof}

In applying the preceding lemma we need to take into account that
even when \(m\) is arbitrarily large, some of the quotients \(b_j=p_j/M\)
may still be large. The following lemma relates each such quotient to the smallest
one, denoted by \(b_*\). Indeed, as we move in
the direction corresponding to \(b_*\), the remainder modulo \(b_j\)
changes, whereas moving to the top in direction \(j\) preserves this
remainder, and so we get a contribution to \(\Delta_j\).

\begin{lemma}\label{lem:coordinate-weights}
Suppose \(3\le e<m\), and choose \(i\) with
\(b_i=b_*:=\min_j b_j\). If \(u=b_j\ge2b_*\), then
\begin{equation}\label{scp:coarseweights}
 \Delta_j\ge u\nu_i/6.
\end{equation}
\end{lemma}
\begin{proof}
On an \(i\)-line of \(l\) points the remainders of \(Z\)
modulo \(u\) form a progression of step \(-b_*\) on the circle of
length \(u\). Moving to the \(j\)-top subtracts a multiple of \(u\) from
\(Z\) and leaves it nonnegative, so the remainder is a lower bound
for the normalized slack at that top. Denote \(k=\lfloor u/b_*\rfloor\ge2\)
and note that in any block of at most \(k\) successive terms the circular
distances between distinct terms are at least \(b_*\). Thus, if \(l\le k\),
the mean remainder is at least \(b_*(l-1)/2\), whereas if \(l>k\), the
complete blocks of size \(k\) cover at least half the line and give a
mean of at least \(b_*(k-1)/4\ge u/12\), where we use
\(u<(k+1)b_*\le3(k-1)b_*\). Since \(u\le1\) and \(b_*(l-1)\le1\), in
both cases the mean is at least \(ub_*(l-1)/12\). Recalling that the
mean of \(b_*X_i\) on this line is \(b_*(l-1)/2\) and averaging over the
lines with weights \(l/m\), we get \eqref{scp:coarseweights}.
\end{proof}

\subsection{Fixed-parameter bounds and limiting densities}
We can now eliminate \(\mathcal B\) from \eqref{scp:coarsemesh} by
using the preceding lemma for the larger \(b_j\)'s and bounding \(b_*\)
in terms of the maximal rank of a word in \(I\). We keep the dependence
on this rank explicit, since the same inequality gives us both a
bound on the multiplicity for \(S\in\Ec\) of fixed embedding dimension
and a lower bound for \(\alpha_e\) as the multiplicity tends to infinity.

\begin{lemma}\label{scp:unsigned}%
\leavevmode\pdfbookmark[3]{Lemma \getrefnumber{scp:unsigned}}{nav.axes}%
Suppose \(3\le e<m\), and denote
\[
 A_d=3d^2-2,\qquad K_d=\frac{(d-1)(A_d+2d)}{2\theta_d},
 \qquad r_{\max}=\max_{x\in I}|x|_1 .
\]
Then
\begin{equation}\label{fixed:rank}
 \frac{W}{M}>
 \frac{\theta_d}{A_d}\left(1-\frac{K_d}{r_{\max}}\right).
\end{equation}
In particular, if \(S\in\Ec\), then in addition to \eqref{fixed:axes} we have
\begin{equation}\label{fixed:size}
  r_{\max}<K_d,\qquad m\le\binom{d+\lceil K_d\rceil-1}{d},
  \qquad \lambda<(10^6d)^{10d}.
\end{equation}
\end{lemma}

\begin{proof}
Choose \(i\) such that \(b_i=b_*\). In applying
Lemma~\ref{lem:coordinate-weights} it is useful to observe that
\(i\) itself does not occur among the indices \(j\) for which
\(b_j\ge2b_*\). Indeed, assuming first that \(\Delta<1/d\), we have
\(\nu_i=(1+\Delta)/(d+1)-\Delta_i\ge(1-d\Delta)/(d+1)>0\), and so
\[
 \sum_{j:\,b_j\ge2b_*}b_j
 \le \frac{6(\Delta-\Delta_i)}{\nu_i}
 \le \frac{6(d+1)\Delta}{1+\Delta},
\]
where the last inequality is equivalent to
\((1-d\Delta)\Delta_i\ge0\). Bounding each of the remaining \(b_j\)'s
by \(2b_*\) and substituting in \eqref{scp:coarsemesh}, we obtain
\[
 \theta_d\le\Delta+d(d-1)b_*+
      \frac{3(d-1)(d+1)\Delta}{1+\Delta}
 \le A_d\Delta+d(d-1)b_* .
\]
Since \(\theta_d\le1/d\), the resulting bound also holds when
\(\Delta\ge1/d\).

Now a word of rank \(r_{\max}\) has normalized weight between
\(r_{\max}b_*\) and one, and since every \(p_i\) is larger than \(m\)
we also have \(r_{\max}<Q\). Hence by \eqref{scp:normalizedidentities},
\[
 \frac WM>\frac{\theta_d}{A_d}
       -\frac{d(d-1)}{r_{\max}A_d}-\frac{d-1}{2r_{\max}}
 =\frac{\theta_d}{A_d}\left(1-\frac{K_d}{r_{\max}}\right).
\]
In particular, if \(W\le0\), the strict inequality gives \(r_{\max}<K_d\), so counting
the words of rank at most
\(\lceil K_d\rceil-1\) gives the bound on \(m\) in \eqref{fixed:size}.
Alternatively, counting the possibilities for each coordinate gives
\(m\le\lceil K_d\rceil^d\). As \(1/\theta_d\le16d\) and
\(A_d+2d<5d^2\), we get \(K_d<40d^4\), and so by \eqref{fixed:axes},
\[
 \lambda<m^2/d<(64d^4)^{2d}<(10^6d)^{10d}.\qedhere
\]
\end{proof}

For fixed \(m\), \eqref{fixed:axes} allows us to test both questions by considering only
semigroups of conductor less than \(m^3\). For fixed \(e\) one need only perform these
searches for the multiplicities in \eqref{fixed:size}. In Algorithm~\ref{alg:both}
we may discard the branch as soon as its multiplicity is known if
\(c+m-1\ge m^3\). We can also apply the sharper tests
\eqref{fixed:axes} and \eqref{fixed:size} once \(e\) is known.

In order to obtain an upper bound for \(\alpha_e\), we look for
numerical semigroups for which many of the residue classes contain
only a few elements smaller than the conductor. In the following
example we start with a column consisting of multiples of \(m+1\)
and associate a shorter column to each additional generator.
Varying the relative lengths of these columns allows us to obtain
different limits of \(L/c\) for the same embedding dimension.

\begin{example}\label{ex:fixed}
We use the following family to vary the multiplicity while
keeping \(e\ge3\) fixed. Put \(k=e-2\). Given integers \(n,h\)
with \(1\le h<n/2\), let
\[
 m=n+kh,\qquad q=m+1,\qquad p_j=(n-h)m+n+(j-1)h
 \quad(1\le j\le k).
\]
Then \(S=\langle m,q,p_1,\ldots,p_k\rangle\) is a numerical
semigroup since \(\gcd(m,q)=1\). We claim that its Ap\'ery set is
\[
 \{iq:0\le i<n\}\ \cup\
 \bigcup_{j=1}^k\{p_j+iq:0\le i<h\}.
\]
Indeed the residues in the displayed order are \(0,\ldots,m-1\).
All displayed weights are at most \(nm-1\), with equality at the
last one. Thus a least representative cannot use two of the
\(p_j\), even with repetition, since \(2p_1>nm\). Nor can it use
\(m\), which we can delete. Moreover
\[
 nq=p_1+hm,\qquad p_j+hq=p_{j+1}+hm\quad(j<k),\qquad
 p_k+hq=(n+1)m .
\]
These identities exclude \(n\) copies of \(q\), or \(h\) copies
together with any \(p_j\), from a least representative. Thus every
such representative has one of the displayed factorizations.
There is only one per residue, proving the claim and uniqueness.
In particular all the given generators are minimal.

It follows that \(c=(n-1)m\). In the first column the numbers of
elements below \(c\) in the respective residue classes are
\(n-1,n-2,\ldots,0\). In each of the other columns they are
\(h-1,h-2,\ldots,0\). Hence
\[
                         L=\binom n2+k\binom h2 .
\]
\end{example}

\begin{theorem}\label{cor:fixed-gap}%
\leavevmode\pdfbookmark[3]{Theorem \getrefnumber{cor:fixed-gap}}{nav.cor.fixed-gap}%
With the notation of Lemma~\ref{scp:unsigned}, for each fixed \(e=d+1\ge3\),
\[
 \liminf_{\substack{m(S)\to\infty\\e(S)=e}}
 \frac{eL(S)}{c(S)}
 \ge 1+\frac{\theta_d}{A_d} .
\]
In particular this answers the second part of
\cite[Question~1]{Zhai} for every \(e\ge3\).
More explicitly, if \(m>\binom{d+\lceil2K_d\rceil-1}{d}\), then
\[
 \frac{eL}{c}>1+\frac{\theta_d}{2A_d} .
\]
\end{theorem}
\begin{proof}
Fixing \(e\) and letting \(m\) tend to infinity, we have \(m>e\) for
\(m\) sufficiently large, and since \(m\le\binom{d+r_{\max}}{d}\),
we get that \(r_{\max}\) tends to infinity as well. In particular,
as \(Q>r_{\max}\), we have \(c/M=1-(m-1)/M\to1\), and the first
assertion follows from \eqref{fixed:rank} by writing \(eL/c=1+W/c\).
For the last assertion, the same count gives \(r_{\max}\ge2K_d\)
under the assumption on \(m\), and so by \eqref{fixed:rank} we have
\(W/M>\theta_d/(2A_d)>0\), which gives the result since \(0<c\le M\).
\end{proof}

Let us explain the upper bound in Theorem~\ref{main:limits}.
In Example~\ref{ex:fixed} the \(k=e-2\) short columns have length
\(h\) and the long one has length \(n\). If \(h/n\to t\) and
\(n\to\infty\), the formula for \(L\) suggests minimizing
\[
                 f(t)=\frac{1+kt^2}{2(1+kt)} .
\]
Indeed, \(L/n^2\) tends to \((1+kt^2)/2\) and \(c/n^2\) tends
to \(1+kt\). The derivative has the sign of \(kt^2+2t-1\).
At the positive root \(t_0=1/(1+\sqrt{e-1})\) we have
\(f(t_0)=t_0\). In particular, for three generators we obtain
\(\sqrt2-1\). We show next that in this case no other shape of
the diagram gives a smaller limit.

\begin{theorem}\label{thm:three}%
\leavevmode\pdfbookmark[3]{Theorem \getrefnumber{thm:three}}{nav.three}%
Fix \(e\ge3\). Every number in
\[
 \left[\frac{1}{1+\sqrt{e-1}},\frac12\right]
\]
is a limit of \(L(S)/c(S)\) along a sequence with \(e(S)=e\)
and \(m(S)\to\infty\). For \(e=3\) the set of limits is exactly
\([\sqrt2-1,1/2]\). In this case use the notation of
Lemma~\ref{lem:shape}, interchanging the axes if necessary so that \(A\le B\). Let \(p,q\) be the
respective generator weights. Along such a sequence with \(e=3\),
the ratio tends to \(\sqrt2-1\) if and only if eventually the diagram
consists of exactly two columns, of lengths \(B\) and \(B-b<B\), and
\[
          \frac bB\longrightarrow 2-\sqrt2,\qquad
          \frac{p}{bq}\longrightarrow1 .
\]
\end{theorem}
\begin{proof}
Given \(0\le t\le t_0\), we take \(h=\max(1,\lfloor tn\rfloor)\) in
Example~\ref{ex:fixed}, which is possible for \(n\) sufficiently large
since \(t_0<1/2\). As \(h/n\to t\), the preceding computation gives
\(L/c\to f(t)\), and so the first assertion follows from the continuity
of \(f\), recalling that \(f(0)=1/2\) and \(f(t_0)=t_0\). Note also that
for every \(S\ne\NN\) we have \(L/c\le1/2\), since the map \(s\mapsto F-s\)
gives an injection from \(S\cap[0,c)\) into the set of gaps.

Assume now that \(e=3\) and denote \(\bar w=m^{-1}\sum_{x\in I}w(x)\).
In this proof we use \(A\le B\) for the side lengths appearing in
Lemma~\ref{lem:shape}, so that \(B\) temporarily has a different meaning.
Since \(B\ge\sqrt m\) and \(M\ge(B-1)q>(B-1)m\) for \(B>1\), we get
\(m/M\to0\), and hence
\[
 \frac Lc=\frac{M-\bar w-(m-1)/2}{M-m+1}
          =1-\frac{\bar w}M+o(1).
\]
If \(I\) is a rectangle, we clearly have \(\bar w=M/2\), so assume
that we remove a rectangle of size \(a\times b\). Keeping the diagram
fixed, we consider the maximum \(M\) and the average \(\bar w\) of
the weights as functions of two arbitrary nonnegative weights \(p,q\),
where, since we are interested in their ratio, we may normalize
\(p+q=1\). With this normalization we have
\[
 M=(A-1)p+(B-1)q-\min(ap,bq).
\]
On either side of \(ap=bq\), the quotient \(\bar w/M\) is a ratio
of affine functions of \(p\) with positive denominator. Its derivative
has constant sign, so we need only consider \(p=0\), \(q=0\) and \(ap=bq\). At \(p=0\) or \(q=0\)
the quotient is at most \(1/2\), since the removed rectangle has
above-average weight and the maximum is unchanged.

The remaining choice \(ap=bq\) makes the weights at the two
maximal corners equal. This choice is used only for comparison,
so it need not be realized by a semigroup. At \(ap=bq=h\), the mean on the full rectangle is \((M+h)/2\)
and that on the removed rectangle is \(M+(p+q)/2\).
Subtracting their total weights and dividing by \(AB-ab\) gives
\[
 \frac{2\bar w}{M}-1
 =\frac{(1-x)(1-y)}
 {(1-xy)((A-1)/a+(B-1)/b-1)},\qquad
 x=\frac aA,\quad y=\frac bB .
\]
Put \(s=(A-1)/a\ge1,\ u=1-x,\ v=(1-y)/y\). The last factor of
the denominator is \(s-1+(1-1/B)(1+v)\ge(1-1/B)(s+v)\).
Since \(\bar w/M\) is monotone on either side of \(ap=bq\) and is
at most \(1/2\) at the two endpoints \(p=0\) and \(q=0\), the resulting
upper bound applies to all positive weights. Thus
\[
 (1-1/B)\left(\frac{2\bar w}M-1\right)
 \le\frac{uv}{(u+v)(s+v)}
 \le\frac1{(1+\sqrt{s/u})^2}
 \le 3-2\sqrt2 .
\]
Indeed the middle inequality follows from \(v+us/v\ge2\sqrt{us}\),
and \(s/u=A(A-1)/(a(A-a))\ge4(A-1)/A\ge2\).
Since \(B\to\infty\), this gives
\(\limsup\bar w/M\le(1+3-2\sqrt2)/2=2-\sqrt2\), as required.

Assume now that \(L/c\to\sqrt2-1\). Since along rectangles we have
\(L/c\to1/2\), we can exclude rectangles for \(m\) sufficiently large.
Moreover, in the case \(A\ge3\) we have \(s/u\ge8/3\), giving a strict
improvement in the above bound, independent of \(m\) for \(m\) sufficiently
large. Thus eventually \(A=2\) and \(a=1\), and since
\(v+us/v-2\sqrt{us}=(v-\sqrt{us})^2/v\), equality in the limit implies
\(v\to1/\sqrt2\), or equivalently \(y\to2-\sqrt2\).

Having determined the possible limiting shape of \(I\), we return
to the original weights of the generators. Denoting \(r=p/(Bq)\)
and summing over the two columns, we get
\[
 \frac{\bar w}{Bq}=
 \frac{1+(1-y)^2+2(1-y)r}{2(2-y)}-\frac1{2B},
 \qquad
 \frac M{Bq}=1-\frac1B+(r-y)_+ .
\]
For \(y\to y_0=2-\sqrt2\), along any subsequence with
\(r\to R\in[0,\infty]\), the limiting quotient is obtained by
dropping the terms in \(1/B\) and taking the limit in \(r\).
As a function of \(R\) it increases strictly up to \(y_0\) and
decreases strictly thereafter. Indeed, on the second interval the
derivative has the sign of \((1-y_0)^2-1\), and the value at
infinity is \((1-y_0)/(2-y_0)\). At \(R=y_0\) its value is \(2-\sqrt2\).
Thus if \(\bar w/M\to2-\sqrt2\), every subsequential limit of
\(r\) in the compact interval \([0,\infty]\) equals \(y_0\).
Hence \(r\to y_0\), or \(p/(bq)=r/y\to1\).
Conversely the stated shape and weight conditions give \(y,r\to y_0\).
The two column formulas then give \(\bar w/M\to2-\sqrt2\) and
\(L/c\to\sqrt2-1\).
\end{proof}

\begin{proof}[Proof of Theorem~\ref{main:limits}]
Combining the lower bound in Theorem~\ref{cor:fixed-gap} with the family of
numerical semigroups in Theorem~\ref{thm:three} gives the two bounds on
\(\alpha_e\), where in the case \(e=3\) the second part of Theorem~\ref{thm:three}
also gives \(\alpha_3=\sqrt2-1\).
\end{proof}

For example, in the case \(e=4\) we obtain every number in
\([(\sqrt3-1)/2,1/2]\) as a limit, although our argument does not
exclude smaller limits. Regarding the multiplicity of an
element of \(\Ec\) in this case, we have \(A_3=25\) and
\[
 K_3=\frac{465}{1-16^{-1/3}}<771,
\]
where the inequality follows by cubing, since \(16\cdot306^3>771^3\).
Hence by \eqref{fixed:size},
\begin{equation}\label{eq:four-size}
 e=4<m,\quad 4L\le c\qquad\Longrightarrow\qquad
 m\le\binom{773}{3}=76\,683\,146 .
\end{equation}
In fact, under the assumptions in \eqref{eq:four-size} we necessarily
have \(4L=c\), as follows from the next argument.

\subsection{Four minimal generators below the conductor}\label{sec:four}

In order to prove Wilf's inequality for \(e=4\) without any
restriction on the multiplicity, we return to the reflection on the
coordinate lines of \(I\), keeping track of the remainders upon division
by \(m\). We first allow any \(S\ne\NN\), as the same computation
also applies when \(e>4\) and at most four minimal generators are
smaller than \(c\).

Denote by \([a]_m\) the least nonnegative residue of \(a\) modulo
\(m\), and for \(x\in I\) put
\[
 r_j(x)=[x_jp_j]_m,\qquad
 \kappa(x)=\left\lfloor\frac{\sum_i r_i(x)}m\right\rfloor,\qquad
 C_j(x)=\left\lfloor\frac{M-w(T_j(x))+r_j(x)}m\right\rfloor .
\]
To see why these integers occur, note that the reflection of \(x\)
on its \(j\)-line has weight \(w(T_j(x))-x_jp_j\), and hence its depth
equals \(\lfloor x_jp_j/m\rfloor+C_j(x)\). On the other hand, in the
residue class of \(w(x)\) there are precisely \(\lfloor w(x)/m\rfloor\)
gaps, and \(\kappa(x)\) counts the multiples of \(m\) which we obtain
upon adding the remainders. Consequently
\[
 L=\sum_{x\in I}\left(\left\lfloor\frac{x_jp_j}m\right\rfloor+C_j(x)\right),
 \qquad
 c-L=\sum_{x\in I}\left(\sum_i\left\lfloor\frac{x_ip_i}m\right\rfloor
                          +\kappa(x)\right).
\]
Summing the first equality over \(j\) and subtracting the second, we get
\begin{equation}\label{eq:integer-carry}
 W=\sum_{x\in I}\left(\sum_{j=1}^d C_j(x)-\kappa(x)\right)
 \ge B-\sum_{x\in I}\kappa(x),
\end{equation}
where we use \(C_j(x)\ge D_{T_j(x)}\) and count each top with the
length of its line. Note that for \(s=|\operatorname{supp}x|>0\) we
have \(\kappa(x)\le s-1\). Moreover, if equality holds and \(s\ge2\),
the remainders of any two positive coordinates have sum at least \(m\),
since each of the other \(s-2\) remainders is smaller than \(m\).

As in the proof of Lemma~\ref{lem:shape}, consider the coordinatewise
minimal elements of \(\NN^d\setminus I\), which we call \term{corners}.
If \(z\) is a corner and \(y\in I\) has the same residue, then their
supports are disjoint, as otherwise subtracting a common unit vector
gives two distinct elements of \(I\) of the same residue. Similarly,
two distinct corners having a common occupied coordinate have different
residues. In particular there is at most one corner of full support,
and if it exists its residue is zero.

Order the corners, giving priority to the one of full support if it
exists. To the \(j\)-line with top \(v\) associate the first corner
\(z\le v+\ee_j\). Since \(z_j=v_j+1\), each \(x\) on the line satisfies
\(x_j<z_j\) and \(x_i\ge z_i\) for \(i\ne j\). In particular, at a
given point the corners associated to the different directions are
distinct. The reason for making this choice is that when \(z_i=0\)
we can reflect a second time, now in direction \(i\).

\begin{lemma}\label{four:reflect}
Fix \(j\) and a corner \(z\) with \(Z=\{i:z_i=0\}\ne\varnothing\).
On the union of the \(j\)-lines associated to \(z\), the sum of \(C_j(x)\)
is at least the sum of
\[
 A_j(x)=\frac1{|Z|}\sum_{i\in Z}
                  \left\lfloor\frac{x_ip_i+r_j(x)}m\right\rfloor .
\]
\end{lemma}
\begin{proof}
Fix \(i\in Z\) and all the coordinates of the tops except the \(i\)-th.
The tops in question form an initial segment \(v+t\ee_i\), \(0\le t\le R\),
where \(v_i=0\). Indeed, decreasing this coordinate preserves membership
in \(I\), and upon adding \(\ee_j\) the resulting point still dominates
\(z\) and cannot dominate any earlier corner. All the corresponding
\(j\)-lines thus have length \(z_j\). At any fixed position on these
lines the remainder \(r_j\) is constant, and denoting
\(a=M-w(v+R\ee_i)\ge0\), reflection gives the sum of the corresponding
\(C_j\)'s as
\begin{equation}\label{eq:transverse}
                 \sum_{t=0}^R\left\lfloor\frac{a+tp_i+r_j}m\right\rfloor .
\end{equation}
Omitting \(a\), summing over the segments and the positions, and
averaging over \(i\in Z\) gives the assertion.
\end{proof}

Suppose now that \(d=3\). For each \(x\in I\), denote by \(J(x)\)
the set of directions for which the associated corner has full support.
By the choice of the corners we have \(|J(x)|\le1\), and by
\eqref{eq:integer-carry} and Lemma~\ref{four:reflect},
\begin{equation}\label{eq:four-sum}
 W\ge\sum_{x\in I}\left(\Theta(x)+\sum_{j\in J(x)}C_j(x)\right),
 \qquad \Theta(x)=\sum_{j\notin J(x)} A_j(x)-\kappa(x).
\end{equation}
Note that the replacement of \(C_j\) by \(A_j\) is justified
after summation over the lines associated to a given corner. When
\(Z=\{i\}\), the proof of the lemma allows us to retain the exact
sum \eqref{eq:transverse} separately on each segment and at each
position. In particular, if \(R=0\), we can retain \(C_j(x)\) at
the point in question, where \(A_j(x)=0\).

In what follows we say that a direction at \(x\) is omitted if it
belongs to \(J(x)\), i.e., if we keep its contribution separately
in \eqref{eq:four-sum}.

Clearly \(\Theta(x)\ge0\) if \(x\) has at most one positive coordinate,
since then \(\kappa(x)=0\). If all three coordinates are positive,
each \(A_j(x)\) is at least one, and in the case \(\kappa(x)=2\)
each is at least two by the observation following \eqref{eq:integer-carry}.
As at most one direction is omitted, we get \(\Theta(x)\ge1\), and
even \(\Theta(x)\ge2\) if none is omitted.

Suppose that precisely two coordinates are occupied. Unless the
remaining direction is omitted, its term is at least one, since every
zero coordinate of its corner is occupied in \(x\). Hence \(\Theta(x)\ge-1\), and a negative value requires
that this direction be omitted and \(\kappa(x)=1\). In order for the value to be negative, the corners in both positive
directions must also have support two. Indeed, if the corner in an occupied direction
\(j\) lies on its axis, and \(i\) is the other occupied coordinate,
then
\[
 A_j(x)=\tfrac12\left(\left\lfloor x_ip_i/m\right\rfloor+\kappa(x)\right)
 \ge\kappa(x).
\]
If both corners have support two, the only zero coordinate of each
of them is also zero in \(x\), so both terms \(A_j(x)\) vanish.
In particular the only possible negative value of \(\Theta(x)\)
is \(-1\).

This proves the inequality in the absence of a corner of full support.
Suppose therefore that such a corner \(z\) exists. The lines associated
to \(z\) are pairwise disjoint, even across directions. Each such
\(j\)-line consists of a base with two occupied coordinates and
\(z_j-1\) points with three occupied coordinates, and so its sum of
\(\Theta\) is nonnegative whenever \(z_j\ge2\). If \(z_j=1\), these lines
consist of the individual points of the set
\[
 K_j=\{x\in I:x_j=0,\ x_i\ge z_i\text{ for }i\ne j\},
\]
by the priority given to \(z\). At these points we still have the term
\(C_j(x)=D_x\). Since \(K_j\) is a translate of a planar down-set
and the depth decreases by at least one at each step in a positive
coordinate direction, the following observation gives a lower bound
on the sum of these terms.

\begin{lemma}\label{four:height}
For a nonempty finite down-set \(K\subset\NN^2\), put
\(h(v)=\max\{|u-v|_1:u\in K,\ u\ge v\}\). Then
\(\sum_{v\in K}h(v)\ge |K|-2\).
\end{lemma}
\begin{proof}
If \(K\) has \(t\) maximal points, the \(i\)-th in increasing order of
first coordinate dominates \((i-1,t-i)\), and hence \(K\) contains the
triangle of degrees at most \(t-1\). Each nonmaximal point contributes
at least one, and since \(h(v)\ge t-1-|v|_1\) on this triangle, we get
\[
 \sum_{v\in K}h(v)\ge |K|-t+\sum_{j=0}^{t-3}(j+1)(t-2-j)
 =|K|-t+\binom t3\ge |K|-2.\qedhere
\]
\end{proof}

Consequently, for each \(j\) with \(z_j=1\), we have
\[
          \sum_{x\in K_j}\big(\Theta(x)+D_x\big)\ge-2,
\]
since \(D_x\ge h(x)\) after translation. Thus, if all coordinates
of \(z\) are at least two, summing over the lines already gives
\(W\ge0\). If just one coordinate equals one, then \((1,1,1)\)
belongs to \(I\), being strictly smaller than \(z\) in the partial
order, and none of its directions is omitted since two coordinates
of \(z\) exceed one. Its contribution of at least two therefore
suffices for the only set \(K_j\) which occurs in this case.

If \(z=(1,1,1)\), there is at most one corner of support two in each
coordinate plane. Indeed, suppose \((u,v,0)\) is such a corner,
with representative \(p\ee_3\in I\). Then \((u-1,v-1,0)\in I\)
has the residue of \((p+1)\ee_3\), since \(z\) has residue zero.
Since these two vectors are distinct, we have \((p+1)\ee_3\notin I\),
and hence \(p=H_3\), where we denote \(H_i=\max\{a:a\ee_i\in I\}\).
Two such corners therefore have the same residue, which is impossible. At a point of support two,
the corners in the two occupied directions lie in its coordinate
plane and are distinct, so at least one lies on an axis. Thus
\(\Theta(x)\ge0\) also in this case.

It remains to consider \(z=(1,1,h)\), \(h\ge2\), up to permuting
coordinates. Here the two sets \(K_1,K_2\) require a more precise
estimate.

\begin{lemma}\label{four:faces}
For \(z=(1,1,h)\), \(h\ge2\), we have
\[
 \sum_{x\in K_j}\big(\Theta(x)+D_x\big)\ge-1,\qquad j=1,2.
\]
Moreover, upon keeping the exact sums \eqref{eq:transverse} on
suitable disjoint segments, a negative contribution is possible
only when \(K_j\) consists of a single point with \(\kappa=1\)
and the corners in its two occupied directions have support two.
\end{lemma}
\begin{proof}
By symmetry it suffices to consider \(K_2\), writing \((u,v)\) for
\((u,0,v)\) in this plane. As above, there is at most one corner
\((u,v)\) with \(u>0\) and \(v\ge h\). Indeed, if its representative
is \(p\ee_2\), subtracting \((1,h)\) gives a point of \(I\) with
the residue of \((p+1)\ee_2\), whence \(p=H_2\).

We may suppose that \(\Theta\) is negative at some point of \(K_2\),
as otherwise there is nothing to prove. The corner associated to its
third direction then has the above form, with \(v>h\), and by uniqueness
the same corner occurs at every point of \(K_2\) with negative \(\Theta\).
Suppose first that \(u>1\).
Since \((u-1,v)\in I\), both \((u-1,h)\) and \((u-1,h+1)\)
belong to \(K_2\). Neither has this corner in the third direction,
so at most \(|K_2|-2\) points contribute negatively, and the sum
of the depths suffices by Lemma~\ref{four:height}.

If \(u=1\), then \(K_2\) is a rectangle of the form
\([1,A]\times[h,h+B'-1]\), where \(B'=v-h\). Indeed, the corner
\((1,v)\) bounds the second coordinate in this plane, the axis contains
\((0,v)\), and all other corners of support two in the plane have
second coordinate smaller than \(h\), so they only bound the first
coordinate on \(K_2\). The sum of the heights is
\(AB'(A+B'-2)/2\), which is at least \(AB'\) unless the rectangle
has one or two points. In either remaining case the sum is \(AB'-1\),
so a negative contribution requires \(\Theta=-1\) everywhere on the rectangle.

If the rectangle has two points, consider \((1,h)\) and take the
direction \(j\) of the side of length one. This point is the top
in direction \(j\) and has an extension in the other direction,
so \(D_{(1,0,h)}\ge1\). The corner in direction \(j\) has only
its second coordinate zero in \(\NN^3\), and the corresponding
segment of tops in this coordinate is a singleton, since adding
\(\ee_2\) gives \(z\). Keeping the exact sum in \eqref{eq:transverse}
therefore replaces a zero term by \(C_j(1,0,h)\ge D_{(1,0,h)}\ge1\).
Note that this term is distinct from \(C_2(1,0,h)\), which we already
count as a depth in \(K_2\). Moreover, the segments used for \(K_1\)
and \(K_2\) belong to corners with different supports, so we can make
both replacements simultaneously.
\end{proof}

\begin{proposition}\label{four:embedding}
If \(e=4\), then \(4L\ge c\).
\end{proposition}
\begin{proof}
By Lemma~\ref{decision:boundary} we may suppose \(m>4\). In view of
the preceding discussion it remains to consider \(z=(1,1,h)\) with
at least one negative contribution in Lemma~\ref{four:faces}. Write
\(\rho_i=[p_i]_m\) and consider the line \(x^{(j)}=(1,1,j)\), \(0\le j<h\),
associated to \(z\) in the third direction. Outside \(K_1\) and
\(K_2\), the only lines associated to \(z\) are in this direction,
and the sum on each of them is nonnegative. Since \(K_1\) and \(K_2\)
together contribute at least \(-2\), it suffices to obtain a sum of
at least two on one such line, possibly including also points with
no omitted direction.
On the indicated line the first point contributes at least \(-1\)
and each subsequent point at least one.

Suppose \(h\ge3\). If \(\kappa(x^{(0)})=0\), the sum on the line is
already at least two. Otherwise \(\rho_1+\rho_2\ge m\), and at \(x^{(2)}\)
each of the first two directions contributes at least two to the
sum defining \(\Theta\). Indeed, a zero coordinate of its corner is either
the other of the first two coordinates, in which case we use
\(\rho_1+\rho_2\ge m\), or the third, in which case we use \(2p_3>2m\).
Thus \(\Theta(x^{(2)})\ge2\), and including \(x^{(0)}\) and
\(x^{(1)}\) gives a sum of at least \(-1+1+2=2\), as required.

We may thus assume \(h=2\). The three residues \(\rho_1,\rho_2,[2p_3]_m\) are nonzero,
since the corresponding axis points belong to \(I\), and their sum
is divisible by \(m\). By Lemma~\ref{four:faces}, one of \(K_1,K_2\) consists
of a single point, necessarily \((0,1,2)\) or \((1,0,2)\), with
carry one. Thus two of the residues have sum at least \(m\), and
since the third is positive, all three sum to \(2m\). In particular
every pair has sum at least \(m\).

Assume first that \(2\rho_3<m\). Then \(\rho_1+\rho_2+2\rho_3=2m\),
and since \(\rho_1\ne\rho_2\), precisely one of the two sums
\(\rho_1+\rho_3,\rho_2+\rho_3\) exceeds \(m\).
At \(x^{(1)}\) we have \(\kappa(x^{(1)})=1\), and the direction corresponding
to the larger sum contributes at least two, since the sum with
either of the other two remainders is at least \(m\). The other
direction contributes at least one, so \(\Theta(x^{(1)})\ge2\). Moreover, for the index \(i\) with \(\rho_i+\rho_3<m\),
the point \(\ee_i+\ee_3\in I\) has zero carry. No direction is omitted
there, since for the first two directions the third coordinate is
smaller than \(z_3=2\), whereas for the third direction one of the first
two coordinates is zero. Thus this point lies outside the indicated
line and both \(K_j\)'s, and contributes at least one. Together with
\(\Theta(x^{(0)})\ge-1\) this suffices for both sets.

Since \([2p_3]_m\ne0\), the remaining case is \(2\rho_3>m\), in which
\(\rho_1+\rho_2+2\rho_3=3m\). Here the carry at \(x^{(1)}\) equals
two, so \(\Theta(x^{(1)})\ge2\), and the line contributes at least one
in addition to the term
\[
 C_3(x^{(1)})=\left\lfloor\frac{a+\rho_3}m\right\rfloor,\qquad
 a=M-p_1-p_2-p_3 .
\]
Thus it suffices to exclude the possibility that both \(K_1\) and
\(K_2\) contribute negatively and \(0\le a<m-\rho_3\). For this
purpose we use the residues of the corners to bound the lengths of
the axes from below, and the bound on \(a\) to bound them from above.

Suppose therefore that both contributions are negative and that
\(a<m-\rho_3\). By Lemma~\ref{four:faces}, \(K_2=\{(1,0,2)\}\),
and both corners in the positive directions have support two.
Since neither positive coordinate admits an extension, the corner
in the third direction is \((1,0,3)\), with representative
\(H_2\ee_2\) by the proof of the lemma. The corner in the first
direction is thus \((2,0,1)\), as \((2,0,2)\) cannot be a second
corner in this plane with support two and last coordinate at least two. Write \(p\ee_2\) for the representative
of \((2,0,1)\), where \(0\le p<H_2\) by distinctness of the residues.
Using also the residue of \(z\), we have modulo \(m\)
\[
 \rho_1+\rho_2+2\rho_3\equiv0,\qquad \rho_1+3\rho_3\equiv H_2\rho_2,\qquad
 2\rho_1+\rho_3\equiv p\rho_2 .
\]
Eliminating \(\rho_1\) gives \(\rho_3\equiv(H_2+1)\rho_2\) and
\((p+2)\rho_2+3\rho_3\equiv0\). In particular \(\rho_2\) generates
\(\mathbb Z/m\mathbb Z\), since all three residues are multiples
of \(\rho_2\) and together generate this group. Hence
\[
 m\mid p+2+3(H_2+1),\qquad m\le4H_2+4 ,
\]
and similarly \(m\le4H_1+4\).

The eleven vectors strictly below \(z\) in the coordinatewise order
belong to \(I\), as do
\(2\ee_1,2\ee_2,3\ee_3\), by the two corners above and their
counterparts for \(K_1\). Thus \(m\ge14\), which together with \(m\le4H_i+4\)
for \(i=1,2\) and \(3\ee_3\in I\) gives \(H_i\ge3\) for every \(i\). On the other hand, putting \(b_i'=m-\rho_i\),
we have \(b_1'+b_2'+2b_3'=m\) and \(a<b_3'<m/2\). In particular
\(\rho_1=b_2'+2b_3'>2a\) and similarly \(\rho_2>2a\), so
\(p_1,p_2>m+2a>3a\) and \(p_3>3m/2>3a\). Since \(H_ip_i\le M\),
\[
 0\le\sum_i(H_i-3)p_i\le3M-3(p_1+p_2+p_3)=3a .
\]
It follows that \(H_1=H_2=H_3=3\), and hence \(14\le m\le16\).
But now \(\rho_3\equiv4\rho_2\equiv4\rho_1\) and \(\rho_1\equiv-9\rho_2\)
modulo \(m\), so that \(40\rho_2\equiv0\). Since \(\rho_2\) generates
\(\mathbb Z/m\mathbb Z\), we get \(m\mid40\). This is impossible, since
\(2<40/m<3\) in the indicated range.
\end{proof}

\begin{proof}[Proof of part~(3) of Theorem~\ref{un:main}]
\leavevmode\pdfbookmark[3]{Theorem A, part (3)}{nav.four}%
In view of Proposition~\ref{four:embedding} and
Lemmas~\ref{decision:boundary} and~\ref{lem:shape}, we may assume
that \(5\le e<m\).
Then \(m<c\), so among \(p_1,\ldots,p_d\) at most three are smaller
than \(c\), and we denote their number by \(s\). If \(p_j\ge c\), adding
any positive generator to \(p_j\) gives a weight larger than \(M\),
and hence the only word containing \(j\) is \(\ee_j\).

It suffices to consider the words \(x\) with at least two positive
coordinates, as all other carries in \eqref{eq:integer-carry} vanish.
Writing \(r+1=|\operatorname{supp}x|\), we divide \(\kappa(x)\)
equally among the \(r+1\) words obtained by setting one of these
coordinates equal to zero. Each receives at most \(r/(r+1)\).
A word \(y\) receiving such a share has \(r\) occupied coordinates,
all corresponding to generators smaller than \(c\). There are at
most \(s-r\) possible directions for the removed coordinate, and
in each direction at most \(D_y\) possible positive values, since
\(w(y)+kp_i\le M\) implies \(k\le\lfloor(M-w(y))/m\rfloor=D_y\). Thus the total assigned to \(y\) is at most
\[
 \frac{r(s-r)}{r+1}D_y\le D_y ,
\]
as \(1\le r<s\le3\). On the other hand, choosing any one \(j\)
with \(p_j\ge c\), its line through every such \(y\) consists only
of \(y\), and hence \(C_j(y)=D_y\). Summing over \(y\) proves
the desired inequality by \eqref{eq:integer-carry}.
\end{proof}

\section{An upper bound for \texorpdfstring{\(\lambda\)}{the ratio}}\label{sec:cutoff}
We return to the proof of part~(1) of Theorem~\ref{un:main}. Throughout
Sections~\ref{sec:cutoff}--\ref{sec:count} we assume that \(3\le e<m\)
and specify when we also assume that \(W\le0\). To see why the quotient
\(\lambda=Q/d\) appears naturally here, recall that the mean depth of a word is
\(L/m\), and so the assumption \(W\le0\) gives us
\[
             \E[D]\le\frac{Q-1+1/m}{d+1}<\lambda .
\]
On the other hand, in the normalization of Section~\ref{sec:fixed},
the very same assumption gives
\[
             \Delta\le\frac{(d-1)(m-1)}{2M}<\frac1{2\lambda}.
\]
Thus for small \(\lambda\) the first inequality tells us that most words have
depth zero, whereas for large \(\lambda\) the second tells us that, on average,
the weights at the tops of the coordinate lines are close to \(M\) after
normalization. In this section we use the latter observation
to show that \(\lambda\) is bounded from above by an absolute constant.
In the course of the proof we also obtain a bound on \(\min(Q,d)\) in
terms of the mean rank \(N\) (Lemma~\ref{scp:lengthlemma}), which we
use again in the case where \(\lambda\) is small.

\par\smallskip
Let \(g_i(X)=v_{T_i(X)}\) be the slack at the top of the
\(i\)-coordinate line. Lemmas~\ref{scb:line} and~\ref{scb:reflection} give, with
\(\bar s=\E[|\operatorname{supp}X|]\),
\begin{equation}\label{scp:budget}
 W\le0\ \Longrightarrow\
 B/m<\bar s,\quad \E[D]<\lambda,\quad \E[v]<\lambda+1,
 \qquad t_i\E[X_i]\le\E[v].
\end{equation}
There is also a support bound
\begin{equation}
              N\le (1+2\lambda)\bar s\qquad(W\le0).                     \label{scp:support}
\end{equation}
Indeed, denoting by \(P\) the set of active parents, we have
\(d|P|\le m\bar s+B<2m\bar s\), since there are \(m\bar s\) legal
extensions and every \(y\in P\) satisfies \(D_y\ge1\). On the other
hand, by counting the repeated occurrences at their parents, we get
\(m(N-\bar s)\le Q|P|\), which gives \eqref{scp:support}. To see the
last count, note that a child \(x\) with \(x_i>0\) contributes
\(x_i-1=y_i\) repetitions in direction \(i\) at \(y=x-\ee_i\), and
summing over the legal directions at \(y\) gives at most \(n_y\le Q\).

We next observe that if, on average, a positive proportion of the
weight comes from generators of bounded cost, then the number of
occurrences of such generators is large in terms of \(Q\). Counting
the absent labels at the active parents and applying
\eqref{scb:packingineq} then gives us a lower bound on \(B\), as follows.

For \(T>1\) let \(f_T=Q^{-1}\E\!\left[\sum_{i:t_i\le T}t_iX_i\right]\) and
\(H_\lambda=(1+\lambda)(1+2\lambda)\). For \(\eta>0\),
\begin{equation}
 f_T\ge\eta,\quad Q\ge 2TH_\lambda/\eta
 \quad\Longrightarrow\quad
 \frac B{mQ}\ge\frac{\lambda\eta^2}{4T^2H_\lambda^2}.                  \label{scp:lightlower}
\end{equation}
Here we do not need the sign of \(W\). Take \(P\) to be the set
of active parents and use all \(d\) labels. The weighted edge count gives
\(|P|\ge mN/(d+Q)\). The active parents form a down-set. For uniform
\(y\in P\) and uniform coordinate \(i\), conditional on its coordinate line
of length \(l+1\), the mean coordinate is \(l/2\) and the zero fraction is
\(1/(l+1)\). Averaging first over the coordinate at each point gives
\(\E[y_i]\le Q/d=\lambda\). Thus \(\E[l]\le2\lambda\) and Jensen gives for the number \(J=\sum_{y\in P}(d-|\operatorname{supp}y|)\) of absent labels at active parents
\(J\ge d|P|/(1+2\lambda)\ge mN/H_\lambda\). Since \(N\ge\eta Q/T\),
\(J\ge2m\), and \eqref{scb:packingineq} gives \(B\ge J^2/(4dm)\).
This proves \eqref{scp:lightlower}.

\par\smallskip
\pdfbookmark[2]{Two frequencies of a sum of independent costs}{methods.frequencies}%
At two points in the proof we use the fact that a sum of two or more
independent copies of a random variable cannot be too close in
distribution, up to translation and reflection, to the uniform law
\(\mathcal U_m\) on \(0,1/m,\ldots,(m-1)/m\). In order to see this,
denote by \(\phi(s)=\E[e^{isY}]\) the \term{characteristic function}
of a random variable \(Y\). For the uniform distribution in question,
\(\phi(2\pi)=0\), whereas \(|\phi(\pi)|\ge2/\pi\), and the point of the
following lemma is that for a sum of independent copies the values
at these two frequencies satisfy an inequality which excludes this
possibility even approximately. Note that here we consider the sum
on the real line, as passing to the fractional part may change the value of the characteristic function at \(\pi\).

\begin{lemma}\label{prob:frequencies}
Let \(m\ge2,\ r\ge2\) be integers and let
\(V=a-Y_1-\cdots-Y_r\), where \(a\) is constant and the \(Y_j\)
are independent copies of a finitely supported real variable \(Y\).
\begin{enumerate}
\item The law of \(V\) has total variation distance greater than
\(1/100\) from \(\mathcal U_m\).
\item If the conditional law of \(V\) on an event \(E\) of positive
probability has distance at most \(10^{-4}\) from \(\mathcal U_m\),
then \(\PP[E]<49/50\).
\end{enumerate}
\end{lemma}
\begin{proof}
By independence \(|\E[e^{isV}]|=|\phi(s)|^r\). We first show that
\[
 |\phi(s)|^r\ge3/5\quad\Longrightarrow\quad|\phi(2s)|^r\ge1/25 .
\]
Multiplying \(e^{isY}\) by a suitable complex number of modulus one,
we obtain a random variable \(Z\) whose expectation is \(|\phi(s)|\).
Since \(\mathrm{Re}(Z^2)=2(\mathrm{Re}\,Z)^2-1\), by Jensen's inequality
we have \(|\phi(2s)|\ge2|\phi(s)|^2-1\). Moreover, by differentiating
we see that \(h(x)=\log(2(3/5)^{2x}-1)\) is concave on \([0,1/2]\),
and so, as \(h(0)=0\), we get \(rh(1/r)\ge2h(1/2)\). Exponentiating
this inequality gives \((2(3/5)^{2/r}-1)^r\ge(2\cdot3/5-1)^2=1/25\),
as desired.

For the grid, summing a geometric progression gives
\[
 \left|\frac1m\sum_{j=0}^{m-1}e^{isj/m}\right|=
 \begin{cases}
  1/(m\sin(\pi/(2m)))\ge2/\pi>7/11,&s=\pi,\\
  0,&s=2\pi .
 \end{cases}
\]
Here \(\pi<22/7\) follows, for instance, by polynomial division in
\(\int_0^1x^4(1-x)^4/(1+x^2)\,dx=22/7-\pi>0\).
Changing a law by total variation \(\epsilon\) changes either
complex average by at most \(2\epsilon\), by the triangle inequality.

In (1), a distance at most \(1/100\) therefore gives
\(|\phi(\pi)|^r>7/11-2/100>3/5\) and
\(|\phi(2\pi)|^r\le2/100<1/25\).
In (2), if \(\PP[E]\ge49/50\), the contribution from its complement
has modulus at most \(1/50\). Hence
\[
 |\phi(\pi)|^r>\tfrac{49}{50}(7/11-2\cdot10^{-4})-\tfrac1{50}
 >\tfrac35,\qquad
 |\phi(2\pi)|^r\le2\cdot10^{-4}+\tfrac1{50}<\tfrac1{25}.
\]
Both conclusions are impossible.
\end{proof}

\par\smallskip
We next give an estimate comparing the costs of the generators,
which we apply three times with different choices of the scale.
Recalling the notation \(b_i=p_i/M=t_i/Q\), \(Z=v/Q\) and
\(\nu_i=b_i\E[X_i]\), denote by \(z_i=g_i/Q\) the normalized slack
at the top in direction \(i\). By reflection we have
\(\nu_i=\E[Z-z_i]\), and since \(Z+\sum_i b_iX_i=1\) we also have
\(\sum_i\nu_i=1-\E[Z]\).

We measure the variation of the top slacks by
\[
 A=\frac1d\sum_{i,j}\E[|z_i-z_j|].
\]
Two useful bounds are
\begin{equation}\label{scp:topspread}
 A\le 2\min\left(\Delta,\frac{B/m+d\PP[D>0]}Q\right),
 \qquad \sum_i|\nu_i-1/d|\le A+\E[Z].
\end{equation}
Indeed \(\sum_i\E[z_i]=\Delta\). For the other bound note that
all \(g_i=u\) when \(D=0\), and otherwise
\(|g_i-u|\le\lfloor g_i\rfloor+1\). Counting each line top with
its length gives \(\sum_i\E[\lfloor g_i\rfloor]=B/m\).
Finally \(|\nu_i-\nu_j|\le\E[|z_i-z_j|]\). Average over \(j\)
and use \(\sum_j\nu_j=1-\E[Z]\).

In order to compare a step of size \(b_i\) with a smaller step of size
\(b_j\), we apply the identity along coordinate lines to a function
which vanishes after one step of size \(b_i\). The advantage of the
quadratic function appearing in the proof is that it gives us
precisely the relative difference \(1-b_j/b_i\), up to an error which
we bound in terms of the mean slack and the variation of the \(z_i\)'s.
More precisely, we claim that for every \(t>0\),
\begin{equation}\label{scp:quadratic}
 \frac1{d^2}\sum_{i:b_i\ge t}\sum_j(1-b_j/b_i)_+
 \le A+\sum_j|\nu_j-1/d|+\frac{2\E[Z]}t .
\end{equation}
To prove this, apply \eqref{scb:parts} to a function \(F\) of
the normalized slack. Counting line tops as above gives
\begin{equation}\label{eq:linechange}
 d\E[F(Z)]-\sum_j\E[F(z_j)]
 =\sum_j\E\big[X_j(F(Z+b_j)-F(Z))\big].
\end{equation}
Fix \(i\) and put \(a=b_i\). Use \(F(x)=x(1-x/a)_+\).
On \([0,\infty)\) it is \(1\)-\term{Lipschitz}, meaning that
\(|F(x)-F(y)|\le |x-y|\), and satisfies
\[
 F(x+y)\ge F(x)+F(y)-2xy/a\qquad(x,y\ge0).
\]
Indeed, writing \(F(x+y)=x(1-(x+y)/a)_++y(1-(x+y)/a)_+\),
we bound the first term from below by \(F(x)-xy/a\) and the second
by \(F(y)-xy/a\), since the positive part is \(1\)-Lipschitz. Thus the right side of \eqref{eq:linechange}
is at least \(\sum_j\nu_j(1-b_j/a)_+-2\E[Z]/a\), since
\(\sum_jb_jX_j\le1\).
The choice \(a=b_i\) is useful on the left. As \(Z-z_i\) is
a nonnegative integer multiple of \(a\), we have \(F(Z)\le F(z_i)\).
The left side is therefore at most \(\sum_j\E[|z_i-z_j|]\).
Replace \(\nu_j\) by \(1/d\), sum over \(i\) with \(b_i\ge t\)
and divide by \(d\). This proves \eqref{scp:quadratic}.

Suppose now that fractions at least \(\alpha,\beta>0\) of the
\(b_i\)'s are respectively at least and at most \(t\).
For a cost below \(t\), compare it with all the costs at least \(t\).
For one above \(t\), compare it with all those at most \(t\).
Each comparison contributes at least the relative deviation of that
cost from \(t\) to the double sum. Applying \eqref{scp:quadratic}
separately on the two sides gives
\begin{equation}\label{eq:relative}
 \frac1d\sum_i\left(1-\frac{\min(b_i,t)}{\max(b_i,t)}\right)
 \le\left(\frac1\alpha+\frac1\beta\right)
 \left(A+\sum_j|\nu_j-1/d|+\frac{2\E[Z]}t\right).
\end{equation}

We can now explain why, in the case \(Q\le d\), it suffices to bound
the mean rank. Indeed, assuming that both \(d\) and \(Q\) are large with
respect to \(N^2\), we show that almost all the words have the same
rank \(r\). By ordering the summands of such a word at random and
replacing them successively by independent choices, we then get
a contradiction to Lemma~\ref{prob:frequencies}. The appearance
of \(N^2\) in this argument comes from the fact that we make at most
\(5\max(N,1)\) replacements, and even before conditioning on legality
the estimate for the error involves the square of the number of
replacements divided by the number of available labels.

\begin{lemma}\label{scp:lengthlemma}%
\leavevmode\pdfbookmark[2]{Lemma \getrefnumber{scp:lengthlemma}}{nav.scp.lengthlemma}%
If \(3\le e<m\) and \(W\le0\), then
\(\min(d,Q)<10^9\max(1,N)^2\).
\end{lemma}
\begin{proof}
Put \(H=\max(1,N)\), \(Z_1=10^9H^2\), and suppose \(d,Q\ge Z_1\).
We use \(b_i,Z,\nu_i\) as in \eqref{scp:normalizedidentities},
so \(Qb_i=t_i\) and \(QZ=v\). Since \(L/m\le Q/(d+1)\),
\[
 \E[Z]\le 1/(d+1)+1/Q,\qquad \sum_i\nu_i=1-\E[Z],\qquad
                  \nu_i\le2/(d+1).
\]
For the last inequality, note that \(Q\nu_i=\E[v-g_i]\), where the
integrand vanishes when \(D=0\) and is at most \(D+1\) otherwise.
Since the labels with \(b_i<1/(4H)\) contribute at most
\(N/(4H)\le1/4\) to the mean normalized weight, the above bounds imply
that at least \(d/4\) labels satisfy \(b_i\ge1/(4H)\). Now, at any point
admitting such an extension we have \(D\ge Q/(4H)-1\), whereas at
any other point of positive depth at least \(d/4\) extensions are
blocked. Thus, using \(B/m<H\) from \eqref{scp:budget} and denoting
\(P=\PP[D>0]\), we get
\[
 P\le\frac{\E[D]}{Q/(4H)-1}+\frac{4B}{md}\le\frac{12H}{d}.
\]
Consequently \eqref{scp:topspread} gives \(A\le26H/Q\) and
\(\sum_i|\nu_i-1/d|\le27H/Q+1/d\).

Take the \(\lceil d/4\rceil\)-th largest \(b_i\) as \(T\), so
\(T\ge1/(4H)\). Put \(\omega_i=1-\min(T,b_i)/\max(T,b_i)\).
By \eqref{eq:relative} with \(t=T,\ \alpha=1/4,\ \beta=3/4\),
using \(\E[Z]\le2/Z_1\), we have
\[
 \frac1d\sum_i\omega_i\le
 (4+4/3)(26+28+16)H/Z_1<440H/Z_1 .
\]

Let \(G=\{i:T/2\le b_i\le2T\}\) have \(b\) labels, \(k=d-b\).
Then \(k/d\le880H/Z_1\), and
\[
 \E[|1-T n_G|]\le \E[Z]+\sum_{i\notin G}\nu_i+
       \sum_{i\in G}2\nu_i\omega_i\le3600H/Z_1 .
\]
Here \(n_G=\sum_{i\in G}X_i\) and \(\nu_i\le2/(d+1)\).
With probability at least \(1-57600H^2/Z_1\) the integer \(n_G\) lies
within \(1/4\) of \(1/T\), by Markov's inequality. The probability is positive and the interval has length \(1/2\),
so there is exactly one such integer \(r\). Since \(1/(4H)\le T\le1\),
we have \(1\le r\le5H\). The event that some outside block
\(b_iX_i\) is at least \(T/4\) has probability at most
\((4/T)(2k/d)\le28160H^2/Z_1\). At a depth-zero point any smaller occupied
outside block can be removed, producing a point with \(D\ge1\) and
\(Z<1/Q+T/4<T/2\). All \(G\)-extensions are blocked there. Each base admits
at most \(k\) such terminal descendants, since \(t_i>1\) on each axis.
Each such base contributes at least \(b\) to the weighted count \(B\),
so there are at most \(B/b\) possible bases. The probability of a
terminal word with such a block is at most \(kB/(mb)\le881H^2/Z_1\),
using \(B/m<H\) and \(k/d\le880H/Z_1\).
Including \(P\le12H/d\), the total excluded probability is at most
\[
 (57600+28160+881+12)H^2/Z_1<10^{-3}.
\]
This explains the choice of \(10^9\), as we only need an integer larger than
\(10^3(57600+28160+881+12)\) in this estimate. In particular, the family \(C\)
given below satisfies
\[
 C=\{x\in I:n_x=r,\ \operatorname{supp} x\subseteq G\},\qquad |C|/m>0.999 .
\]
If \(r=1\), then \(d\ge |C|>0.999m\), contrary to
\eqref{un:dense}.

We may thus assume that \(r\ge2\). Note that every immediate parent
\(y\) of a word of \(C\) satisfies \(D_y\ge QT/2-1\ge Q/(9H)\), and
that every legal \(G\)-extension of \(y\) belongs to \(C\). Denoting by
\(A_y\) the total weight of these legal extensions, where the weight
of label \(i\) is \(1+y_i\), we get \(\sum A_y=r|C|\), and the corresponding
missing weight is \(J=\sum_y(b+r-1-A_y)\le9HB/Q\).

Choosing a word uniformly in \(C\) and ordering its \(r\) occurrences
uniformly, the probability of obtaining \(y\) by deleting a given slot
is \(A_y/(r|C|)\). Moreover, by Lemma~\ref{scb:kernel}, given the
remaining slots, the deleted label has the proposal law
\((1+y_i)/(b+r-1)\) conditioned on legality.
The proposal is within \(r/b\) of uniform on \(G\) in total variation,
since its empirical part has mass \((r-1)/(b+r-1)\). Conditioning
costs the rejected mass \(r_y^G=1-A_y/(b+r-1)\), with
\[
 \E[r_y^G]=\sum_y\frac{A_y}{r|C|}\frac{b+r-1-A_y}{b+r-1}
 \le\frac{J}{r|C|}.
\]

Write \((J_1,\ldots,J_r)\) for the original ordered labels, and let
\(\widetilde J_1,\ldots,\widetilde J_r\) be independent uniform
\(G\)-labels, independent also of the original tuple. Replace the first \(i\) labels by the new ones, writing
\[
 T^{(i)}=(\widetilde J_1,\ldots,\widetilde J_i,J_{i+1},\ldots,J_r),
 \qquad 0\le i\le r.
\]
For the comparison of \(T^{(i-1)}\) and \(T^{(i)}\), condition on
all the original labels except \(J_i\), together with
\(\widetilde J_1,\ldots,\widetilde J_{i-1}\). The parent
\(y=\sum_{j\ne i}\ee_{J_j}\) is therefore known. The independent
replacement labels do not change the conditional law of \(J_i\),
which is the legal proposal law already described. The two conditional
laws differ only at slot \(i\), by at most \(r_y^G+r/b\) in
total variation. Writing \(\mathcal L(T)\) for the law of a tuple,
averaging and using the triangle inequality gives
\[
 \|\mathcal L(T^{(0)})-\mathcal L(T^{(r)})\|_{\TV}
 \le\sum_{i=1}^r\E[r_y^G+r/b]
 \le J/|C|+r^2/b.
\]
Thus the original tuple law is within the stated distance of the
independent law.

For \(r\) independent uniform draws from \(G\), denote the resulting
costs by \(Y_1,\ldots,Y_r\), with repetitions allowed.
Since slack is a function of the tuple, the law of \(Q-\sum_jY_j\)
is within
\[
                 J/|C|+r^2/b+(1-|C|/m)+P<1/100
\]
in total variation of the uniform \(m\)-grid in \([0,1)\). Here we first
remove conditioning on \(C\), and then replace slack \(v\) by
its phase \(u\). These differ only at \(D>0\). Indeed \(b>d/2\),
\(|C|>m/2\), \(B/m<H\), and \(r\le5H\), so
\(J/|C|\le18H^2/Q\) and \(r^2/b\le50H^2/d\). Together with the
last two errors this gives at most \(10^{-3}+80H^2/Z_1<1/100\).
This contradicts Lemma~\ref{prob:frequencies}(1).
\end{proof}

In the following lemma we consider the case where many of the
generators are so large that no two of them can appear in the same
factorization of an Ap\'ery element. The bound on these generators comes from the observation that a word of depth zero
has weight at least \(M-m+1\), and so, upon retaining at least half
of its weight, we cannot add any generator larger than
\(M-(M-m+1)/2\). We use the contribution of these blocked extensions
to \(B\) to account for the carries in adding residues
modulo \(m\).

\begin{lemma}\label{scp:high}
If \(3\le e<m\) and at least half of \(p_1,\ldots,p_d\) exceed
\((M+m-1)/2\), then \(W>0\).
\end{lemma}
\begin{proof}
We call the \(b\) directions corresponding to these generators
\term{high} and the remaining \(k=d-b\) directions \term{low}, so
that \(k\le b\). Since any word of \(I\) contains at most one high
occurrence, we have \(k\ge1\), as otherwise \(m=d+1=e\). Recall
from \eqref{eq:integer-carry} that
\[
 W\ge B-\sum_{x\in I}\kappa(x),\qquad
 \kappa(x)\le (|\operatorname{supp}x|-1)_+ .
\]

It remains to account for the carries using only the high directions
in \(B\). Let \(\mathcal H\) be the words containing a high occurrence,
and call every other word a \term{core word}. A high word \(x\) has a
unique high label, denoted by \(h(x)\). Write \(s(x)\) for the number
of occupied low coordinates and \(a_H(y)\) for the number of legal
high extensions at a core word \(y\).

Partition the positive-depth core words into \(\mathcal C_0\), those
with no legal high extension, and \(\mathcal C_+\), those with at least
one. Write \(\mathcal T\) for the terminal core words. The contribution
of the high directions to \(B\) is exactly
\begin{equation}\label{eq:high-capacity}
 B_H=(b+1)\sum_{z\in\mathcal H}D_z
       +b\sum_{z\in\mathcal C_0}D_z
       +\sum_{y\in\mathcal C_+}(b-a_H(y))D_y\le B.
\end{equation}
Indeed all high extensions at a high word are blocked, and the
occupied high direction has weight two. At a core word every high
direction has weight one. Terminal core words contribute zero.

\smallskip
At each core word \(y\) of positive depth we divide \(\kappa(y)\) equally among
the \(b\) high directions, leaving the corresponding share at \(y\) if the
extension is blocked and assigning it to the child otherwise. Thus, in addition to
its own carry, a high word can receive a share from precisely one parent, giving
it the charge
\[
 c_H(x)=\kappa(x)+\frac{\kappa(x-\ee_{h(x)})}{b}
 \qquad(x\in\mathcal H).
\]
The parent in this formula has positive depth, since deleting a
high occurrence increases slack by more than one. A core word in
\(\mathcal C_+\) retains the charge
\[
 c_+(y)=\frac{b-a_H(y)}b\,\kappa(y).
\]

For a terminal core word \(x\) with \(s(x)\ge2\), choose one occupied
coordinate with largest block \(x_ip_i\), breaking ties by label order.
Let \(\mathcal A(x)\) consist of the \(s(x)-1\) bases obtained by clearing
one of the other occupied coordinates. Give each such base
\(\kappa(x)/(s(x)-1)\le1\). Every receiving base \(z\) has positive depth
and satisfies
\[
 w(z)\ge w(x)/2\ge(M-m+1)/2.
\]
It therefore has no high extension, so it belongs to \(\mathcal C_0\).
A word in \(\mathcal T\) with \(s(x)\le1\) has zero carry. The total
charge at \(z\in\mathcal C_0\) is consequently
\[
 c_0(z)=\kappa(z)+
 \sum_{\substack{x\in\mathcal T,\ s(x)\ge2\\z\in\mathcal A(x)}}
          \frac{\kappa(x)}{s(x)-1}.
\]
These assignments preserve every source carry. In particular,
\begin{equation}\label{eq:high-conservation}
 \sum_{x\in I}\kappa(x)
 =\sum_{x\in\mathcal H}c_H(x)
  +\sum_{z\in\mathcal C_0}c_0(z)
  +\sum_{y\in\mathcal C_+}c_+(y).
\end{equation}
For a positive-depth core word its \(b\) shares are split between
its own charge and the charges of its high children. For a terminal
core word all its charge is sent to \(\mathcal C_0\). Thus the three
sums do not omit or duplicate any share.

\smallskip
We now compare these contributions with \(B_H\). For a high word \(x\), its own carry is at most \(s(x)\), and the
incoming share is at most \((s(x)-1)_+/b\). Since \(s(x)\le k\),
\[
 c_H(x)\le\left(1+\frac{k-1}{kb}\right)s(x).
\]
Clear each occupied low coordinate of a high word. The resulting
base is still high, and on any fixed low axis it has at most \(D_z\)
strict descendants, since each step costs more than one. Hence
\[
 \sum_{x\in\mathcal H}c_H(x)
 \le\left(k+\frac{k-1}{b}\right)\sum_{z\in\mathcal H}D_z.
\]
The coefficient is strictly smaller than \(b+1\), since \(k\le b\).

A fixed receiving base \(z\in\mathcal C_0\) receives at most one unit
from each missing low axis, since a line contains at most one terminal
word. Indeed, its slack changes by more than one per step. Thus its
incoming charge is at most \(k-s(z)\). A receiving base still has
an occupied low coordinate, so adding its own carry gives
\[
 c_0(z)\le(s(z)-1)+(k-s(z))=k-1<b\le bD_z.
\]
If there is no incoming charge, the same bound follows directly from
\(\kappa(z)\le(s(z)-1)_+\le k-1\).
Finally, for \(y\in\mathcal C_+\),
\[
 c_+(y)\le(b-a_H(y))\frac{k-1}{b}
          \le(b-a_H(y))D_y,
\]
with a strict inequality whenever a high direction is blocked there.
Combining these bounds with \eqref{eq:high-conservation} and
\eqref{eq:high-capacity} accounts for all carries.

\smallskip
It remains to verify strictness. If any high word has positive depth, then the first capacity
comparison is strict. Otherwise no nonzero core word admits a high
extension, since such an extension has a high unit divisor of
positive depth. Now, as \(m>e\), the diagram contains a word of rank
at least two, which under our assumption is necessarily a core word.
By deleting one occurrence we get a nonzero core word of positive
depth in \(\mathcal C_0\), where the capacity comparison is strict.
Thus in either case
\[
 B\ge B_H>\sum_{x\in I}\kappa(x).
\]
The earlier inequality \(W\ge B-\sum_x\kappa(x)\) now gives \(W>0\).
\end{proof}

\par\smallskip
It is interesting to note that the value \(3/4\) appearing in the
proof of Lemma~\ref{lem:geometric-deficit} appears here as well.
To see why this is the case, suppose for the moment that all the steps
\(db_i\) are very small and that the slack at the tops of the lines
is negligible. Denoting \(Y=dZ\) and summing along the lines, we get
the approximate identity
\[
             \E[\min(Y,t)]\simeq\PP[Y<t].
\]
Since away from the atoms the derivative of the left hand side is
\(1-\PP[Y<t]\), this suggests that \(\PP[Y\ge t]\) is close to \(e^{-t}\).
Now, translating the diagram by a distance \(u\) in two directions,
in the same units as \(Y\), gives rise to the expression
\(3e^{-u}-2e^{-2u}\), which equals \(9/8\) for \(u=\log(4/3)\). On the
other hand, the injectivity of the residues gives an upper bound of
one up to an error, and the purpose of the estimates in the following
proof is to bound the total error by less than \(1/8\).

\begin{lemma}\label{scp:smallstep}
If \(W\le0\), \(d\ge2000\), and \(\lambda\ge5000\), then more than
\(d/1000\) indices satisfy \(db_i>10^{-6}\).
\end{lemma}
\begin{proof}
Write \(\operatorname{Lip}(f)\) for the least Lipschitz constant
of \(f\). Put \(Y=dZ\). Equation \eqref{scp:normalizedidentities} implies
\(\Delta<1/(2\lambda)\le10^{-4}\).
Apply \eqref{eq:linechange} to \(z\mapsto F(dz)\) and divide by \(d\).
For a Lipschitz \(F\) with \(F(0)=0\), the top terms have total
absolute contribution at most
\(d^{-1}\sum_i\operatorname{Lip}(F)\E[d\,z_i]=\operatorname{Lip}(F)\Delta\).
Hence
\[
 \left|\E[F(Y)]-\E\!\left[\sum_i b_iX_i
            \frac{F(Y+db_i)-F(Y)}{db_i}\right]\right|
 \le\operatorname{Lip}(F)\Delta.
\]
Suppose at most \(d/1000\) increments \(db_i\) exceed
\(\eta=10^{-6}\). Their total \(\nu_i\) is at most
\((1+\Delta)/1000\). For \(t\ge0\) use \(F(y)=\min(y,t)\), and put
\[
 A(t)=\E[\min(Y,t)],\qquad P(t)=\PP[Y<t].
\]
The difference quotient is between zero and one and vanishes for
\(Y\ge t\). Since \(\sum_i b_iX_i=1-Z\), this gives
\(A(t)\le P(t)+\Delta\). Now use the cutoff \(t+\eta\).
On \(Y<t\) every increment at most \(\eta\) has difference quotient
one. Hence
\[
 A(t+\eta)\ge P(t)-\E[Z]-(1+\Delta)/1000-\Delta .
\]
As \(A(t+\eta)\le A(t)+\eta\) and
\(\E[Z]=(1+\Delta)/(d+1)\), we get
\[
 |P(t)-A(t)|
 \le\eta+\Delta+(1+\Delta)\bigl(1/(d+1)+1/1000\bigr)<1/500 .
\]

The function \(A\) is continuous and piecewise linear with
\(A(0)=0\) and \(A'=1-P\) away from the finitely many atoms.
Thus \(|A'+A-1|<1/500\). Multiplying by \(e^t\) and integrating
on the linear pieces gives
\[
 |A(t)-(1-e^{-t})|\le(1-e^{-t})/500 .
\]
We conclude that \(|\PP[Y\ge t]-e^{-t}|<1/200\) for every \(t\ge0\).

We now compare this estimate with the restriction coming from the
residue classes. As in the proof of Lemma~\ref{lem:geometric-deficit},
given three translates of \(I\), any two points which belong to at
least two of the translates lie in one of them together. Since the
map \(\psi(x)=\sum_i p_ix_i\bmod m\) is injective on each translate,
there are at most \(m\) points which belong to at least two of them.

Fix \(u,\epsilon>0\), choose uniformly an ordered pair of distinct
labels \(i,j\) independently of \(X\), and denote
\(k_s=\lceil u/(db_s)\rceil\) for every label \(s\). Including the
choice of the pair in the probabilities, we obtain
\[
 p:=\PP[X_i\ge k_i]
   \ge\PP[Y\ge u+\epsilon]-\Delta/\epsilon,
 \qquad
 p_2:=\PP[X_i\ge k_i,X_j\ge k_j]\le\PP[Y\ge2u].
\]
Indeed \(db_iX_i\) has the law of \(Y-dZ(T_i(X))\), and
\(\E_{X,i}[dZ(T_i(X))]=\Delta\), so Markov's inequality gives the
first bound. For the second, fix \(i,j\). Subtracting the fixed vector
\(k_i\ee_i+k_j\ee_j\) from words in the event defining \(p_2\)
is injective. The image lies in \(I\) by the down-set property,
and \(Y\) increases by \(d(k_ib_i+k_jb_j)\ge2u\). Apply the
three-translate count to \(I,I+k_i\ee_i,I+k_j\ee_j\). The sum of the three
pairwise intersection sizes, less twice the size of the triple intersection,
counts the points that belong to at least two translates. The two
intersections with \(I\) each contribute \(mp\) on average, and the triple
intersection contributes \(mp_2\). For the third pair, translate back by
\(k_i\ee_i\). This counts the words with \(X_j\ge k_j\) for which
\(X-k_j\ee_j+k_i\ee_i\) belongs to \(I\).
Consequently
\[
 3p-2p_2-1\le
 \PP[X_j\ge k_j,\ X-k_j\ee_j+k_i\ee_i\notin I].
\]
On this event we can make at most \(k_i-1\) steps in direction
\(i\) from \(x'=X-k_j\ee_j\), by the down-set property. Thus
\[
 Z(T_i(x'))\ge Z(X)+k_jb_j-(k_i-1)b_i>Z(X),
\]
since \(k_jb_j\ge u/d>(k_i-1)b_i\).
If \(Y=dZ(X)\ge\epsilon\), the translated point therefore satisfies
\(dZ(T_i(x'))>\epsilon\). For each fixed pair \(i,j\) the translation
is injective. Counting its image in \(I\), then averaging over \(i,j\)
and using Markov's inequality, bounds the last probability by
\(\PP[Y<\epsilon]+\Delta/\epsilon\).
Combining these estimates we get
\[
 3\PP[Y\ge u+\epsilon]-2\PP[Y\ge2u]-1
       \le\PP[Y<\epsilon]+4\Delta/\epsilon.
\]
As in the volume computation, \(3e^{-u}-2e^{-2u}\) attains its
maximum at \(e^{-u}=3/4\), and so we take \(u=\log(4/3)\) and
\(\epsilon=1/100\). Substituting the probabilities for the exponential
law of mean one, we get for the left hand side minus \(\PP[Y<\epsilon]\)
the value \((13/4)e^{-\epsilon}-25/8\ge37/400\), where we use
\(e^{-x}\ge1-x\). Since the error in replacing the three probabilities
is at most \(6/200\) and \(4\Delta/\epsilon<4/100\), this contradicts
the preceding inequality.
\end{proof}

\par\smallskip
Both here and in Proposition~\ref{scp:pos} we consider a large set
\(G\) of labels whose costs are comparable, and need a bound on the
number of occupied coordinates corresponding to labels outside \(G\).
Let \(b=|G|>0,\ k=d-b\), and suppose every word has at most \(l\)
occurrences from \(G\). Write \(s_0(x)=|\operatorname{supp}x\setminus G|\)
and \(\bar s_0=\E[s_0(X)]\). For \(a>0\) with \(t_i\ge1+a\)
on \(G\), we have
\begin{equation}\label{eq:outsidesupport}
 \bar s_0\le \frac{2l}{b}\bar s_0+\frac{3k}{b}\frac Bm
                +\frac Qa\sum_{i\notin G}\nu_i .
\end{equation}
Indeed, if at least \(b/2\) extensions in \(G\) are legal,
each of their children has the same \(s_0\). Counting by children
gives the first term, since each child has at most \(l\) such parents.
At every other word of positive depth the contribution to \(B\)
is at least \(b/2\) and \(s_0\le k\).

At a word of depth zero, count each occupied \(i\notin G\)
with \(x_it_i\ge a\) using its cost. This gives the last term.
For a smaller block delete all \(x_i\) occurrences of \(i\).
The resulting word \(y\) has positive depth and slack less than
\(1+a\), so it blocks every direction in \(G\). For given \(y,i\)
there is at most one such word of depth zero, since \(t_i>1\).
These blocks therefore contribute at most \(kB/(bm)\) to the
mean. Together with the positive-depth words this gives the
second term.

\par\smallskip
We can now prove the desired upper bound on \(\lambda\). In the proof we
distinguish between two cases according to the size of a \term{median} \(H\) of
the normalized increments \(db_i\), i.e., a number \(H\) such that at least half
of the increments are at most \(H\) and at least half are at least \(H\). When
\(H\) is small we count the labels missing at the parents, whereas when \(H\) is
large we use reflection to show that most of the increments are close to \(H\). In
both cases we apply Lemma~\ref{scb:packing} to obtain a lower bound on the number
of blocked extensions, using Lemma~\ref{scp:high} in the case where a word
contains at most one of the relevant labels.

For \(d>2\cdot10^{21}\) the argument rules out
\(\lambda>10^{50}\). For the remaining
dimensions we use the much coarser estimate
\(\lambda<(10^6d)^{10d}\) from Section~\ref{sec:fixed}. Substituting \(2\cdot10^{21}\) for \(d\) in the latter bound
accounts for the size of \(\highratio\).

\begin{proposition}\label{scp:linear}%
\leavevmode\pdfbookmark[2]{Proposition \getrefnumber{scp:linear}}{nav.scp.linear}%
Put \(\highratio=10^{10^{30}}\). Every \(S\in\Ec\) satisfies \(\lambda<\highratio\).
\end{proposition}
\begin{proof}
Fix \(S\in\Ec\). Recall from \eqref{scp:normalizedidentities}
that \(\Delta<1/(2\lambda)\). It follows that
\[
 A\le2\Delta,\qquad
 \sum_i|\nu_i-1/d|\le\Delta+\frac{|d\Delta-1|}{d+1}
                    \le2\Delta+1/d .
\]
Here we use \eqref{scp:topspread} for the first inequality and
\(\nu_i=(1+\Delta)/(d+1)-\Delta_i\) for the second.

In order to bound from below the expected number of occupied
coordinates in a set \(G\), we consider, for \(a>0\), the function
\(F(x)=\min(x,a)\), which satisfies \(F(x+y)\ge F(x)+F(y)-xy/a\)
for \(x,y\ge0\). When \(x,y\le a\)
this follows from \((a-x)(a-y)\ge0\), and otherwise it is immediate.
By \eqref{eq:linechange} and \(F\ge0\),
\begin{equation}\label{scp:scale}
 d\E[F(Z)]\ge \sum_i\nu_i\min(1,a/b_i)-\E[Z]/a.
\end{equation}
Reflection gives \(\E[F(Z-z_i)]=\E[F(b_iX_i)]\le a\PP[X_i>0]\).
Since \(F(Z)\le F(Z-z_i)+z_i\), summing on \(G\) gives
\begin{equation}\label{scp:reflect}
 a\E[s(X)]\ge |G|\E[F(Z)]-\Delta,\qquad
 s(x)=|\operatorname{supp}x\cap G|.
\end{equation}

Suppose for a contradiction that \(\lambda\ge\highratio\).
Lemma~\ref{scp:unsigned} forces \(d>2\cdot10^{21}\), since otherwise
\(\log_{10}\lambda<10d(6+\log_{10}d)<10^{30}\).
In what follows we only use \(d>2\cdot10^{21}\) and \(\lambda>10^{50}\),
which in the first case give \(J>2m\) and \(B>dm\), respectively.
Denoting by \(H\) a median of the \(db_i\)'s, we distinguish between
two cases according to whether \(H\le H_0=10^7\) or \(H>H_0\), where
the choice of \(H_0\) ensures that in the second case
\(2(1+\Delta)/H<2.1\cdot10^{-7}\) in \eqref{eq:relative}.
For each set \(G\) below put \(b=|G|\). Let \(P\) consist of
the parents with at least one legal \(G\)-extension, write \(a(y)\)
for their number of legal \(G\)-extensions and put
\(J=\sum_{y\in P}(b-s(y))\).
Counting legal \(G\)-edges gives \(b|P|\ge m\E[s(X)]\).

\smallskip
Assume first that \(H\le H_0\) and take \(a=2H_0/d\). Since at least half of the
\(b_i\)'s are at most \(a\), by \eqref{scp:scale} we get
\[
 d\E[F(Z)]\ge\tfrac12-2\Delta-1/d-(1+\Delta)/(2H_0)>0.49 .
\]
Take \(G=\{i:db_i>10^{-6}\}\), so \(b>d/1000\) by
Lemma~\ref{scp:smallstep}. By \eqref{scp:reflect},
\[
 \frac{|P|}m\ge\frac{\E[s(X)]}{b}
 \ge\frac{0.49-1000\Delta}{2H_0}>10^{-8}.
\]

The set \(P\) is a down-set. For independent uniform \(y\in P\)
and \(i\in G\), we have \(\PP[y_i=0]\ge1/(1+2\E[y_i])\). Indeed on a line of length \(l+1\) the absence probability is
\(1/(l+1)\) and the mean coordinate is \(l/2\). Apply Jensen's inequality over directions and lines, weighting
each line by its number of points. Since \(\sum_{i\in G}y_i\le10^6d\) pointwise,
\(\PP[y_i=0]\ge1/(1+2\cdot10^9)>4\cdot10^{-10}\). Since \(J=b|P|\PP[y_i=0]\),
\[
 J>10^{-3}d\cdot10^{-8}m\cdot4\cdot10^{-10}>10^{-21}dm>2m.
\]
Now \eqref{scb:packingineq} gives
\(\sum_P(b-a(y))>10^{-42}dm/4\). Every \(y\in P\) has \(D_y\ge10^{-6}\lambda-1\),
because it admits a \(G\)-extension. Hence
\(B/(dm)>(10^{-6}\lambda-1)10^{-42}/4>1\), contrary to \eqref{scp:budget}.

\smallskip
Assume now that \(H>H_0\) and denote \(h=d/H\), so that the median \(1/h\) of the
\(b_i\)'s is large with respect to \(\E[Z]\). By \eqref{eq:relative} at \(t=1/h\),
the mean relative deviation from \(1/h\) is at most
\[
 4\bigl(4\Delta+1/d+2(1+\Delta)/H\bigr)<10^{-6}.
\]
Outside \(G=\{i:0.9\le hb_i\le1.1\}\) the deviation is at least
\(1/11\). Hence \(b>0.99d\) and
\(\sum_{i\notin G}\nu_i<0.011\).
This time take \(a=1.1/h\) in \eqref{scp:scale}. We get
\[
 d\E[F(Z)]\ge0.99-2\Delta-1/d-(1+\Delta)/H>0.98 .
\]
It follows from \eqref{scp:reflect} that
\(\E[s(X)]\ge h(0.99\cdot0.98-\Delta)/1.1>0.88h\).
Also \(n_G(x)=\sum_{i\in G}x_i\le10h/9\), since \(w(x)\le M\).
If \(h\le3/2\), every \(G\) weight is at least \(0.6M>(M+m-1)/2\), so
Lemma~\ref{scp:high} settles this case.

Suppose \(h>3/2\). Each \(y\in P\) has
\(s(y)\le10h/9<2b/H\). Hence
\[
 J\ge(1-2/H)b|P|\ge(1-2/H)m\E[s(X)]>0.87mh .
\] Formula \eqref{scb:packingineq} gives
\(\sum_P(b-a(y))\ge mh^2/(20d)\), since \(1-1/(0.87h)>0.23\).
Every parent in \(P\) has \(D_y\ge0.9Q/h-1\ge Q/(2h)\). Hence
\begin{equation}
 B\ge\lambda mh/40 .                                                  \label{scp:debit}
\end{equation}

On the other hand, apply \eqref{eq:outsidesupport} with
\(l=10h/9,\ a=Q/(2h)\). Indeed \(t_i\ge0.9Q/h>1+a\) on \(G\),
since \(Q/h=\lambda H\). As \(2l/b<0.01\) and \((d-b)/b<1/99\),
\[
 0.99\bar s_0\le \frac{3}{99}\frac Bm+0.022h .
\]
Substituting \(B/m<10h/9+\bar s_0\) from \eqref{scp:budget} in
this inequality gives \(\bar s_0<h/10\). Hence \(B/m<2h\),
contrary to \eqref{scp:debit}.
\end{proof}

\section{Ratios bounded away from zero}\label{sec:positive}
Having bounded \(\lambda\) from above for \(S\in\Ec\), we now
consider the case where \(\lambda\) is also bounded away from zero.
More precisely, assuming \(0<\delta\le1\le\Lambda\) and
\(\delta\le\lambda\le\Lambda\), we bound \(Q\) in terms of \(\delta\)
and \(\Lambda\) by comparing two estimates for \(B/(mQ)\).
Counting residues gives a positive lower bound depending only on
\(\delta\) and \(\Lambda\) (Proposition~\ref{scp:pos}), whereas for
\(Q\) sufficiently large the same quotient is arbitrarily small
(Theorem~\ref{scp:poly}).

Regarding the upper bound, recall from \eqref{scb:edges} that upon deleting a label \(i\) from
\(x\) the depth increases by \(\lfloor t_i+u_x\rfloor\). For a fixed
\(i\) the average of this expression over \(I\) is precisely \(t_i\),
since the \(u_x\)'s run through the multiples of \(1/m\) in \([0,1)\).
However, in \eqref{scb:edges} the same expression appears with
coefficient \(x_i\), and much of this section is devoted to obtaining
a suitable estimate for the average in the presence of these
coefficients.

\subsection{Admissible increments and the pair comparison}
Fix a label \(i\) and let \(X\) be uniform on the diagram. For any
nonnegative function \(F\) on \([0,\infty)\) we have
\[
 \E[(1+X_i)F(v_X)]-\E[X_iF(v_X+t_i)]
 =\E[(1+X_i)F(v_X)\1_{\{X+\ee_i\notin I\}}]\ge0.
\]
Indeed, on deleting \(i\) from a word \(x\) containing it, the parent
\(y=x-\ee_i\) has \(v_y=v_x+t_i\) and \(1+y_i=x_i\). Thus the
second expectation cancels precisely the legal extensions in the first.

Suppose that we replace the coefficient \(X_i\) by a constant
\(\gamma\ge0\). Denoting by \(f\) the law of \(v_X\), the two expectations
then correspond to integrating \(F\) against \((1+\gamma)f\) and against
\(\gamma\) times the law of \(v_X+t_i\), respectively. The difficulty
with this replacement is that the difference of the two measures
need no longer be nonnegative. We first study the case where this
difference is nonnegative, and then estimate the error which arises
in making the replacement.

Let \(f\) be a probability law on \([0,\infty)\) with
\term{finite first moment}, i.e. \(\int v\,df(v)<\infty\).
We use \(\E_f[H(v)]=\int H(v)\,df(v)\) both for weighted sums
and for integrals against a density. The \term{translate}
\(\tau_t f\) is the law of \(V+t\) when \(V\) has law \(f\).
We translate finite measures in the same way, moving the mass at
each \(v\) to \(v+t\). Thus
\[
                \int H\,d(\tau_t f)=\int H(v+t)\,df(v).
\]
Allow an additional constant \(h\ge0\) in the mean depth and put
\(\ell=\int\lfloor v\rfloor\,df+h\). We compare increments
of cost \(t\ge1\), each with a parameter \(R_t\ge0\). In the
application \(h\) accounts for the depth at large slacks that we
set aside when restricting a distribution.
We index increments by their costs to simplify notation. If two
parameters are used at the same cost, regard the pairs as distinct
indices. For each such pair put
\[
 \gamma_t=R_t/t,\qquad
 z_t=\frac1t\int\lfloor t+\{v\}\rfloor\,df,\qquad
 \rho_t=(1+\gamma_t)f-\gamma_t\tau_t f,\qquad
 C_t=\ell-R_tz_t .
\]
We call \(\rho_t\) the \term{residual measure}. It is a
\term{signed measure} of total mass one and can assign negative
mass to a set. We call an increment
\term{admissible} if \(\rho_t(A)\ge0\) for every measurable
set \(A\), in which case \(\rho_t\) is a probability law.
We also allow the endpoint \(t=\infty\), with
\(R_\infty=h,\ z_\infty=1,\ C_\infty=\int\lfloor v\rfloor\,df\).
By convention this endpoint is admissible.

We call \(z_t\) the \term{score} of the increment and \(\ell\) the
\term{budget}. For finite \(t\), \(t z_t\) is the expected increase
in integer depth when \(v\) is increased by \(t\). Each increase is
either \(\lfloor t\rfloor\) or \(\lceil t\rceil\). Thus
\(|z_t-1|\le1/t\) and \(1/2\le z_t\le2\).
The quantity \(\ell\)
bounds the product \(R_tz_t\) for every admissible increment. Indeed,
the definition of the translate gives
\[
 C_t=h+\int\lfloor v\rfloor\,d\rho_t(v).
\]
Hence \(C_t=\ell-R_tz_t\ge0\) in this case, and the same inequality
holds at the endpoint by definition.

Note that for \(1\le t<2\) the integral part increases by either
one or two. Thus, in comparing two such increments, we need to count
how often a rotation visits an interval on which precisely one of
the increments gives a carry, for which we use the following lemma.

\begin{lemma}\label{lem:circle-rotation}
Let \(0<a<b\le1\), \(\theta=1-b\) and \(0\le w<1\). In any
nonempty initial segment of the orbit \(\{w+j\theta\}\), \(j\ge0\),
the fraction of visits to \([a,b)\) is at most \(\min(1,1-a+w)\).
The same bound holds for the probability of a hit at a random time
whose probabilities \(p_j\), \(j\ge0\), are nonincreasing.
\end{lemma}
\begin{proof}
Indeed, the assertion is immediate for \(\theta=0\). Otherwise
start a new block at each visit to \([b,1)\). This visit is a miss,
and the next point \(v\) satisfies \(v<\theta\). Until the next
block the orbit increases in steps of \(\theta\). Thus a block
contains at most \(\lceil(b-a)/\theta\rceil\le(1-a)/\theta\) hits.
Before the first hit there are at least
\(1+\max(0,\lceil(a-v)/\theta\rceil)\ge a/\theta\) misses.
Hence in any prefix of the block the fraction of hits is at most
\(1-a\). For the initial segment before the first block, we may
assume \(w<a\), since otherwise the claimed bound is one.
In this segment at least \((a-w)/\theta\) misses precede a hit,
so the fraction is at most \((1-a)/(1-w)\le1-a+w\).

For the random-time assertion, write the law as a mixture of the uniform laws on \(\{0,\ldots,j\}\)
with weights \((j+1)(p_j-p_{j+1})\). These weights are nonnegative,
and at each \(k\) the mixture assigns mass
\(\sum_{j\ge k}(p_j-p_{j+1})=p_k\), so the weights sum to one.
\end{proof}

We apply this observation at a \term{geometric time}, i.e., when
\(p_j=(1-q)q^j\) for some \(0\le q<1\), in which case the mean is
\(q/(1-q)\). To see how this distribution arises here, fix an
admissible finite increment and denote \(q=\gamma_t/(1+\gamma_t)\).
Writing \(f=(1-q)\rho_t+q\tau_t f\) and iterating this equality, where
the remainder after \(k\) steps has mass \(q^k\), we get
\[
 f=(1-q)\sum_{j=0}^{\infty}q^j\,\tau_{jt}\rho_t .
\]
Thus to sample from \(f\) we may draw from \(\rho_t\) and add
\(jt\) for an independent geometric time \(j\).

In order to compare the average of the products \(R_i z_i\) with the
product of the two averages, consider first the case of two indices
with weights \(s,1-s\). Subtracting the former expression from the
latter, we get \(s(1-s)(R_i-R_j)(z_j-z_i)\), and so we are interested
in bounding this difference in terms of the two deficits \(C_i,C_j\).

\begin{lemma}\label{scp:pair}%
\leavevmode\pdfbookmark[3]{Lemma \getrefnumber{scp:pair}}{nav.scp.pair}%
For any two increments \(i,j\) admissible for the same \(f,h\),
\[
 (R_i-R_j)(z_j-z_i)
 \le\max(C_i,C_j)+2\sqrt{C_iC_j}.
\]
\end{lemma}

\begin{proof}
Write \(D(v)=\lfloor v\rfloor\) and \(u=\{v\}\).
At a finite increment,
\[
 C_t=\int D\,d\rho_t+h,\qquad \int v\,d\rho_t=\int v\,df-R_t .
\]
Use \(\rho_\infty=f\) when the endpoint is present. Let \(p_0=\PP_f[v<1]\)
and \(s_0=\E_f[v\mid v<1]\), taking \(s_0=1\) if \(p_0=0\).
For finite \(t\), the restriction of \(\rho_t\) to \([0,1)\) is \((1+\gamma_t)f\) there.
For \(v\ge1\),
\[
                 1-s_0\le(v-s_0)/D(v)\le2-s_0 .
\]
With \(\mathcal A=\int v\,df-s_0+h\), it follows for all indices that
\(\mathcal A-R_t=\xi_t C_t\) for a coefficient in \([1-s_0,2-s_0]\).
Indeed the integral of \(v-s_0\) below one is zero for each of
these measures. At a finite index the additional term \(h\) occurs
with coefficient one on both sides. At infinity use \(\mathcal A-R_\infty=\int(v-s_0)df\) and
\(C_\infty=\int D\,df\). This argument also covers \(C_t=0\), when
\(\mathcal A-R_t=0\).

If two finite indices have the same cost, their scores agree.
The case of a nonpositive left side follows from \(C_i,C_j\ge0\).
After relabeling assume \(\Delta R=R_t-R_s>0\) and
\(\Delta z=z_s-z_t>0\). We have \(\Delta R\le(2-s_0)C_s\) and \(\Delta z\le1\).
For the latter, at fixed \(u\) all scores \(\fl{t+u}/t\) for \(t\ge1\),
including the endpoint score one, lie between \(1/(2-u)\) and \(2/(2-u)\).
Indeed, for \(n=\fl{t+u}\) the lower bound follows from
\(n/t>n/(n+1-u)\ge1/(2-u)\). For \(n=1\) the upper bound follows
from \(t\ge1\), and for \(n\ge2\) use \(n/t\le n/(n-u)\le2/(2-u)\).
In the same way the scores for \(t\ge2\) lie between
\(2/(3-u)\) and \(3/(3-u)\).

\smallskip\noindent\emph{Case 1. \(t\ge s\).} We show that
\(\Delta R\,\Delta z\le C_s\). Use \(G(v)=(v-1)_+\) and
\(b_0=p_0(1-s_0)\le\int(1-u)df\). Put
\(J_t=\int G\,d\rho_t+h\) at finite \(t\) and \(J_\infty=\int G\,df\),
so \(0\le J_t\le C_t\).
Since \(\int(G(v+t)-G(v))df=t-b_0\) for finite \(t\),
\[
 J_s-J_t=\Delta R-b_0(\gamma_t-\gamma_s)\ge\Delta R(1-b_0/t)
\]
with \(\gamma_\infty=0\), \(1/\infty=0\). For \(s\le t<\infty\),
\[
 \fl{s+u}/s-\fl{t+u}/t\le1-(1-u)/t .
\]
Indeed, if \(t\ge2\), this follows from \(\fl{s+u}/s\le1+u\) and
\(\fl{t+u}\ge t+u-1\ge tu+1-u\). If \(t<2\) and \(\fl{t+u}=2\),
we use \(tu+1-u\le2\), whereas if \(\fl{t+u}=1\), we also have
\(\fl{s+u}=1\) and \(1/s-1/t\le1-1/t\). For \(t=\infty\) we use
\(\Delta z\le1\), noting that the identity for \(J_s-J_t\) still
holds since \(R_\infty=h\) and \(J_\infty\) omits the term \(h\).
Thus, averaging the displayed estimate in the finite case, we
get in either case \(\Delta R\Delta z\le J_s-J_t\le C_s\).

\smallskip\noindent\emph{Case 2. \(t<s\), with \(t\ge2\) or \(s=\infty\).} If \(t\ge2\), the width of the pointwise score interval
is \(1/(3-u)\le1/2\). If \(s=\infty\), then \(1-z_t\le1/2\). Both cases give
\(\Delta R\Delta z\le C_s\).

\smallskip\noindent\emph{Case 3. \(1\le t<2\) and \(t<s<\infty\).} Set
\(k=\fl s\), \(a=k+1-s\), \(b=2-t\).

\smallskip\noindent\emph{Case 3a. \(a\ge b\).} Then \(k\ge2\).
Without either carry the difference of the two scores is at most \(1-1/t\).
With both carries it is at most \(1+1/k-2/t\). With just the \(t\)-carry the
difference is nonpositive. All three bounds are at most \(1/2\), since \(k\ge2\) and \(t<2\).
Thus \(\Delta R\,\Delta z\le(2-s_0)C_s/2\le C_s\) here as well.

\smallskip\noindent\emph{Case 3b. \(a<b\).} Here the larger cost can give a
carry when the smaller one does not. The two floors differ by \(k-1+\1_{[a,b)}(u)\).
Using \(z_t\ge1/2\) and \(s-t=k-1+b-a\) gives
\[
 \Delta z\le\big((k-1)/2+\PP_f[a\le u<b]\big)/s.
\]
We have \(\PP_f[a\le u<b]\le(2-a)/(2-s_0)+C_t\).
This is immediate when \(s_0\ge a\). Otherwise write \(f\) as the law of
a draw from \(\rho_t\) followed by a geometric number of \(t\)-increments,
by iterating \((1+\gamma_t)f=\rho_t+\gamma_t\tau_t f\).
The circle rotation is by \(1-b\). As \(s_0<a\le1\), we have \(p_0>0\).
Conditional on the starting point being below one, its law under
\(\rho_t\) is the same as under \(f\), with mean \(s_0\).
Lemma~\ref{lem:circle-rotation} thus bounds the conditional hit probability by \(1-a+s_0\).
The remaining mass is at most \(\int D\,d\rho_t\le C_t\).
Now \(1-a+s_0\le(2-a)/(2-s_0)\), since \((a-s_0)(1-s_0)\ge0\).
As \(s=(k-1)+(2-a)\), this proves \(\Delta z\le1/(2-s_0)+C_t/s\).
If \(C_t C_s\le1\), multiplication gives
\(\Delta R\Delta z\le C_s+2C_sC_t\le C_s+2\sqrt{C_s C_t}\).
If \(C_t C_s>1\), both indices in this last case are finite, so
\[
 \Delta R=C_s-C_t+\int u\,d\rho_s-\int u\,d\rho_t
       \le C_s-C_t+1 .
\]
Use \(\Delta z\le1\) and \(1<2\sqrt{C_sC_t}\). In every case the bound is
at most \(\max(C_s,C_t)+2\sqrt{C_s C_t}\), as asserted.
\end{proof}

The reason for considering two increments is that, upon fixing the
average of the \(R_i\)'s, both expressions which we wish to compare
are affine in the probability weights, and the extreme distributions
have at most two nonzero weights. In the application we also need
to know that if the product of the averages is close to the upper
bound \(b\), then so is the average of the products. The following
lemma gives a quantitative version of this assertion.

\begin{lemma}\label{scp:stability}%
\leavevmode\pdfbookmark[3]{Lemma \getrefnumber{scp:stability}}{nav.scp.stability}%
For a finite probability distribution \((\pi_i)\) write
\(\av{f}=\sum_i\pi_i f_i\). If the increments are admissible and
\(b\ge\ell\), then
\begin{equation}\label{scp:pairform}
 b-\av{R}\av{z}\ge0,\qquad
 b-\av{Rz}\le4b^{2/3}(b-\av{R}\av{z})^{1/3}.
\end{equation}
More generally, let \(R_i,z_i\) be any finite arrays and fix
\(b,\epsilon\ge0\). If
\begin{equation}\label{eq:pairerror}
 b-\av{R}\av{z}+\epsilon\ge0,\qquad
 b-\av{Rz}\le\epsilon+4b^{2/3}(b-\av{R}\av{z}+\epsilon)^{1/3}
\end{equation}
holds for every distribution supported on at most two indices,
it holds for every distribution.
\end{lemma}
\begin{proof}
We start with the last assertion and fix the mean \(\av{R}\). Note
that every distribution with this mean is a mixture of distributions
supported on at most two indices and having the same mean. Indeed,
if three weights are positive, the corresponding vectors \((1,R_i)\)
are linearly dependent, and by varying the weights along a dependence
in each of the two directions until one of them vanishes, we express
our distribution as a mixture of two distributions of smaller support
with the same mean. The assertion now follows by induction on the
size of the support. Since for fixed \(\av{R}\) both \(\av{R}\av{z}\)
and \(\av{Rz}\) are affine in the distribution, the concavity of the
cube root gives \eqref{eq:pairerror}.

Taking \(\epsilon=0\), it therefore suffices to prove
\eqref{scp:pairform} for two admissible indices with probabilities \(s,t\).
We may increase the budget from \(\ell\) to \(b\) in
Lemma~\ref{scp:pair}, since its right side is
\(\max(C_i,C_j)+2\sqrt{C_iC_j}\), increasing in each deficit.
Thus in that inequality we may use \(b-R_i z_i\) and \(b-R_j z_j\)
for the two deficits.
If \(b=0\), every \(R_i\) vanishes since \(z_i>0\). Otherwise put
\[
 a=\sqrt{(b-R_i z_i)/b},\qquad a'=\sqrt{(b-R_j z_j)/b},
 \qquad u=sa^2+t(a')^2=(b-\av{Rz})/b.
\]
All three numbers lie in \([0,1]\). Assume \(a\le a'\). Then
\[
 \frac{b-\av{R}\av{z}}{b}
 =u-\frac{st}b(R_i-R_j)(z_j-z_i)
 \ge (sa-ta')^2+st a^2 .
\]
Here the larger of the two normalized deficits is \((a')^2\).
If \(|sa-ta'|\ge u/2\), the square is at least \(u^2/4\ge u^3/4\).
Otherwise, since \(sa+ta'\ge u\), both \(sa\) and \(ta'\) are
at least \(u/4\). In particular \(t\ge ta'\ge u/4\), so \(sta^2\ge(sa)^2t\ge u^3/64\).
Taking cube roots proves \eqref{scp:pairform}.
\end{proof}

\subsection{An upper bound for the number of blocked extensions}
The coordinate identities also give
\begin{equation}\label{scp:basic}
 t_i\E[X_i]\le\E[v],\qquad
 \frac B{mQ}=\frac{\E[D]}{\lambda}-E_*,
 \quad E_*=\frac1{mQ}\sum_{x,i}x_i\lfloor t_i+u_x\rfloor.
\end{equation}
Indeed, the first inequality follows by reflection on a coordinate
line, whereas the equality follows by dividing \eqref{scb:edges}
by \(mQ\) and recalling that \(L/m=\E[D]\).

In the following theorem we use \(Z_2\) as a common upper bound for the
parameters and the reciprocal of the desired error. The rather large
exponent \(24000\) comes from the partition of the generator costs into
short intervals. More precisely, we also partition the words according
to the weight contributed by the generators in each of these intervals,
and we need to ensure that deleting a generator of bounded cost changes
the part containing the word only with small probability.

\begin{theorem}\label{scp:poly}%
\leavevmode\pdfbookmark[3]{Theorem \getrefnumber{scp:poly}}{nav.scp.poly}%
Suppose \(3\le e<m\). Let \(0<\delta\le1\le\Lambda\), \(0<\varepsilon<1\) and
\(Z_2=\lceil10^6(1+\Lambda+\delta^{-1}+\varepsilon^{-1})\rceil\). Then
\[
 W\le0,\quad \delta\le\lambda\le\Lambda,\quad Q\ge Z_2^{24000}
                  \quad\Longrightarrow\quad B/(mQ)<\varepsilon .
\]
\end{theorem}

By \eqref{scp:basic}, it suffices to prove \(E_*>1-\varepsilon\).
For a fixed label \(i\) the mean of \(\lfloor t_i+u_X\rfloor/t_i\)
is one, since \(mt_i\) is an integer and the phases run once through
the grid. Also the weights \(t_iX_i/Q\) sum to \(1-v_X/Q\), whose
mean is at least \(1-(\Lambda+1)/Q\). The difficulty is that both
the weights and the floors depend on the same word.

We separate the two factors by grouping together labels of nearby costs and
partitioning the diagram into cells according to the
share of each group in the weight of a word. Given a cell \(C\), we
denote by \(p=p(C)\) its probability and by \(\ell\) its mean depth
after a small increase in slack. Within the cell we associate to
each group \(j\) two nonnegative quantities \(R_j,z_j\), where \(R_j\)
measures the share of the group relative to its proportion among
the labels, and \(z_j\) measures the mean increase in depth per unit
cost. Denoting by \(\av{\cdot}\) the average over the groups with
weights given by their proportions among the labels, the difficulty
is that the phase grid gives us information on the average over
the cells of \(\av R\av z\), whereas for \(E_*\) we need the corresponding
average of \(\av{Rz}\).
The order of the averages is important here. For a given grouping
of the labels we choose one partition of the words and one threshold
for the slack, controlling the errors on average over the cells
(Lemma~\ref{scp:defect}). Within a cell, however, the modification
of the law which makes two increments admissible may depend on the
pair. For this reason, in Proposition~\ref{prop:cell} we return to
the original scores before averaging over the labels.

\begin{proof}[Proof of Theorem~\ref{scp:poly} assuming Lemma~\ref{lem:gridmeans} and Proposition~\ref{prop:cell}]%
\leavevmode\pdfbookmark[3]{Proof of Theorem \getrefnumber{scp:poly}}{nav.combining}%
Put \(\kappa=Z_2^{-90}\). Proposition~\ref{prop:cell} gives a
partition and a collection \(\mathcal G\) of cells of total
probability at least \(1-3Z_2^{-39}\). On these cells,
\[
 a_C=\ell+\kappa-\av R\av z\ge0,\qquad
 \av{Rz}\ge\ell-\kappa-4(\ell+\kappa)^{2/3}a_C^{1/3}.
\]
It suffices to bound the sum of the \(a_C\) weighted by the
original cell probabilities. Put
\[
 A=\sum_{C\in\mathcal G}p(\ell+\kappa),\qquad
 P=\sum_{C\in\mathcal G}p\av R\av z .
\]
By Lemma~\ref{lem:gridmeans}, the mean of \(\ell\) over all cells
is at most \(\lambda+\kappa\), and that of \(\av R\av z\) is at
least \(\lambda-\kappa\). Since \(\ell\ge0\) and
\(\av R\av z\le2\Lambda\) everywhere, we get
\[
 \lambda-\kappa-6\Lambda Z_2^{-39}\le P\le A\le\lambda+2\kappa.
\]
Thus \(\sum_{C\in\mathcal G}p a_C=A-P<Z_2^{-35}\).
We need no separate estimate on the contribution of the omitted
cells to the mean depth.

Summing the comparison on \(\mathcal G\) and applying H\"older's
inequality with exponents \(3/2\) and \(3\) gives
\[
 \sum_Cp\av{Rz}
 \ge A-2\kappa-4A^{2/3}(A-P)^{1/3}
 >\lambda-Z_2^{-9},
\]
since \(A>\lambda-Z_2^{-35}\) and \(A<\Lambda+2<Z_2\).
By Lemma~\ref{lem:gridmeans} the sum differs from \(\lambda E_*\)
by at most \(\kappa\).
Hence \(E_*>1-2Z_2^{-9}/\lambda>1-\varepsilon\), since both
\(\lambda^{-1}\) and \(\varepsilon^{-1}\) are less than \(Z_2\).
Now use \eqref{scp:basic} and \(\E[D]<\lambda\).
\end{proof}

Through Proposition~\ref{prop:cell} we work under the hypotheses
of Theorem~\ref{scp:poly}, including \(W\le0\),
\(\delta\le\lambda\le\Lambda\) and \(Q\ge Z_2^{24000}\).
We keep \(\kappa=Z_2^{-90}\).

\par\smallskip
We group the largest costs in a single class \(H\), to be compared
with the endpoint \(\infty\). Recall that its parameter \(R_\infty\)
must equal the extra term \(h\) in the mean depth. We obtain \(h\)
by setting aside the contribution from large slacks.
Put
\[
 T=Z_2^{8000},\quad t_0=Z_2^{500},\quad V_0=Z_2^{3000},\quad
 \eta=Z_2^{-3000},\qquad \sigma=Z_2^{-1000}.
\]
There are two different approximations here. We round costs over
intervals of length \(\eta\), and add a uniform displacement of
length \(\sigma\) to the slack. Without the latter operation, even
a very small change of cost can move a point mass to a disjoint
point. With it, the proportion of mass lost is at most
\(\eta/\sigma\). The other choices are summarized below.
\begin{center}
\small
\renewcommand{\arraystretch}{1.18}
\begin{tabularx}{\linewidth}{@{}p{.13\linewidth}p{.26\linewidth}X@{}}
\hline
Scale & Value & Use\\
\hline
\(T\) & \(Z_2^{8000}\) & Cutoff between finite bins and the heavy class.\\
\(t_0\) & \(Z_2^{500}\) & Cutoff for short finite bins.\\
\(V_0\) & \(Z_2^{3000}\) & Slack threshold \(V\in[V_0,2V_0]\).\\
\(\eta\) & \(Z_2^{-3000}\) & Maximum width of a cost bin.\\
\(\sigma\) & \(Z_2^{-1000}\) & Smoothing length, with \(\eta/\sigma=Z_2^{-2000}\).\\
\(w\) & \(Z_2^{-2000}/\max(1,J)\) & Width of each cost-share cell coordinate.\\
\(\kappa\) & \(Z_2^{-90}\) & Error allowed in the global and cell comparisons.\\
\hline
\end{tabularx}
\end{center}

Averaging over the full phase grid, smoothing over an interval of
length \(\sigma\) increases the mean floor by at most \(\sigma+1/m\).
Translating this interval by at most \(\eta\) leaves a proportion
at most \(\eta/\sigma=Z_2^{-2000}\) unmatched on either side. Moreover,
since a short bin has left endpoint at most \(t_0\) and width at most
\(\eta\), upon choosing \(V\) uniformly in \([V_0,2V_0]\) the
probability that a given short step crosses \(V\) is at most
\[
                 (t_0+\eta)/V_0<2Z_2^{-2500}.
\]
On the other hand, since \(2V_0<T\), the parent of an occurrence
of cost larger than \(T\) has slack larger than any possible \(V\).
The exponent \(24000\) in the hypothesis on \(Q\) is sufficient
for the estimate on crossing a cell boundary. Indeed the bounds below give
\(J\le2Z_2^{11000}\), and hence
\[
 \frac{T}{Qw}
 \le\frac{2Z_2^{8000+2000+11000}}{Z_2^{24000}}
 =2Z_2^{-3000}.
\]
Lemma~\ref{scp:defect} combines this estimate with the smoothing and
coefficient-replacement errors.

Group the labels with \(t_i\le T\) into \(J\le2TZ_2^{3000}\) nonempty
bins of width at most \(\eta\), with left endpoints \(s_j\ge1\).
For example, take successive intervals of width \(\eta\) starting
at one, assigning a shared endpoint to the interval on its right,
and include \(T\) in the last interval. The
remaining labels form the \term{heavy class} \(H\), and we denote label fractions by \(\mu_j,\mu_H\).
Call a finite bin \term{short} if \(s_j\le t_0\). Record the shares
\(P_j(x)=Q^{-1}\sum_{i\in j}t_ix_i\) for finite bins only. Partition each
share axis into intervals of width \(w=Z_2^{-2000}/\max(1,J)\), using
independent shifts uniform on \([0,w)\). Use half-open intervals
and ignore cells of probability zero. A cell \(C\) records the share intervals and has
probability \(p\) under the original uniform law. In the cell put
\[
 r_j=\E[P_j(X)\mid C],\qquad R_j=\lambda r_j/\mu_j ,
 \qquad r_H=
 \begin{cases}
 \E[Q^{-1}\sum_{i\in H}t_iX_i\mid C],&\mu_H\ge Z_2^{-100},\\
 0,&\mu_H<Z_2^{-100}.
 \end{cases}
\]
For the remaining class we put \(z_H=1\) and
\(R_H=\lambda r_H/\mu_H\) when \(\mu_H>0\), omitting the class
from all averages and putting \(R_H=0\) when \(\mu_H=0\).

In order to compare the distributions of the slacks after translations
by nearby costs, we add to \(v_X\) an independent random variable \(Y\)
uniform in \([0,\sigma]\). Denote by \(f\) the law of \(v_X+Y\)
conditional on \(X\in C\), so that each word of \(C\) contributes
density \(1/(|C|\sigma)\) on \([v_x,v_x+\sigma]\). We use this law
for all finite scores \(z_j\) and residuals \(\rho_j\), putting
\(\ell=\int\fl v\,df\) and taking \(h=0\) for the moment.

We choose the shifts and \(V\) independently of one another and of
\(X,Y\), taking \(V\) uniform in \([V_0,2V_0]\), and hold them fixed
when taking averages within a cell. Denote \(p_0=\PP[v_X\le V\mid C]\)
and, when \(p_0>0\), denote by \(f_0\) the law of \(v_X+Y\) conditional
on \(X\in C\) and \(v_X\le V\).

The \term{negative part} of a signed measure \(\nu\) gives a set
\(A\) mass \(\nu^-(A)=\sup_{B\subseteq A}(-\nu(B))\), over measurable
\(B\). The residuals we correct below have densities. For a
signed density \(k\), take \(B=A\cap\{k<0\}\), so the negative part
has density \((-k)_+=\max(0,-k)\). Thus \(\int(1+v)\,d\rho^-(v)\) is the total deficit
of positivity weighted at its location. These descriptions apply to the
smoothed laws and their translates below.
In particular, with \(\gamma_j=R_j/s_j\), we use
\[
 \rho_j=(1+\gamma_j)f-\gamma_j\tau_{s_j}f,\qquad
 \rho_j^0=(1+\gamma_j)f_0-\gamma_j\tau_{s_j}f_0 .
\]
Both use the parameter \(R_j\) of the full cell. We use
\(H\) as an admissible endpoint only when we take \(h=R_H\).

Within a cell we use the full law \(f\) for the scores and write
\(\av{F}=\sum_{j\ {\rm finite}}\mu_jF_j+\mu_H F_H\), omitting
the last term if \(H\) is empty. We first average over the entire
partition. This requires no assumption on the signs of the residuals.

\begin{lemma}\label{lem:gridmeans}%
\leavevmode\pdfbookmark[3]{Lemma \getrefnumber{lem:gridmeans}}{nav.lem.gridmeans}%
For every choice of shifts and threshold we have
\(0\le\av R\av z\le2\Lambda\) in each cell and
\begin{equation}
 \sum_C p\ell\le\lambda+\kappa,\quad
 \sum_C p\av{R}\av{z}\ge\lambda-\kappa,\quad
 \left|\sum_C p\,\av{Rz}-\lambda E_*\right|\le \kappa.
                                                                    \label{scp:globalbudget}
\end{equation}
\end{lemma}
\begin{proof}
All scores lie in \([1/2,2]\) and \(\av R\le\lambda\), giving the
pointwise bound. We use \(1/m<1/d=\lambda/Q<Z_2^{-23999}\)
and \(\lambda,\Lambda+1,1+\delta^{-1}<Z_2\) throughout.
Since \(\E[D]<\lambda\) and smoothing increases the mean floor by
at most \(\sigma+1/m\) on the grid, the first bound in
\eqref{scp:globalbudget} follows.

At each finite \(s_j\) the mean of \(z_j\) over all cells is within
\(1/m\) of one. Indeed, for fixed \(Y\) the phases of \(v_X+Y\)
form a translated grid. The floor increment is \(\lfloor s_j\rfloor\)
plus the indicator of an arc of length \(\{s_j\}\). Divide by
\(s_j\ge1\) and average in \(Y\).
Writing
\(r_{\rm lost}=1-\sum_j r_j-r_H\) with the sum over finite bins,
\[
 \sum_C p\av{R}\av{z}
 =\lambda\sum_C p(1-r_{\rm lost})\av{z}
 \ge\lambda(1-1/m)-2\lambda\sum_Cp\,r_{\rm lost}.
\]
Here the fractions \(\mu_j\) are independent of the cell. By
\eqref{scp:basic}, the mean missing share is at most
\((\Lambda+1)/Q+(\Lambda+1)Z_2^{-100}/\lambda\). Indeed the slack
contributes \(\E[v]/Q\), and each of at most \(dZ_2^{-100}\)
omitted labels contributes at most \(\E[v]/Q\) by reflection.
This gives the second bound.

For the last assertion, write
\[
 E_*=\E\!\left[\sum_i\frac{t_iX_i}{Q}
            \frac{\lfloor v_X+t_i\rfloor-\lfloor v_X\rfloor}{t_i}\right].
\]
Ignoring a heavy class of small mass costs at most twice its cost
share. On a retained heavy edge the last quotient differs from one
by at most \(1/T\).
On finite edges round \(\fl{v_x+t_i}-\fl{v_x}\) to
\(\fl{v_x+Y+s_j}-\fl{v_x+Y}\). A child floor can change only on a strip
of phase width \(\sigma\). The other floor can change only when the
original parent phase is within \(\sigma+\eta\) of an endpoint of \([0,1]\). At a child
\(\sum_i x_i/Q\le1\), and at a parent \(y\) the total edge weight
divided by \(Q\) is at most \((d+n_y)/Q\le1+1/\lambda\). An interval
of length \(a\) contains a fraction at most \(a+1/m\) of the grid.
Thus the two parent strips and the child strip cost at most
\(10(1+1/\delta)(\eta+\sigma+1/m)\) in total. Multiplying each new edge difference
by \(t_i/s_j\) costs at most \(2\eta\) in total. Indeed the rounded
difference is at most \(2s_j\), the multiplier changes by at most
\(\eta/s_j\), and \(\sum_i x_i/Q\le1\). Replacing \(P_j(x)\) by \(r_j\)
in the smoothed score costs at most \(2Jw\). Indeed the rounded edge with the new multiplier contributes
\((t_ix_i/Q)\) times the rounded increment divided by \(s_j\).
Summing over the bin gives \(P_j(x)\) times this common quotient.
After replacing \(P_j(x)\) by \(r_j\) and averaging, the contribution
from the finite bins is exactly
\(\sum_Cp\sum_{j\ {\rm finite}} r_jz_j\). Since
\(\mu_jR_j=\lambda r_j\), multiplying by \(\lambda\) and adding
the assigned heavy term gives \(\sum_Cp\,\av{Rz}\). After multiplication by \(\lambda\), the errors just listed sum to
at most
\[
 2(\Lambda+1)Z_2^{-100}+\lambda/T+
 10\lambda(1+\delta^{-1})(\eta+\sigma+1/m)
       +2\lambda(\eta+Jw)<Z_2^{-90}.\qedhere
\]
\end{proof}

We next compare the two averages within a cell. Conditioning
can separate a child from its parent, so a residual measure can
have negative mass. The next two lemmas bound this mass and
show how to remove it for any given pair of indices.

\begin{lemma}\label{scp:defect}%
\leavevmode\pdfbookmark[3]{Lemma \getrefnumber{scp:defect}}{nav.scp.defect}%
Write \(n_j=\int (1+v)\,d\rho_j^-\) and, when \(p_0>0\), let
\(n_j^0\) be the same quantity for \(\rho_j^0\). There are shifts and a threshold \(V\) satisfying
\[
 \sum_C p\left[\sum_{j\ \mathrm{finite}}\mu_j n_j+
          p_0\sum_{j\ \mathrm{short}}\mu_j n_j^0\right]\le Z_2^{-1900}.
\]
Terms with \(p_0=0\) in the second sum are zero.
\end{lemma}
\begin{proof}
There are three sources of error which we need to take into account.
Indeed, the endpoints of an edge may belong to different cells, the
rounding of \(t_i\) may change the slack which we assign to the parent,
and replacing the number of occurrences by its average in a cell
may change the weight of the edge. We estimate these errors in this order.

Give the edge ending at \(x\) in direction \(i\) its weight \(x_i/(dm)\).
For a word \(y\), put \(k_y^j=d^{-1}\sum_{i\in j}y_i\).
The unrestricted weight at \(y\) for bin \(j\), in units of \(1/m\),
is \(\mu_j+k_y^j\).
To see precisely what happens upon restriction, let \(A\) be either
\(C\) or \(\{x\in C:v_x\le V\}\), and denote by \(K_a\) the uniform
law on \([a,a+\sigma]\). As an inequality of measures we have
\[
 \frac1{dm}\sum_{x\in A}\sum_{\substack{i\in j,\ x_i>0\\x-\ee_i\in A}}
                    x_i K_{v_x+t_i}
 \le \frac1m\sum_{y\in A}(\mu_j+k_y^j)K_{v_y}.
\]
Indeed, putting \(y=x-\ee_i\) gives \(v_x+t_i=v_y\) and
\(x_i=1+y_i\), and on the right we allow all proposals at \(y\).
Consequently, if we omit the condition \(x-\ee_i\in A\) on the left,
the negative part of the right side minus the left is bounded by
\[
 \frac1{dm}\sum_{x\in A}\sum_{\substack{i\in j,\ x_i>0\\x-\ee_i\notin A}}
                    x_i K_{v_x+t_i}.
\]
In particular, in both cases we determine membership in \(A\) before
smoothing and measure the error at the smoothed slack of the parent.

For a grid of width \(w\) shifted uniformly over a period, two real numbers
at distance \(a\) fall in different intervals with probability at most
\(\min(1,a/w)\), since a grid boundary must fall between them. Here only the
coordinate \(P_j\) changes, by at most \(T/Q\), giving crossing probability
at most
\[
 \frac T{Qw}\le
 \frac{Z_2^{8000}Z_2^{2000}\cdot 2Z_2^{8000+3000}}{Z_2^{24000}}
 =2Z_2^{-3000}.
\]
For the restriction to \(v_x\le V\), where we consider only short
bins, there is also a boundary at \(V\), crossed with
probability at most \((t_0+\eta)/V_0<2Z_2^{-2500}\). These estimates are
valid separately for each edge. Its error is measured at parent slack, and
\[
 \sum_i(X_i/d)(1+v_X+t_i+\sigma)\le\lambda(3+v_X).
\]
Here \(\sum t_iX_i\le Q\) and \(\sum X_i\le Q\). Thus the expected total
weighted crossing error is at most
\(2\lambda(\Lambda+4)(2Z_2^{-3000}+2Z_2^{-2500})\) for the two sums.

Replacing \(t_i\) by \(s_j\) in the shifted edge measure costs, for each sum,
at most \((\eta/\sigma)\lambda(\Lambda+4)\) for the following reason. Translating an
interval of length \(\sigma\) by at most \(\eta\) creates at most
\(\eta/\sigma\) of unmatched mass on the side that can increase
the negative part, at weight at most \(1+v_x+t_i+\sigma\). For the coefficients, note that
\[
 k_x^j=\frac{\lambda}{Q}\sum_{i\in j}\frac{t_ix_i}{t_i},
 \qquad
 \left|\frac1{t_i}-\frac1{s_j}\right|\le\frac{\eta}{s_j^2}.
\]
Since \(|P_j(x)-r_j|\le w\) throughout the cell, on either side
\[
 |k_x^j-\lambda r_j/s_j|
 \le\lambda\left(\frac w{s_j}+\frac{\eta P_j(x)}{s_j^2}\right).
\] Multiply by
\(1+v_x+\sigma+s_j\) and sum, using \(\sum P_j\le1\) and \(s_j\ge1\).
In particular the factor \(s_j\) from the translated weight cancels
a denominator. There is no factor \(T\) in this estimate.
The error for each replacement is at most
\(\lambda(\Lambda+5)(Jw+\eta)\) after averaging all cells. The same bound
holds on the retained part since its mass is the original mass there.
After both replacements, the right side minus the left on a full cell is
\[
 p\big[(\mu_j+\lambda r_j/s_j)f
            -(\lambda r_j/s_j)\tau_{s_j}f\big]=p\mu_j\rho_j .
\]
On the retained part the same subtraction gives \(pp_0\mu_j\rho_j^0\).
The coefficient \(r_j\) is still the mean on the full cell. Bounding
the error pointwise before averaging is what allows the restriction. The negative part of a difference can
increase by at most the added negative mass plus the removed positive
mass, also after integration against \(1+v\). Thus the sum of the
listed errors, counting the coefficient replacement on both sides
of both comparisons, is at most
\[
 \lambda(\Lambda+5)\big[4(Z_2^{-3000}+Z_2^{-2500})
            +2\eta/\sigma+4(Jw+\eta)\big]
 \le 20Z_2^2Z_2^{-2000}<Z_2^{-1900}.
\]
Here we use \(Jw\le Z_2^{-2000}\) and \(Z_2>10^6\). Since only the
estimate for crossing a boundary involves averaging over the shifts
and \(V\), while all the other estimates hold for each choice, it
suffices to fix shifts and \(V\) for which the crossing error is at
most its mean.
\end{proof}

\par\smallskip
We can eliminate the negative part of a residual measure by adding mass at the
points where this negative part occurs. In doing
so we introduce a new negative part one translate further on, whose
mass decreases by a fixed factor, and so by iterating we get a
geometric series. The advantage of considering two increments at a
time is that their translations commute and we can make both
corrections simultaneously, each series contributing one factor to
the following bound.

\begin{lemma}\label{pair:repair}%
\leavevmode\pdfbookmark[3]{Lemma \getrefnumber{pair:repair}}{nav.correction}%
Let \(F\) be a probability law of finite first moment on
\([0,\infty)\), and take one or two finite indices with parameters
\(R_i\) and costs \(s_i\ge1\). Suppose the negative part of each
residual \((1+R_i/s_i)F-(R_i/s_i)\tau_{s_i}F\) has integral at
most \(\eta'\) against \(1+v\), and \(0\le R_i\le2(L'+1)\) for some
\(L'\ge0\). There is a common nonnegative measure \(U'\) such that
\[
 \int(1+v)\,dU'\le200(L'+2)^3\eta',
 \qquad F'=\frac{F+U'}{1+\int dU'}
\]
makes every specified index admissible with its original parameter.
\end{lemma}
\begin{proof}
Let \(\omega\) be the sum of the negative parts and put
\(\gamma_i=R_i/s_i,\ q_i=\gamma_i/(1+\gamma_i)\). Apply to \(\omega\)
the product of the commuting positive operators
\(\sum_{r\ge0}q_i^r\tau_{rs_i}\), and call the result \(U'\).
Each series has finite total mass on finite positive measures, since
\(q_i<1\). Applying \(\mathrm{Id}-q_i\tau_{s_i}\) cancels the
corresponding factor by telescoping.
Every remaining factor contains the identity. Thus the residual of
\(U'\) at \(i\) dominates \(\omega\), which suffices even after
normalization. Each factor multiplies mass by \(1+\gamma_i\)
and has mean translation \(s_i\gamma_i=R_i\) after normalization.
Consequently the weighted mass is at most
\[
 2\eta'\prod_i(1+\gamma_i)\bigl(1+\textstyle\sum_i R_i\bigr)
 \le200(L'+2)^3\eta' .\qedhere
\]
\end{proof}

From now through Proposition~\ref{prop:cell}, fix one choice of
shifts and threshold supplied by Lemma~\ref{scp:defect}. No subsequent
pairwise correction changes this partition or threshold.

For a cell \(C\) let
\[
  n(C)=\sum_{j\ {\rm finite}}\mu_j n_j+
              p_0\sum_{j\ {\rm short}}\mu_j n_j^0
\]
with the convention of Lemma~\ref{scp:defect}. Call \(C\)
\term{good} if
\[
       \ell\le Z_2^{40},\qquad 1-p_0\le Z_2^{-800},\qquad
       n(C)\le Z_2^{-800}.
\]
Even in a good cell a bin with few labels can have a large
negative part. We keep its label fraction and score, but set its
parameter to zero. The next lemma bounds the resulting loss and
accounts for the heavy class in the same cell.

\begin{lemma}\label{lem:cellparameters}%
\leavevmode\pdfbookmark[3]{Lemma \getrefnumber{lem:cellparameters}}{nav.lem.cellparameters}%
In a good cell put \(\widehat R_j=0\) if \(n_j>Z_2^{-400}\)
or if \(j\) is short and \(n_j^0>Z_2^{-400}\). Keep all other
parameters, including \(\widehat R_H=R_H\). Then
\[
 0\le\av R-\av{\widehat R}<Z_2^{-350},\qquad
 \widehat R_jz_j\le\ell+Z_2^{-400}\quad(j\text{ finite}).
\]
The heavy parameter satisfies
\begin{equation}
 R_H\le \E[D_X\1_{\{v_X>V\}}\mid C]+Z_2^{-700},\qquad
              \int\fl v\,df_0+R_H\le\ell+Z_2^{-690}.                  \label{scp:credit}
\end{equation}
\end{lemma}
\begin{proof}
For each finite bin the original parameter satisfies
\[
 R_jz_j=\ell-\int\fl v\,d\rho_j\le\ell+n_j,\qquad
 R_j\le2(\ell+n_j).
\]
This proves the bound on \(\widehat R_j z_j\).
Since \(p_0>1/2\) and \(n(C)\le Z_2^{-800}\), the total
fraction of labels in the changed bins is at most
\(2Z_2^{-800}/Z_2^{-400}=2Z_2^{-400}\). Therefore
\[
 0\le\av{R}-\av{\widehat R}
 \le4\ell Z_2^{-400}+2Z_2^{-800}<Z_2^{-350}.
\]
At every finite bin we now have \(\widehat R_j\le2(\ell+Z_2^{-400})\).

Deleting any label in \(H\) leaves every recorded share unchanged.
This permits an estimate for \(R_H\) \emph{in each cell}. For \(\mu_H\ge Z_2^{-100}\)
it is
\begin{equation}
 R_H\le\left(1+\frac{\lambda}{T\mu_H}\right)
                 \E[(D_X+1)\1_{\{v_X>T\}}\mid C].                    \label{scp:heavy}
\end{equation}
Indeed, deleting a heavy occurrence from \(x\in C\) leaves
\(y\in C\) with \(v_y\ge t_i>T\). Counting by parents gives
\[
 R_H=\frac{1}{mpd\mu_H}
 \sum_{\substack{y\in C\\v_y>T}}
 \sum_{\substack{i\in H\\y+\ee_i\in I}} (1+y_i)t_i .
\]
Here \(t_i<D_y+1\) on the inner sum and
\(\sum_{i\in H}(1+y_i)\le d\mu_H+Q/T\), proving \eqref{scp:heavy}.
For \(\mu_H<Z_2^{-100}\) the assigned value of \(R_H\) is zero.

To deduce \eqref{scp:credit}, use \(T>V\) and
\(D_X+1\le(1+1/(T-1))D_X\) on \(v_X>T\).
For the first bound the factor multiplying the tail mean is at most
\((1+\lambda Z_2^{100}/T)(1+1/(T-1))\), and \(\E[D_X\mid C]\le\ell\le Z_2^{40}\).
For the second bound, decompose \(\ell\) according to \(v_X\le V\).
Since \(Y\ge0\),
\[
 p_0\int\lfloor v\rfloor\,df_0
 \le\ell-\E[D_X\1_{\{v_X>V\}}\mid C].
\]
Removing \(p_0\) on the left costs at most
\(\ell(1-p_0)/p_0\le2Z_2^{40-800}\). These arguments apply also when the assigned \(R_H\) is
zero.
\end{proof}

We can now compare the two averages. We correct the law separately
for each pair of indices. Before passing to all indices we return
to the original scores, so the final comparison uses the same array
for every pair.

The exponents can be read in the order in which the errors occur.
On a good cell \(\ell\le Z_2^{40}\). The cubic factor in
Lemma~\ref{pair:repair} therefore costs about \(120\) powers of
\(Z_2\) out of the \(400\) in the bound for the negative part.
Multiplying the change of score by a parameter costs another \(40\).
This leaves room to use a single error \(\kappa=Z_2^{-90}\)
throughout the final comparison.

\begin{proposition}\label{prop:cell}%
\leavevmode\pdfbookmark[3]{Proposition \getrefnumber{prop:cell}}{nav.prop.cell}%
Choose the shifts and threshold as in Lemma~\ref{scp:defect}.
The collection \(\mathcal G\) of good cells has probability at least
\(1-3Z_2^{-39}\). In each such cell,
\[
 a_C:=\ell+\kappa-\av R\av z\ge0,\qquad
 \ell-\av{Rz}\le\kappa+4(\ell+\kappa)^{2/3}a_C^{1/3}.
\]
\end{proposition}
\begin{proof}
By Lemmas~\ref{lem:gridmeans} and~\ref{scp:defect},
\(\sum_Cp\ell<Z_2\) and \(\sum_Cp n(C)\le Z_2^{-1900}\).
Also \(\sum_Cp(1-p_0)=\PP[v_X>V]\le(\Lambda+1)/V_0\).
Markov's inequality bounds the probabilities of violating the
three conditions for a good cell by
\[
 Z_2/Z_2^{40},\qquad Z_2^{800}Z_2/V_0,\qquad Z_2^{800}Z_2^{-1900},
\]
respectively. Their sum is less than \(3Z_2^{-39}\).

Fix a good cell and use the parameters of Lemma~\ref{lem:cellparameters}.
At each changed bin the two residuals become \(f\) and \(f_0\).
Thus for the modified parameters the weighted negative mass is
at most \(Z_2^{-400}\) for every finite bin under \(f\), and also
for every short bin under \(f_0\). Since \(z_j\ge1/2\), we have
\(\widehat R_j\le2(\ell+Z_2^{-400})\) for all finite bins.

We verify \eqref{eq:pairerror} for \(\widehat R,z\), with
\[
 b=\ell+Z_2^{-170},\qquad \epsilon=Z_2^{-185}.
\]
Consider first an average supported on at most two indices.
For each such choice we construct scores \(z'_j\) satisfying
\eqref{scp:pairform} with \(\widehat R\) and \(b\), and estimate
their differences from the original \(z_j\).

\begin{enumerate}
\item For one or two finite bins start with \(f\) and \(h=0\).
\item For \(H\) and a short bin start with \(f_0\) and \(h=R_H\).
By \eqref{scp:credit} the budget is at most \(\ell+Z_2^{-690}\).
Restricting to \(f_0\) changes the short-bin score by at most
\(2(1-p_0)\), since the score is an average of values in \([1/2,2]\).
\item For \(H\) alone, or \(H\) and a bin with \(s_j>t_0\),
take all comparison scores equal to one. We have \(R_H\le b\)
by \eqref{scp:credit}. If there is a finite bin, its score and
parameter satisfy \(|z_j-1|\le1/t_0\) and
\[
 \widehat R_j\le(\ell+Z_2^{-400})/(1-1/t_0)< b.
\]
The two deficits in \eqref{scp:pairform} are then equal and in
\([0,b]\), so the comparison holds directly.
\end{enumerate}
In the first two cases use Lemma~\ref{pair:repair} for the finite
bins with the modified parameters, \(L'=\ell\) and
\(\eta'=Z_2^{-400}\). A single bin needs only one correction.
By \(\ell\le Z_2^{40}\) the added measure satisfies
\[
 \int(1+v)\,dU'\le200(\ell+2)^3Z_2^{-400}<Z_2^{-279}.
\]
Adding it and normalizing increases the mean floor by at most
\(Z_2^{-279}\), since the floor is nonnegative. Thus the new budget
is below \(b\). The parameters remain fixed and the corrected
scores satisfy \eqref{scp:pairform} by Lemma~\ref{scp:stability}.
Each score changes by at most \(2\int dU'\), since the corrected
law is a mixture with weight at most \(\int dU'\) on the added part.

In all three cases, since each \(\widehat R_i\le4Z_2^{40}\), the
error in either product on returning to \(z\) is at most
\[
 4Z_2^{40}(2Z_2^{-279}+2Z_2^{-800}+Z_2^{-500})<\epsilon .
\]
In particular
\[
 0\le b-\av{\widehat R}\av{z'}
       \le b-\av{\widehat R}\av z+\epsilon,\qquad
 b-\av{\widehat Rz}\le b-\av{\widehat Rz'}+\epsilon .
\]
Applying \eqref{scp:pairform} to the primed scores gives
\eqref{eq:pairerror} for the original scores on every pair.
Although the corrected law depends on this pair, the last
inequality involves only \(b,\epsilon,\widehat R,z\), all of which
are now fixed on the cell.

Returning to the label fractions as weights, Lemma~\ref{scp:stability}
gives \eqref{eq:pairerror} for the full distribution of \(\widehat R,z\). Restoring \(R\) only
increases \(\av{Rz}\). It increases the product of the means by
at most \(2Z_2^{-350}\), since \(\av{z}\le2\).
Thus the possible loss in the first inequality is controlled by
\[
 b-\ell+\epsilon+2Z_2^{-350}<\kappa .
\]
In particular
\[
 0\le b-\av{\widehat R}\av z+\epsilon\le a_C.
\]
For the other inequality use \(z_j\ge0\), \(b+\epsilon\le\ell+\kappa\)
and \eqref{eq:pairerror} to get
\[
 \ell-\av{Rz}\le b-\av{\widehat Rz}
 \le\epsilon+4b^{2/3}a_C^{1/3}
 \le\kappa+4(\ell+\kappa)^{2/3}a_C^{1/3}.
 \qedhere
\]
\end{proof}

\subsection{The lower bound and the bound on \texorpdfstring{\(Q\)}{Q}}
For the opposite bound, assume that \(B/(mQ)\) is very
small. If the generators of bounded cost account for a sufficiently
large part of the weight, we already get a contradiction from
\eqref{scp:lightlower}. Otherwise we show that most of the generators
have costs close to a common value \(T\), and so it is natural to
measure the length of a word with respect to \(h=Q/T\). By counting
blocked extensions we obtain a lower bound on \(B/(mh)\), whereas
by considering the fractional parts in \eqref{scb:signed} we obtain
an upper bound on the same quantity.

Let us explain the choice of the exponents in the following
proposition. In the first case the generators of bounded cost
already give a contribution of at least \(1/(36Y^{285})\), which
is larger than the proposed lower bound \(Y^{-400}\). In the second
case we need \(h>Y^{200}\), and it is here that we use the exponent
\(2000\) in the assumption on \(Q\), together with
Lemma~\ref{scp:lengthlemma}, which bounds the mean length from
below in terms of \(\sqrt Q\) up to a factor depending on \(Y\).

\begin{proposition}\label{scp:pos}%
\leavevmode\pdfbookmark[3]{Proposition \getrefnumber{scp:pos}}{nav.scp.pos}%
Let \(0<\delta\le1\le\Lambda\), and put
\[
 Y=\lceil10^6(1+\Lambda+\delta^{-1})\rceil,\qquad
 \varepsilon=Y^{-400}.
\]
If \(S\in\Ec\), \(\delta\le\lambda\le\Lambda\), and \(Q\ge Y^{2000}\),
then \(B/(mQ)\ge\varepsilon\).
\end{proposition}
\begin{proof}
Suppose to the contrary that \(B/(mQ)<\varepsilon\).
Take \(T_0=Y^{100}\) and \(\eta_0=Y^{-40}\). We need \(T_0\)
large compared with \(\eta_0^{-1}\) and the lower bound in
\eqref{scp:lightlower} larger than \(\varepsilon\). Indeed, using
\(\lambda^{-1}<Y\) and \(H_\lambda<3Y^2\) gives
\[
 \frac{2T_0H_\lambda}{\eta_0}<6Y^{142}<Q,\qquad
 \frac{\lambda\eta_0^2}{4T_0^2H_\lambda^2}>
       \frac{1}{36Y^{285}}>Y^{-400}.
\]
Hence \(f_{T_0}<\eta_0\).
The total cost share is \(1-\E[v]/Q\), so the labels with \(t_i>T_0\) carry
share greater than \(1-2\eta_0\). If \(\mu_H\) is their label fraction, counting
their occurrences at their parents gives
\[
 1-2\eta_0
 < (\mu_H+\lambda/T_0)\big(1+1/(T_0-1)\big)\E[D]/\lambda .
\]
Indeed \(t_i\le v_y<D_y+1\le D_y(1+1/(T_0-1))\) at these parents,
and \(\sum_{i:t_i>T_0}(1+y_i)\le d\mu_H+Q/T_0\).
Since \(\E[D]/\lambda<1\) and \(\mu_H\le1\), both factors
\(\mu_H\) and \(\E[D]/\lambda\) exceed \(1-4\eta_0\).

Choose a median \(T\) among the costs. Since \(\mu_H>1/2\), we have \(T>T_0\).
At a word with \(D>0\) and \(v\le T_0\), every cost greater
than \(T_0\) gives a blocked extension. Thus
\[
 \PP[D>0]\le B/(md\mu_H)+\E[v]/T_0<\lambda Y^{-80}.
\]
Return to the notation of \eqref{scp:topspread}, with
\(b_i=t_i/Q\) and \(Z=v/Q\).
Since \(\E[Z]=\E[v]/Q\le(\lambda+1)/Q\), we get
\begin{equation}\label{scp:gandnu}
 A\le2(B/m+d\PP[D>0])/Q<4Y^{-80},\qquad
 \sum_i|\nu_i-1/d|<Y^{-39}.
\end{equation}
For \(\omega_i=1-\min(T,t_i)/\max(T,t_i)\), apply
\eqref{eq:relative} at the median \(T/Q\). It gives
\[
 \frac1d\sum_i\omega_i
 <4\big(4Y^{-80}+Y^{-39}+2(\lambda+1)/T_0\big)<Y^{-38}.
\]

Set \(G=\{i:T/2\le t_i\le2T\}\), \(b=|G|\), \(k=d-b\), and \(h=Q/T\).
Here \(h\ge1\) because every \(t_i\le Q\). Let \(n_G(x)=\sum_{i\in G}x_i\), and let \(s_G(x),s_0(x)\) count the
distinct occupied labels inside and outside \(G\). Then
\begin{align}
 &k/d<Y^{-37},\quad \nu_{\mathrm{out}}:=\sum_{i\notin G}\nu_i<Y^{-36},
 \quad n_G\le2h,\quad h/b<2Y^{-99}, \notag\\
 &\E[|1-n_G/h|]<Y^{-35}.                                                  \label{scp:length}
\end{align}
The last estimate follows by bounding the error by
\(\E[v]/Q+\nu_{\mathrm{out}}+\sum_{i\in G}\nu_i|1-T/t_i|\) and using
\(|1-T/t_i|\le2\omega_i\) on \(G\), together with \eqref{scp:gandnu}.

Since \(t_i\ge T/2>1+T/4\) on \(G\), we can apply
\eqref{eq:outsidesupport} with \(l=2h\) and \(a=T/4\) to obtain
\[
 \bar s_0\le(4h/b)\bar s_0+(3k/b)B/m+4h\nu_{\mathrm{out}} .
\]
By \eqref{scp:budget},
\(B/m<2h+\bar s_0\), so \eqref{scp:length} implies
\begin{equation}
 \bar s_0<Y^{-31}h,\quad B/m<3h,\quad
 \bar s<3h,\quad N<9Yh,\quad \E[s_G]>h/(8Y).                            \label{scp:supportG}
\end{equation}
Here \eqref{scp:support} gives the upper bound on \(N\) and also gives
\(\bar s\ge N/(1+2\lambda)\), where \(N\ge\E[n_G]>(1-Y^{-35})h\).
Applying Lemma~\ref{scp:lengthlemma} we get
\(Q/Y\le\min(d,Q)<10^9\max(1,N)^2\le10^9(9Yh)^2\), and so
\(h^2>Q/(81\cdot10^9Y^3)\ge Y^{1997}/(81\cdot10^9)>Y^{400}\).
In particular \(h>Y^{200}\), as we need in \eqref{scp:composition}
below.

Let \(P_G\) be the parents with at least one legal \(G\)-extension.
Each has \(D_y\ge T/2-1\ge T/3\), and \(b|P_G|\ge m\E[s_G]\) by edge counting.
In \eqref{scb:packingineq} use the parents \(P_G\) and these \(b\) labels. Denoting
the count in that lemma by \(J_G=\sum_{y\in P_G}(b-s_G(y))\), we get
\(J_G\ge(b-2h)|P_G|\ge mh/(16Y)>2m\), by \eqref{scp:length} and \eqref{scp:supportG}.
It follows that
\begin{equation}
 B/(mh)\ge Th/(3072bY^2)\ge\lambda/(3072Y^2)>Y^{-4}.                  \label{scp:reserve}
\end{equation}
Indeed, \(J_G>2m\) gives at least \(J_G^2/(4bm)\) missing extensions,
each of depth at least \(T/3\). The denominator is \(3\cdot4\cdot16^2=3072\),
and \(Th/b=Q/b\ge\lambda>1/Y\). The denominator is \(3\cdot4\cdot16^2=3072\),
and \(Th/b=Q/b\ge\lambda>1/Y\).
We also use \(b|P_G|/m\le\E[s_G]+3B/(mT)\le3h\), since each
missing extension there costs at least \(T/3\).

\medskip\noindent
We compare the empirical distribution of the fractional parts of the
costs of occupied \(G\)-labels with that of all \(G\)-labels. Divide \([0,1)\) into
\(J=Y^{10}\) equal half-open intervals. Let \(\pi_j\) be the fraction of
\(G\)-labels in interval \(j\) and \(\zeta_j(x)\) the corresponding fraction among
the \(n_G(x)\) occurrences. Write \(\zeta_x=(\zeta_j(x))_j\), taking \(\zeta_x=\pi\) if \(n_G(x)=0\). Put \(\omega=Y^{-25}\)
and define
\[
 f_j(\zeta)=\min(1,(\zeta_j-\pi_j)_+/\omega),\quad
 H_j(\zeta)=f_j(\zeta)-\sum_l\pi_l f_l(\zeta),\quad F(\zeta)=\sum_j \zeta_jH_j(\zeta).
\]
Then \(0\le\|\zeta-\pi\|_{\TV}-F(\zeta)\le J\omega\), since
\(\|\zeta-\pi\|_{\TV}=\sum_j(\zeta_j-\pi_j)_+\). Write \(j(i)\) for the interval of \(i\).
Expand \(\sum_x n_GF(\zeta_x)=\sum_{x,i\in G}x_i H_{j(i)}(\zeta_x)\) over
legal edges. Moving \(H\) to the parent costs at most \(4m/\omega\), since on each
such edge \(\|\zeta_x-\zeta_y\|_1\le2/n_G(x)\), and each \(H_j\) is
\(2/\omega\)-Lipschitz in this norm. Complete the \(G\)-labels at parents
in \(P_G\), with weight \(1+y_i\). The missing terms have total absolute
value at most \(3B/T\), since \(|H_j|\le1\) and \(D_y\ge T/3\). The completed
sum at each parent is \(n_G(y)F(\zeta_y)\le2h\), using \(\sum_j\pi_j H_j=0\).
Consequently
\begin{equation}
 \E[(n_G/h)\|\zeta_X-\pi\|_{\TV}]
 \le 2J\omega+4/(\omega h)+9/T+2|P_G|/m<Y^{-14}.                       \label{scp:composition}
\end{equation}
The interval length \(Y^{-10}\) is smaller than the lower bound
\(Y^{-4}\) in \eqref{scp:reserve}. The choice \(\omega=Y^{-25}\)
makes the first error \(2Y^{-15}\). The other three errors are
bounded by \(4Y^{-175},9Y^{-100},12Y^{-99}\), respectively, using
\(h>Y^{200}\), \(T>T_0\) and \(|P_G|/m\le3h/b\).
If \(\theta=\{t_i\}\) lies in the interval with left endpoint \(\alpha_j\),
its phase gain at child phase \(u\) is
\(\theta-\1_{u+\theta\ge1}\le
 \alpha_j+1/J-\1_{u+\alpha_j\ge1}\). This last test has absolute value
at most one. Its use as an upper bound avoids moving a phase across a jump
in the wrong direction. In the average gain per \(h\) for the \(G\) occurrences replace
\(\zeta_x\) by \(\pi\) at cost at most twice the left side of \eqref{scp:composition},
then replace \(n_G/h\) by one at cost \(\E[|1-n_G/h|]\). At fixed \(\alpha_j\)
the grid average of the test is at most \(1/J+1/m\). Hence the \(G\)-gain
divided by \(mh\) is less than \(Y^{-9}\). For the outside labels, a line of length \(l+1\)
has total gain \(\sum_{j<l}u_j-lu_l\le l\), where \(u_j\)
is the phase at position \(j\). Thus their total gain divided by
\(mh\) is at most \(\bar s_0/h<Y^{-31}\). Both contributions together
are strictly less than \eqref{scp:reserve}. Equation~\eqref{scb:signed} now gives
\(W>0\), a contradiction.
\end{proof}

\begin{proposition}\label{un:positive}%
\leavevmode\pdfbookmark[3]{Proposition \getrefnumber{un:positive}}{nav.un.positive}%
Fix \(0<\delta\le1\). Write \(\highratio\) for the upper bound in
Proposition~\ref{scp:linear} and put
\[
 Y_\delta=\lceil10^6(1+\highratio+\delta^{-1})\rceil,\quad
 Z_\delta=\lceil10^6(1+\highratio+\delta^{-1}+Y_\delta^{400})\rceil .
\]
For \(S\in\Ec\) with \(\lambda\ge\delta\) we have
\(Q<\max(Y_\delta^{2000},Z_\delta^{24000})\).
\end{proposition}
\begin{proof}
Assume by contradiction that \(Q\) is at least the indicated maximum,
and take \(\Lambda=\highratio\) and \(\varepsilon=Y_\delta^{-400}\).
By Proposition~\ref{scp:pos} we get \(B/(mQ)\ge\varepsilon\), whereas
by Theorem~\ref{scp:poly} we get \(B/(mQ)<\varepsilon\), a contradiction.
\end{proof}

\section{Replacing a summand when \texorpdfstring{\(\lambda\)}{lambda} is small}\label{sec:small}
In view of Proposition~\ref{un:positive}, it remains to bound \(Q\) in
the case where \(\lambda\) is small. Since in this case \(Q<d\), by
Lemma~\ref{scp:lengthlemma} it suffices to bound \(N\), i.e., the
average number of summands in our chosen factorizations of the
Ap\'ery elements.

In order to explain the idea of the proof, let us return to the
semigroup \(\langle5,6,8\rangle\) in Example~\ref{ex:marks}. Recall
that upon choosing uniformly an occurrence of a generator and
removing it from the corresponding factorization, the fractional
part increases on average by \(1/3\). On the other hand, if we choose
a word uniformly and add to its fractional part, modulo one, either
of the two costs independently of the word, then the average change
is zero. Note that in passing from the second choice to the first
one we change the distribution of the word, as a word with more
summands occurs with larger probability, and in addition we introduce
a dependence between the word and the label, since the label which
we remove necessarily appears in the word.

The total variation distance \(\tau\) measures the change in the distribution of
the word. To study the dependence between the word and the label we proceed as
follows. We order the summands of a word at random and, given
half of them, consider the conditional distribution of a label in
the remaining half. The advantage of considering this distribution
is that, on the one hand, by sampling we can compare the probabilities
which it assigns to intervals with the corresponding frequencies
in the word, and on the other hand, by conditioning on all the
remaining slots except one, we can compare it with the distribution
of a proposed insertion, which is close to uniform for \(\lambda\) small.

Now, assuming that \(W\le0\), by \eqref{prob:gain} the average increase
upon deletion is at least
\[
                    g+\frac{1-1/m}{2N},\qquad g=\frac B{mN}.
\]
For this reason it does not suffice to know that the error in the above comparisons tends to zero, since
both terms in this lower bound can be small. We first give an
estimate which implies that \(g\) is small and that most of the costs
are close to their median, and then use this information to bound
the errors in terms of \(g\) or \(1/N\), according to which is larger.
It is here that we need to distinguish between the two ways of
counting rejections appearing in Example~\ref{ex:marks}.

We keep the notation on page~\pageref{sec:key} and put
\(b=1/N\), \(\beta=N/d\).

\subsection{Rank concentration}
In order to compare the numbers of words of successive ranks we use
the following inequality of Bekmetjev, Brightwell, Czygrinow and
Hurlbert \cite[Theorem~1.7]{multisetshadow}, for which we include
the proof as we make use of the fact that the parameter is real.
Recall that the \term{shadow} \(\partial\mathcal A\) of a family of
multisets consists of all the multisets which we obtain by deleting
one occurrence from a member of \(\mathcal A\), and denote \(B_0(x)=1\) and
\[
 B_j(x)=\binom{x+j-1}{j}=\frac{x(x+1)\cdots(x+j-1)}{j!}
 \qquad(j\ge1,\ x\ge0).
\]
\begin{lemma}\label{lem:multiset-shadow}
If \(\mathcal A\) consists of \(n\)-element multisets and
\(|\mathcal A|=B_n(k)\), where \(n\ge1\) and \(k\ge1\) is real, then
\(|\partial\mathcal A|\ge B_{n-1}(k)\).
\end{lemma}
\begin{proof}
We induct on the number of available labels, numbered from \(1\).
One label is immediate, as is \(k=1\), since a nonempty family
of positive degree has nonempty shadow.

Fix two distinct labels \(1,i\). With all other multiplicities fixed, let
\(r\) be the number of positions occupied by these two labels.
The possible multiplicities of label \(1\) form a subset of
\(\{0,\ldots,r\}\). Move this subset to the upper end of the
interval, preserving its size. Do this on every such slice.

This operation cannot enlarge the shadow. Indeed, in a fixed
slice of the shadow, deletion of a label outside the pair contributes
a set of unchanged size, now at the upper end, for each such label.
Deletion inside the pair from a slice of size \(l\) and degree
\(r\ge1\) gives at least \(\min(l,r)\) points. To see this, let \(E\subseteq\{0,\ldots,r\}\) be the occupied
multiplicities in the slice. If \(j\notin E\), the map
\[
 q\longmapsto
 \begin{cases}
 q,&q<j,\\
 q-1,&q>j
 \end{cases}
 \qquad(q\in E)
\]
is injective and takes values in its shadow. Below \(j\) we delete
the other label, and above \(j\) we delete label \(1\).
Thus a nonfull slice has at least \(|E|\) shadow points. For a full
slice all \(r\) points occur. After moving
the slice, precisely \(\min(l,r)\) points occur at the upper end.
All contributions to the same shadow slice are now nested, proving
the assertion about their union.

Repeat for all \(i\ne1\) until no change occurs. Each change increases
the total multiplicity of label \(1\), so this terminates. Denote
the resulting family again by \(\mathcal A\). It suffices to bound
its shadow from below. Now any occurrence may be replaced by label
\(1\) without leaving the family. Let \(\mathcal A_j\) be
the family obtained from members containing precisely \(j\) copies
of \(1\) by erasing those copies. Then
\(\partial\mathcal A_j\subseteq\mathcal A_{j+1}\) for \(j<n\).
Also every shadow member can be obtained by deleting a \(1\), so
\[
 |\partial\mathcal A|=\sum_{j=1}^n|\mathcal A_j|.
\]

Assume by contradiction that the last sum is smaller than
\(B_{n-1}(k)\), so that
\[
 |\mathcal A_0|>B_n(k)-B_{n-1}(k)=B_n(k-1).
\]
Apply the induction hypothesis successively to
\(\mathcal A_0,\ldots,\mathcal A_{n-1}\), which use fewer labels.
It gives \(|\mathcal A_j|\ge B_{n-j}(k-1)\) for \(1\le j\le n\).
Indeed each nonempty family of positive degree \(l\) has size
\(B_l(x)\) for some \(x\ge1\), and \(B_l\) is strictly increasing.
Thus \(x\ge k-1\) at each application, including when \(k-1<1\).
Summation and Pascal's identity give
\(\sum_{j=1}^nB_{n-j}(k-1)=B_{n-1}(k)\), a contradiction.
\end{proof}

The logarithm in the following estimate comes from comparing successive ranks.
Indeed, denoting by \(B_n(d)\) the number of all multisets of rank \(n\) on \(d\)
labels, for \(1\le n<Q\) we have \(B_n(d)/B_{n-1}(d)=(d+n-1)/n>1/\lambda\). On the
other hand, at a rank
where only a small proportion of the multisets belong to \(I\), the
preceding lemma implies that many of the proposed insertions are
blocked. By taking logarithms we can thus compare the difference
between two ranks with the number of blocked insertions.

\begin{lemma}\label{scs:rank}%
\leavevmode\pdfbookmark[3]{Lemma \getrefnumber{scs:rank}}{nav.scs.rank}%
Suppose  \(0<\lambda\le1/4\). Then
\[
 \tau\le \frac{(2+4\lambda)g}{\log(1/\lambda)}
       +\frac{\sqrt\lambda}{N(1-\lambda)^2}.
\]
\end{lemma}
\begin{proof}
Put \(m_n=|I_n|\) and
\(M_n=\binom{d+n-1}{n}\). All populated ranks satisfy \(n\le Q\).
Choose \(h\) minimizing \(|\log M_h-\log m|\) among the integer
ranks \(0\le h\le\lfloor Q\rfloor\).
For \(1\le n\le\lfloor Q\rfloor\) we have
\(M_n/M_{n-1}=(d+n-1)/n\ge d/Q=1/\lambda\). Consequently
\[
 \begin{aligned}
 \log(M_n/m)&\ge\tfrac12(n-h)\log(1/\lambda)
       &&(h<n\le\lfloor Q\rfloor),\\
 M_{h-j}/m&\le\sqrt\lambda\,\lambda^{j-1}
       &&(1\le j\le h).
 \end{aligned}
\]
These follow by placing \(\log m\) on the nearer side of the midpoint
between \(\log M_h\) and either adjacent logarithm. The endpoint choices
of \(h\) obey the same one-sided comparisons.

For a populated positive rank, write
\(m_n=\binom{k+n-1}{n}\) with real \(1\le k\le d\).
Lemma~\ref{lem:multiset-shadow} gives
\[
             |\partial I_n|\ge\binom{k+n-2}{n-1}.
\]
Define
\[
 1+J_n=\frac{(d+n-1)|\partial I_n|}{nm_n}.
\]
Then \(J_n\ge0\) and
\[
 1+J_n\ge\frac{d+n-1}{k+n-1},\qquad
 \sum_{\substack{n\ge1\\m_n>0}}nm_nJ_n=mNG_0.
\]
For the last identity, count all proposed incidences at active parents
of rank \(n-1\), and subtract the \(nm_n\) accepted incidences.
Indeed these parents are precisely \(\partial I_n\). Their proposal
weights sum to \((d+n-1)|\partial I_n|/(mN)\), and the legal
weights sum to \(nm_n/(mN)\), by counting marks in the children.
If \(J_n\le1/(2\lambda)\), then
\[
 k\ge\frac{d(1-\lambda J_n)}{1+J_n},
 \qquad
 \log(M_n/m_n)\le n\log(d/k)\le(1+2\lambda)nJ_n.
\]
Indeed \(k(1+J_n)\ge d-(n-1)J_n\), and
\(n-1\le Q=\lambda d\). Each factor \((d+i)/(k+i)\) in
\(M_n/m_n\) is at most \(d/k\). Finally \(\log(1+J_n)\le J_n\) and
\(-\log(1-\lambda J_n)\le2\lambda J_n\).
For \(J_n>1/(2\lambda)\), use \(n-h\le n\) and
\(\log(1/\lambda)<1/(2\lambda)<J_n\).
Thus in both cases, for \(n>h\) with \(m_n>0\),
\[
 (n-h)\log(1/\lambda)\le(2+4\lambda)nJ_n.
\]
In the first case we use \(\log(M_n/m)\le\log(M_n/m_n)\).
Multiplying by \(m_n/m\) and summing gives
\[
 \E_U[(n-h)_+]
 \le\frac{(2+4\lambda)NG_0}{\log(1/\lambda)}.
\]
The low-rank deviations have mean at most
\(\sqrt\lambda\sum_{j\ge1}j\lambda^{j-1}
=\sqrt\lambda/(1-\lambda)^2\).
Finally, \(|N-h|\le\E_U[|n-h|]\), so
\[
 2\tau=N^{-1}\E_U[|n-N|]
 \le2N^{-1}\E_U[|n-h|],
\]
and \(G_0\le g\) by Lemma~\ref{scb:budgets}.
\end{proof}

\subsection{Sampling half of a word}
\par\smallskip
\pdfbookmark[3]{Ordered observations}{methods.prefixes}%
In comparing two samples of labels we are interested in how often
the cost, or its fractional part, is smaller than a given value.
Accordingly, given two distributions \(\nu,\nu'\) on the ordered
observations \(z_1<\cdots<z_s\), we denote
\[
 \|\nu-\nu'\|_{\mathrm K}
 =\max_{0\le j\le s}
       \left|\sum_{k=1}^j(\nu(z_k)-\nu'(z_k))\right|.
\]
This is the \term{Kolmogorov distance} between the two distributions,
where we group together equal observed values. Note that both
\(z<t\) and \(z\le t\) give initial intervals, and that this distance
is bounded by the total variation distance. Moreover, since any
interval is a difference of two initial intervals, the probabilities
which the two distributions assign to it differ by at most
\(2\|\nu-\nu'\|_{\mathrm K}\).

More generally, put \(D_j=\sum_{k\le j}(\nu(z_k)-\nu'(z_k))\).
Since \(D_0=D_s=0\), summation by parts gives
\begin{equation}\label{prob:ordered}
 \E_\nu[f]-\E_{\nu'}[f]
   =\sum_{j=1}^{s-1}D_j\big(f(z_j)-f(z_{j+1})\big).
\end{equation}
Thus the absolute difference is at most \(\|\nu-\nu'\|_{\mathrm K}\) times
\(\sum_{j<s}|f(z_{j+1})-f(z_j)|\), the \term{variation} of \(f\) in this order.

\begin{example}\label{ex:variation-test}
For \(0\le u<1\), the function
\(f(z)=\{u+z\}-u=z-\1_{\{z\ge1-u\}}\) on \([0,1)\) is the difference
of two increasing functions of variation at most one each. The bound
\(2\|\nu-\nu'\|_{\mathrm K}\) is uniform in \(u\). A bound of this kind can
therefore be used even if the word being sampled determines the threshold.
\end{example}

\par\smallskip
\pdfbookmark[3]{Splitting a sample into two groups}{methods.pairing}%
In order to compare the frequencies of labels in two disjoint samples,
note that we can divide a set of positions uniformly into two halves
by pairing the positions at random and, independently for each pair,
choosing with equal probabilities which of its two positions belongs
to the first half. This allows us to reduce the comparison to an
estimate on sums of independent signs.

\begin{example}\label{ex:mismatch}
Suppose the four ordered labels are \(1,1,2,3\) and we observe
two positions chosen uniformly. The empirical mass of label \(1\)
in the observed group is \(0,1/2,1\) with probabilities
\(1/6,4/6,1/6\), respectively. Its mass in the other group is
determined by the observed mass. In particular the groups are
dependent even though their averages agree.
\end{example}

For background on bounds for partial sums see
\cite[Ch.~2]{Yadin} and \cite[Ch.~4]{Durrett}.

\begin{lemma}\label{prob:maximal}
Given \(n\ge1\) independent signs, each equally likely to be \(1\) or
\(-1\), denote by \(T_j\) the sum of the first \(j\) signs and by
\(H_n=\max_{0\le j\le n}|T_j|\) the largest absolute value of these
partial sums. Then
\[
 \PP[H_n\ge a]\le2e^{-a^2/(2n)}\quad(a>0),\qquad
 \E[H_n]\le2\sqrt n .
\]
\end{lemma}
\begin{proof}
For \(t>0\), by independence and by comparing power series we have
\(\E[e^{tT_n}]=(\cosh t)^n\le e^{nt^2/2}\). On the other hand, given
that \(j\) is the first index for which \(T_j\ge a\), the remaining
signs are independent of this event, and so the conditional expectation
of \(e^{tT_n}\) is at least \(e^{ta}(\cosh t)^{n-j}\ge e^{ta}\).
Summing over the possible values of this first index, we get that
the probability of such a crossing is at most \(e^{nt^2/2-ta}\),
which, upon taking \(t=a/n\) and using symmetry for \(-T_j\), gives the
first inequality. The second follows by Cauchy--Schwarz, since
\(\E[H_n^2]=\int_0^\infty\PP[H_n^2>u]\,du\le4n\).
\end{proof}

\begin{lemma}\label{prob:bridge}
Choose \(\ell\) of \(2\ell\) ordered positions uniformly, \(\ell\ge1\).
Give the chosen positions sign \(+1\) and the others sign \(-1\).
Put \(S_0=0\) and let \(S_j\) be the sum of the first \(j\) signs. Then
\[
 \E\!\left[\max_{j\le2\ell}|S_j|\right]\le4\sqrt{\ell}.
\]
For \(1\le h\le2\ell\) and \(a>0\),
\begin{equation}\label{prob:bridgetail}
 \PP\!\left[\max_{j\le h}|S_j|\ge a\right]\le4e^{-a^2/(8h)}.
\end{equation}
\end{lemma}
\begin{proof}
Choose a uniform pairing of the positions. In each pair assign
opposite signs in a uniformly chosen order, independently across pairs.
The resulting signs are \term{exchangeable}, meaning that their
joint law is unchanged by permuting positions. Since there are
exactly \(\ell\) positive signs, their locations form a uniform
\(\ell\)-subset.

Having fixed the pairing, we consider separately, in their order
of appearance, the signs at the earlier positions of the pairs and
those at the later positions. Although the two lists may depend on
one another, within each list the signs are independent and fair.
Since each \(S_j\) is the sum of one partial sum from each list, the
maximum of \(|S_j|\) is bounded by the sum of the two maxima, giving
the assertion regarding the expectation by Lemma~\ref{prob:maximal}.
Moreover, for \(j\le h\) each partial sum involves at most \(h\) signs,
and if \(|S_j|\ge a\) then at least one of the two partial sums has
absolute value at least \(a/2\). Applying the same lemma to each list
and adding the probabilities gives \eqref{prob:bridgetail}.
\end{proof}

\begin{example}\label{ex:four}
For the pairing \(\{1,4\},\{2,3\}\), the four signs have the form
\((a,b,-b,-a)\). The two lists are \((a,b)\) and \((-b,-a)\).
Each consists of two independent signs although either list
determines the other.
\end{example}

If the positions are listed by label value and each half is divided by
\(\ell\) to form its empirical law, the discrepancy between the two halves
on an initial interval is \(S_j/\ell\) at its endpoint. Thus the maximum
in Lemma~\ref{prob:bridge} controls the discrepancy for every threshold at once.

We now apply the preceding estimates to the distribution of a marked
label, given some of the slots of the word and assuming that the mark
belongs to the remaining slots. For a fixed positive rank we choose
a word uniformly among the words of this rank and order its occurrences
uniformly, and when averaging over the ranks we use their distribution
under \(H^0\), so that the resulting distribution on words is \(\rho\).

\begin{lemma}\label{scs:globalsample}%
\leavevmode\pdfbookmark[3]{Lemma \getrefnumber{scs:globalsample}}{nav.scs.globalsample}%
At fixed rank \(n\ge2\), choose \(n'=2\lfloor n/2\rfloor\) slots uniformly
and split them uniformly into two groups of equal size. Call the first group
the \term{observed group} and the second the \term{test group}. Write \(A,C\) for their
empirical laws on the labels, with a fixed ordering, and \(P'=(A+C)/2\) for the
empirical law of all selected slots. Let \(\mathcal T\) record the rank,
the selection and group assignments, and the labels in the observed group.
The slots are numbered before sampling. The selection and assignments
are independent of their labels given the rank.
Define the random probability measure
\[
 \Pi(J)=\E[C(J)\mid\mathcal T]
\]
for every set of labels \(J\). Then
\[
 \E[\|P'-\Pi\|_{\mathrm K}\mid n_X=n]\le11/\sqrt n,\qquad
 \E_\rho[\|\Pi-\mu\|_{\TV}]\le\delta_0+\lambda .
\]
The first estimate holds at each populated rank \(n\ge2\).
The second averages over all positive ranks, choosing the word
with law \(\rho\). At \(n=1\) we use an empty observed
group and the single slot as the test group, and take \(P'=C\).
\end{lemma}
\begin{proof}
Condition on the multiset of selected labels. List its occurrences in
increasing order of label value, breaking ties independently of the split.
Exactly half the positions receive the observed sign \(+1\), uniformly
among all halves. If an initial interval ends at position \(j\), then
\(A(J)-C(J)=2S_j/n'\) in the notation of Lemma~\ref{prob:bridge}. Hence
\[
 \E[\|A-C\|_{\mathrm K}]\le4/\sqrt{\lfloor n/2\rfloor}\le7/\sqrt n .
\]
On each block of \(\mathcal T\), the measure \(A\) is known. Therefore
\(A-\Pi=\E[A-C\mid\mathcal T]\) and conditional Jensen gives
\(\E[\|A-\Pi\|_{\mathrm K}]\le\E[\|A-C\|_{\mathrm K}]\).
Now \(P'-\Pi=(C-A)/2+(A-\Pi)\), proving the first inequality.

For the second, choose a test slot uniformly. Given \(\mathcal T\) its
label has law \(\Pi\). Reveal also the chosen position and the labels in
all other slots, including any unused slot. If \(y\) is the multiset
of these other labels, the chosen label now has law \(q_y\), namely
\(\mu_y\) conditioned on legality, by Lemma~\ref{scb:kernel}. Thus
\(\|q_y-\mu_y\|_{\TV}=r_y\), and
\(\|\mu_y-\mu\|_{\TV}\le\xi_y\le\lambda\).
The conditional law given the observed group averages the \(q_y\)'s over
the as yet unobserved parent. Total variation is convex under this
averaging. Over all words and slots the parent has law
\((1-r_y)\sigma^0(y)\), so the mean of \(r_y\) is \(\delta_0\).
For rank one the slot is uniform on the unit words, and its label is
uniform. This proves the stated average bound.
\end{proof}

\begin{example}\label{ex:predict}
Consider again Example~\ref{ex:conditional}, where by symmetry
we may take the first slot to be the observed one. Given \(J_1=1\),
the probability that \(J_2=2\) equals \(1/3\), and so
\(\Pi(\{2\})=1/3\), whereas the empirical mass \(C(\{2\})\) is the
indicator of the event \(J_2=2\).

Note that although for a fixed set the two conditional means agree,
this need no longer hold when the set itself depends on the whole
word \(X\). Indeed, let \(\mathcal J_X=\{2\}\) if the word contains
the label \(2\) and \(\mathcal J_X=\varnothing\) otherwise. Evaluating
the same prediction \(\Pi\) at this random set means that
\(\Pi(\mathcal J_X)=\sum_{j\in\mathcal J_X}\Pi(\{j\})\), and since,
given \(J_1=1\), the set is nonempty precisely when \(J_2=2\), we get
\[
 \E[C(\mathcal J_X)\mid J_1=1]=\frac13,\qquad
 \E[\Pi(\mathcal J_X)\mid J_1=1]=\frac13\cdot\frac13=\frac19 .
\]
Another way to see why we get \(1/9\) in the second equality is to
keep \(\mathcal J_X\) from the original word and choose the second
label again, independently given the first. The new label belongs
to \(\mathcal J_X\) precisely when both choices give \(2\), an observation
which we use for words of higher rank in Lemma~\ref{lem:predictor}.
\end{example}

\par\smallskip
\pdfbookmark[3]{The frequency of a set of labels}{nav.frequency}%
We compare the fraction of occurrences in a word belonging to a
given set with the fraction of all \(d\) labels in that set. Let \(A\) be a set of labels,
\(p=\mu(A)\), and \(F_x=\widehat\mu_x(A)\) the fraction of occurrences
in \(A\). Under \(H^0\), let \(i\) be the mark and put \(Y=X-\ee_i\).
We may restrict the ranks to any set of positive probability
and use conditional expectations throughout.
The rank of \(X\) is determined by either \(X\) or \(Y\), since
\(n_X=n_Y+1\). Thus this restriction changes neither the law of
the mark given \(X\) nor its law given \(Y\). These two ways of
conditioning give a useful identity. Write \(q=q_Y(A)\). Then
\begin{equation}\label{eq:frequency}
 \E[(F_X-p)^2]
 =\E\!\left[\frac{q(1-q)}{n_X}\right]+\E[(F_X-p)(q-p)] .
\end{equation}
Indeed, put \(J=\1_A(i)\). Since \(\E[J\mid X]=F_X\), subtracting
the last term from the left gives \(\E[(F_X-p)(J-q)]\).
Now condition on \(Y\). We have \(\E[J\mid Y]=q\) and
\[
 F_X=\frac{n_YF_Y+J}{n_Y+1}.
\]
Only the term containing \(J\) contributes, and
\(\E[J(J-q)\mid Y]=q(1-q)\). This proves \eqref{eq:frequency},
including rank one, where \(n_Y=0\).

The first term in \eqref{eq:frequency} is at most
\(\tfrac14\E[1/n_X]\). To estimate the second we use
\[
 |q-p|\le r_Y+\xi_Y ,
\]
since conditioning the proposal on legality costs \(r_Y\) in total
variation and its empirical part has weight \(\xi_Y\).

As a first application of this comparison, note that while \(g\) appears
in our lower bound on the mean gain, the average cost of conditioning
a proposal on acceptance is \(\delta_0\). Since by Lemma~\ref{scb:budgets}
the difference between the two is at least \(g^2/(1+g)\), we get the
square root appearing in \eqref{scs:g}. In addition, we compare the
costs with a median \(T\), where the reason for truncating at one in
\eqref{scs:width} is that a replacement which changes the cost by
more than one changes the slack by more than the length of the
interval corresponding to depth zero.

\begin{proposition}\label{scs:finite}
Suppose \(W\le0\), \(N\ge6\), and \(0<\lambda\le1/4\).
Choose \(T\) to be a median of the costs \(t_i\) under the uniform label law \(\mu\), attained at a label. Then
\begin{align}
 \beta&\le8g,\qquad 1/m\le\beta b, \label{scs:beta}\\
 g&\le\frac6{\log(1/\lambda)}
              +\sqrt{2\lambda+46/\sqrt N}, \label{scs:g}\\
 \E_\mu[\min(1,|t_i-T|)]&\le450\max(g,b). \label{scs:width}
\end{align}
Also, writing \(k=\max(g,b)\), we have
\[
 \tau\le4k,\qquad
 \PP_U[D>0]\le(1+g)\beta,\qquad \PP_\rho[D>0]\le20k .
\]
If \(Ng\ge1\) and \(1800g<1\), then every circle arc \(J\) satisfies
\begin{equation}\label{scs:arc}
 \sigma^0(u_y\in J)\le\tfrac53(|J|+3606g).
\end{equation}
\end{proposition}
\begin{proof}
Equation~\eqref{prob:gain} and \(W\le0\) imply
\begin{equation}\label{scs:unshifted}
 g+\frac{1-1/m}{2N}
 \le\E_{H^0}\bigl[\{u_x+t_i\}-u_x\bigr].
\end{equation}
In particular \(g<1\), since \(m>1\) and the gain is less than one.
For a fixed child phase \(u\), the label-phase test is
\(s-\mathbf1_{s\ge1-u}\). Its oscillation is at most one and
its integral against a difference of probabilities is at most twice
their Kolmogorov distance by \eqref{prob:ordered}, with the labels
ordered by \(s=\{t_i\}\). Conditional on the whole word, the expected
empirical frequencies in the uniformly selected slots equal its full
empirical frequencies, including when an odd slot is omitted.
We can therefore compute the marked gain using \(P'\).
The error in replacing \(P'\) by \(\Pi\) is bounded pointwise by
\(2\|P'-\Pi\|_{\mathrm K}\), even for a word-dependent threshold.
Replacing \(\Pi\) by \(\mu\) costs at most \(\|\Pi-\mu\|_{\TV}\),
since the test has oscillation at most one. Lemma~\ref{scs:globalsample},
with the trivial bound at rank one, bounds the gain over the independent
label experiment by
\(\delta_0+\lambda+22/\sqrt N\).
Here we use
\(\E_\rho[n^{-1/2}]=\E_U[\sqrt n]/N\le N^{-1/2}\).
Each cost is a multiple of \(1/m\), so the gain for an independent uniform label has zero
mean under \(U\), and its mean under \(\rho\) has absolute value at most \(\tau\),
since at each fixed cost the gain as a function of phase has
oscillation at most one.
Using \(\delta_0\le g/(1+g)\), we obtain
\[
 \frac{g^2}{1+g}\le\tau+\lambda+22/\sqrt N.
\]
Since \(\sqrt\lambda/(1-\lambda)^2\le8/9\),
Lemma~\ref{scs:rank} and \(g<1\) imply
\[
 g^2\le\frac{6g}{\log(1/\lambda)}
                      +2\lambda+46/\sqrt N.
\]
Solving this quadratic inequality by
\(x^2\le ax+c\Rightarrow x\le a+\sqrt c\) for \(a,c\ge0\) proves \eqref{scs:g}.

Let \(P\) be the active parents, and put
\(J=\sum_{y\in P}(d-|\operatorname{supp}y|)\).
Since \(n_y\le Q\le d/4\),
\[
 (d+Q)|P|\ge mN,\qquad J\ge(d-Q)|P|\ge3mN/5.
\]
Apply Lemma~\ref{scb:packing}, with all \(d\) labels. Each blocked extension
at an active parent contributes at least \(1/(mN)\) to \(G_0\), whence
\[
 G_0\ge\frac{J(J/m-1)}{2dmN}
 \ge\frac{3(3N/5-1)}{10d}\ge\frac{13N}{100d}.
\]
The last inequality uses \(N\ge6\). Now \(G_0\le g\) proves
\(\beta<8g\). Also \(m>d\), so \(1/m\le1/d=\beta b\).

We next bound the mass of the words with \(D>0\). All legal directions,
counted with weights \(1+x_i\), contribute at most \(mN\) in total.
All blocked directions at these words, with the same weights, contribute
at most \(B\) since \(D\ge1\). Dividing by \(dm\) gives
\[
 \PP_U[D>0]\le(1+g)\beta,\qquad
 \PP_\rho[D>0]\le(1+g)\beta+\tau.
\]
Lemma~\ref{scs:rank} gives
\(\tau\le4k\), since \(\lambda\le1/4\), \(\log4>1\) and
\(\sqrt\lambda/(1-\lambda)^2\le8/9\).
Thus \(\PP_\rho[D>0]\le20k\).
For the parent \(Y\) of a uniform mark we have
\(\xi_Y\le n_X/d\le\lambda\), and hence
\[
 \E_{H^0}[\xi_Y]\le\E_\rho[n_X/d]
 \le\E_U[n_X/d]+\lambda\tau\le9k.
\]
For any set \(A\) of labels let \(F_X,p\) be as in \eqref{eq:frequency}.
Since \(|F_X-p|\le1\), \(\E_{H^0}[r_Y]=\delta_0\le g\) and
\(\E_\rho[1/n_X]=(m-1)/(mN)\le b\), that identity gives
\begin{equation}\label{eq:coarsefrequency}
 \E_\rho[(F_X-p)^2]\le b/4+\delta_0+9k\le11k .
\end{equation}

It remains to see why the costs must be close to their median.
For a terminal word the slack is precisely its phase. Replacing a
summand by a more expensive one near phase zero may make the slack
negative. Replacing it by a cheaper one near phase one may give
positive depth. Both events are rare in a stationary update, as
we now make precise.

Given a label \(j\) with \(t_j>T\), denote by \(E_j\) the event that \(X\)
is terminal and \(u_X<\min(1,t_j-T)\), and by \(A_j\) the set of labels
of cost at most \(T\). Note that on \(E_j\) replacing any occurrence in
\(A_j\) by \(j\) gives negative slack. Similarly, for \(t_j<T\) we take
\(E_j\) to be the event that \(X\) is terminal and
\(u_X>1-\min(1,T-t_j)\), and \(A_j\) to be the set of labels of cost at
least \(T\), so that on \(E_j\) such a replacement gives slack larger
than one. Finally, if \(t_j=T\) we take \(E_j\) to be empty and \(A_j\)
to consist of all the labels.

In either direction \(p=\mu(A_j)\ge1/2\). Write \(F_X\) for the
fraction in \(A_j\). By Cauchy--Schwarz and \eqref{eq:coarsefrequency},
\[
 \tfrac12\PP_\rho[E_j]\le
 \E_\rho[F_X\1_{E_j}]+\sqrt{11k\,\PP_\rho[E_j]}
 \le\E_\rho[F_X\1_{E_j}]+\tfrac14\PP_\rho[E_j]+11k .
\]
Now average over \(j\) with law \(\mu\). In a stationary replacement,
given the deletion, each \(j\) is proposed with probability at least
\(\mu(j)/(1+\lambda)\). On \(E_j\), deleting a label in \(A_j\)
and proposing \(j\) forces rejection or an updated word of positive
depth. These events for the different proposed labels are disjoint.
By stationarity,
\[
 \sum_j\mu(j)\E_\rho[F_X\1_{E_j}]
 \le(1+\lambda)(\delta_0+\PP_\rho[D>0])\le27k.
\]
Under \(\rho\) the probability of each phase interval differs from
its length by at most \(\tau+1/m\). More explicitly, putting
\(a_j=\min(1,|t_j-T|)\), we have
\[
 a_j-\tau-1/m-\PP_\rho[D>0]\le\PP_\rho[E_j]
 \le4\E_\rho[\widehat\mu_X(A_j)\1_{E_j}]+44k .
\]
Averaging this inequality in \(j\) gives
\[
 \E_\mu[\min(1,|t_i-T|)]
 \le4(27+11)k+\tau+1/m+\PP_\rho[D>0]
 \le177k<450k ,
\]
using \(1/m\le b\le k\). The weaker constant \(450\) in \eqref{scs:width} suffices.

Assume \(Ng\ge1\). When \(1800g<1\), Markov's inequality in \eqref{scs:width}
puts at least three quarters of all labels within
\(1800g=4\cdot450g\) of \(T\). Since
\(\mu_y\ge\mu/(1+\lambda)\), a parent in an arc \(J\) gives
at least \(3/(4(1+\lambda))\) of its proposal mass to these labels.
Accepted children lie in a fixed translate of \(J\), enlarged by
\(1800g\) at either end. Their mass is at most
\(|J|+3600g+\tau+1/m\). The rejected mass is at most \(g\).
Since \(\lambda\le1/4\), we have \(4(1+\lambda)/3\le5/3\).
Adding \(\tau\le4g,\ 1/m\le b\le g\) and the rejected mass gives
\(3606g=(3600+4+1+1)g\) in \eqref{scs:arc}.
\end{proof}

\subsection{Exchange between cost bands}
Recall that we denote by \(\Gamma^0\) the measure on the rejected
proposals. In this subsection we study those rejections for which
the proposed cost \(t_i\) is slightly larger than the median \(T\) and
the phase of the parent belongs to \([0,t_i-T]\). Our aim is to show
that if the measure of these rejections is large, then so is the
measure of the rejections at parents whose slack is larger than
\(3/2\), a fact which we use in the proof of Proposition~\ref{scs:initial}.
For this purpose we compare the two directions of a replacement,
grouping the positive differences \(t_i-T\) in intervals \([\ell,2\ell)\)
so as to bound the number of the corresponding phase intervals
which can contain a given point.

\begin{lemma}\label{lem:restricted-flow}
Use the stationary replacement experiment with word law \(\rho\).
For each \(j\) in a finite index set, let \(\mathcal M_j\) be a
collection of accepted moves which delete a label outside a set
\(S_j\) and insert a label in \(S_j\). Given \(n_0\ge1\) and
\(0\le\theta_j\le1\), suppose that each source of a move in
\(\mathcal M_j\) has rank at least \(n_0\) and at most a fraction
\(\theta_j\) of its occurrences in \(S_j\), and that each target
belongs to a set \(\mathcal B_j\). Suppose also that each word
belongs to at most \(q_*\) of the sets \(\mathcal B_j\). Then the accepted mass, summed
over the designated collections, is at most
\[
 \sum_j\operatorname{Flow}(\mathcal M_j)
 \le\sum_j\theta_j\rho(\mathcal B_j)+\frac{q_*}{n_0}.
\]
Here \(\operatorname{Flow}(\mathcal M_j)\) is the probability that
the update makes one of the moves in \(\mathcal M_j\).
\end{lemma}
\begin{proof}
At a parent \(y\), the mass of a legal move from \(y+\ee_i\) to
\(y+\ee_l\), with \(i\ne l\), is
\[
 \frac{1+y_i}{mN}\,\frac{1+y_l}{d+n_y}.
\]
Interchanging \(i,l\) leaves this expression unchanged. Summing
over the designated moves therefore gives the same mass as summing
over their reversals.
Since a move in \(\mathcal M_j\) preserves the rank \(n\) and increases the
fraction of occurrences in \(S_j\) by precisely \(1/n\), this fraction in the
resulting word is at most \(\theta_j+1/n_0\). Now every corresponding reverse move
necessarily deletes one of these occurrences, and so, bounding the probability of
the subsequent proposal by one, we get
\[
 \operatorname{Flow}(\mathcal M_j)
 \le(\theta_j+1/n_0)\rho(\mathcal B_j).
\]
Summing in \(j\) and using
\(\sum_j\rho(\mathcal B_j)\le q_*\) proves the claim.
\end{proof}

We can now explain the choice of intervals whose lengths double in
the following theorem. After a replacement, at most three of the
corresponding intervals contain the resulting distance from the end
of the phase interval, and so the last term in
Lemma~\ref{lem:restricted-flow} is only \(3/n_0\), independently of the
number of intervals. Taking \(n_0=\lfloor N/3\rfloor\), the assumption
\(Ng\ge9003\) bounds this term by \(g/1000\).

\begin{theorem}\label{scs:exchange}%
\leavevmode\pdfbookmark[3]{Theorem \getrefnumber{scs:exchange}}{nav.scs.exchange}%
Choose a median \(T\) attained by a label. Suppose \(W\le0\),
\[
 \lambda\le10^{-8},\qquad0<g\le10^{-14},\qquad Ng\ge9003.
\]
Put \(\ell_0=10^{12}g\) and \(\ell_j=2^j\ell_0\) for the finitely many
\(j\ge0\) with \(\ell_j\le1/16\), and
\[
 S_j=\{i:\ell_j\le t_i-T<2\ell_j\},\quad
 \pi_j=\PP_\mu[S_j],\quad P_*=\sum_j\pi_j,\quad M_*=\sum_j\ell_j\pi_j.
\]
Let \(\Xi\) be the \(\Gamma^0\)-mass on pairs with \(i\in S_j\)
for some \(j\) and \(0\le u_y\le t_i-T\).
Then
\[
 \Xi<g/2\qquad\hbox{or}\qquad
 \Gamma^0(v_y>3/2)>g/1000.
\]
\end{theorem}
\begin{proof}
Let \(K=\{i:|t_i-T|\le \ell_0/8\}\).
We take \(\ell_0\) much larger than \(g\) so that few labels
lie in the bands, by \eqref{scs:width}. We also need
\(\ell_0<1/16\). Our assumptions give \(\ell_0\le1/100\), and each band
ends at most \(1/8\) above \(T\).
Since \(Ng\ge9003\) and \(g\le10^{-14}\), we have \(N\ge6\)
and \(\max(g,b)=g\), as needed in Proposition~\ref{scs:finite}.
Applying Markov's inequality to \eqref{scs:width} gives
\[
 P_*\le450\cdot10^{-12},\qquad
 \PP_\mu[K]\ge1-3600\cdot10^{-12}>0.99.
\]
Since \(\ell_j\ge10^{12}g\), \eqref{scs:arc} gives
\(\sigma^0(u_y\le2\ell_j)\le4\ell_j\).

Write \(A=\bigcup_j S_j\) and \(s_A=\PP_{H^0}[i\in A]\).
The mixture formula for \(\mu_y\) gives
\(s_A\le(1+g)(P_*+\lambda)\).
Split \(\sigma^0\) into the actual parent law
\((1-r_y)\sigma^0\) and the rejected parent marginal \(r_y\sigma^0\).
The latter contributes at most \(\lambda g\) to the integrated
empirical part on \(A\), since \(\xi_y\le\lambda\) and \(G_0\le g\).
Actual parents with child rank greater than \(2N\) contribute at
most \(2\lambda\tau\), since \(\rho(x)-U(x)\ge\rho(x)/2\) on these ranks.
On the other parents \(\xi_y\le2N/d\). For \(n\ge2\), deletion
can increase the empirical fraction on \(A\) by at most the factor
\(n/(n-1)\le2\). When the parent has rank zero, \(\xi_y=0\).
On the other ranks the mean child fraction on \(A\) is counted
using \(\E_\rho[\widehat\mu_X(A)]=s_A\). Hence
\[
 \int\xi_y\widehat\mu_y(A)\,d\sigma^0
 \le (4N/d)s_A+\lambda(g+2\tau)<10^{-6}g.
\]
Indeed, after division by \(g\), the upper bound is at most
\(32(1+g)(450\cdot10^{-12}+10^{-8})+9\cdot10^{-8}<10^{-6}\),
using \(N/d\le8g\) and \(\tau\le4g\).
The contribution of the uniform part of the proposal to a crossing in band \(j\) is at most
\(\pi_j\sigma^0(u_y\le2\ell_j)\). Therefore
\[
 \Xi\le4M_*+10^{-6}g,
 \qquad \Xi\ge g/2\ \Longrightarrow\ M_*>g/10.
\]

Suppose for the remainder of the proof that \(\Xi\ge g/2\), so \(M_*>g/10\).
We call the labels in \(K\) \term{core labels}, and consider transitions
from words with many core occurrences and few occurrences in \(S_j\)
to words whose phase belongs to a specified interval. Since the
reverse transition necessarily deletes an occurrence in \(S_j\),
reversibility allows us to bound the mass of these transitions in
terms of the frequency with which we can choose such an occurrence
in the resulting word.

Put \(n_0=\lfloor N/3\rfloor\), \(X_0=1-u_x\), and let \(k_j(x)\)
be the number of \(S_j\)-marks in \(x\).
Thus \(X_0\) measures the distance to the right endpoint of the phase interval.
Apply \eqref{eq:coarsefrequency} to the core labels with
\(\max(g,b)=g\). Since \(\mu(K)>0.99\), the \(\rho\)-mass with
fewer than \(n/2\) core marks is at most \(11g/(0.99-1/2)^2<46g\).
Also \(\PP_\rho[n<n_0]\le\tau\), since \(\rho\le(U-\rho)/2\)
there, and \(\PP_\rho[D>0]\le20g\). Thus these three exclusions
cost at most \(70g\).

Let \(J_j=[\ell_j/8,\ell_j/4]\).
A terminal child with \(X_0\in J_j\) and mark in \(S_j\) has
parent slack in
\[
 Y_j=1+T+[3\ell_j/4,2\ell_j].
\]
Every core proposal there is rejected or produces a nonterminal
child. Each \(Y_j\) is an interval of parent slacks. We write
\(\sigma^0(Y_j)\) for \(\sigma^0\{y:v_y\in Y_j\}\).
The intervals overlap at most twice, since \(2/(3/4)<4\). At
each such parent the proposal assigns the core labels mass at
least \(\PP_\mu[K]/(1+\lambda)\). Counting rejected pairs against
\(G_0\) and legal pairs against the nonterminal child probability gives
\[
 \sum_j\sigma^0(Y_j)
 \le\frac{2(1+\lambda)(g+\PP_\rho[D>0])}{\PP_\mu[K]}<54g.
\]
Consequently
\[
 H_*:=\sum_j\E_\rho\bigl[\mathbf1_{D_x=0,\ X_0\in J_j}\,k_j(x)/n\bigr]
 \le54(P_*+\lambda)g.
\]
Here \(\PP_{\mu_y}[S_j]\le \pi_j+\lambda\) bounds each marked incidence.

Let \(A_j\) consist of terminal words of rank at least \(n_0\)
with \(X_0\in J_j\), at least \(n/2\) core marks, and
\(k_j(x)/n\le \pi_j/200\).
Let \(B_j\) consist of terminal words of rank at least \(n_0\)
with \(X_0\in[\ell_j/2,3\ell_j]\).
Put \(U_*=\sum_j\pi_j\PP_\rho[A_j]\) and \(V_*=\sum_j\pi_j\PP_\rho[B_j]\).
The point of using the two intervals is that the first lies close to
the endpoint, whereas after exchanging a core label for a label in
\(S_j\) the new distance belongs to the second interval.
The grid discrepancy is at most \(\tau+1/m\le5g\).
In the weighted sum defining \(U_*\), excluding a source with
\(k_j(x)/n>\pi_j/200\) costs at most \(200k_j(x)/n\) times its
probability. Summing over the bands costs at most \(200H_*\),
including when \(\pi_j=0\).
Thus
\[
 U_*\ge M_*/8-75P_*g-200H_*
      >M_*/8-10^{-3}g\ge M_*/10,
 \qquad V_*\le5M_*/2+5P_*g\le3M_*.
\]
Indeed \(P_*+\lambda<2\cdot10^{-8}\), and more precisely
\[
 75P_*+200\cdot54(P_*+\lambda)
 \le 10875\cdot450\cdot10^{-12}+10800\cdot10^{-8}<10^{-3}.
\]
Now use \(M_*>g/10\).

At a source in \(A_j\), consider moves which delete a core occurrence and propose a
label in \(S_j\). At least half the marks are core marks and
every parent proposes a band label with probability at least
\(\pi_j/(1+\lambda)\). Hence the total attempted mass over the
bands is at least \(U_*/[2(1+\lambda)]\).
Summed over the bands, the rejected part \(r\) of these attempts is at most
\(\Gamma^0(v_y>3/2)\), because
\(v_y=1-X_0+t_{\mathrm{old}}>3/2\). More precisely the rejected
proposal measure in a stationary update is \((1-r_y)\,d\Gamma^0\),
since the parent has law \((1-r_y)\sigma^0\). The proposed label
belongs to at most one \(S_j\), even at shared endpoints of source
intervals. Thus summing these moves counts no rejection twice.
For the accepted part we apply Lemma~\ref{lem:restricted-flow}.
For an accepted target \(x'\) we have
\[
 1-v_{x'}=X_0+t_{\mathrm{new}}-t_{\mathrm{old}}
       \in[\ell_j/2,3\ell_j]\subset(0,1),
\]
since \(|t_{\mathrm{old}}-T|\le\ell_j/8\).
Thus \(x'\) is terminal and belongs to \(B_j\).
The core labels lie outside \(S_j\), and the source cutoff is
\(k_j(x)/n\le\pi_j/200\). The target intervals overlap at most three
times, since their endpoint ratio is six and the scales double.
Thus \(\sum_j\PP_\rho[B_j]\le3\). Lemma~\ref{lem:restricted-flow}, with
\(\theta_j=\pi_j/200\) and \(q_*=3\), bounds the accepted mass by
\(V_*/200+3/n_0\). Adding back the rejected part gives
\begin{equation}\label{eq:exchange-flow-accounting}
 \frac{U_*}{2(1+\lambda)}\le r+V_*/200+3/n_0.
\end{equation}
The condition \(Ng\ge9003\) controls the term \(3/n_0\).
Indeed \(n_0g\ge Ng/3-g\ge3001-g>3000\), hence \(n_0M_*>300\).
The cutoff \(\pi_j/200\) at the source then makes the two terms
\(V_*/200\) and \(3/n_0\) small compared with the attempted mass.
If \(\Gamma^0(v_y>3/2)\le g/1000\), then
\(r<M_*/100\), and the preceding inequality has left side at least
\(M_*/25\), while its right side is less than
\(M_*/100+3M_*/200+M_*/100=7M_*/200\).
This contradiction proves the alternative.
\end{proof}

\subsection{Local sampling and the small-ratio bound}\label{sec:small-bound}
For the proof of Proposition~\ref{scs:initial} we need a version of
Lemma~\ref{scs:globalsample} in which, upon restricting ourselves
to a short interval of labels, we also get a smaller error if few of
the observed slots belong to this interval. The reason for estimating
the fourth moment is that this allows us to restrict the estimate to
an event \(E\) of small probability, since by Cauchy--Schwarz we have
\begin{equation}\label{scs:localmoment}
 \E[Z^2\1_E]^{1/2}\le \E[Z^4]^{1/4}\PP[E]^{1/4}
\end{equation}
even if \(E\) depends on the sample.

\begin{lemma}\label{scs:localsample}%
\leavevmode\pdfbookmark[3]{Lemma \getrefnumber{scs:localsample}}{nav.scs.localsample}%
Work at any populated rank \(N/3\le n\le2N\), or under any mixture
of the corresponding within-rank laws, where \(N\ge10^6\),
and use the random equal split of Lemma~\ref{scs:globalsample}.
Write \(A_0=A,\ A_1=C\) for the two empirical laws, keeping
\(P'\) and \(\Pi\) as there. For any fixed subset \(D\)
of the ordered label space there is a nonnegative random variable
\(Z_D\) such that, for \(J\) ranging over initial intervals,
\[
 \sup_J|(P'-\Pi)(J\cap D)|
 \le Z_D(\sqrt{bA_0(D)}+b),\qquad \E[Z_D^4]^{1/4}\le10^4 .
\]
The set \(D\) must be fixed in advance. The bound holds
simultaneously for all \(J\), so the endpoint of \(J\) may depend
on the entire word.
\end{lemma}
\begin{proof}
Fixing the rank, denote \(l=\lfloor n/2\rfloor\), so that \(N/7\le l\le N\),
and condition on the \(2l\) selected occurrences before revealing the
partition. We list first the \(h\) occurrences in \(D\) in increasing
order of label value, breaking ties by slot number, and then the
remaining occurrences. Since the \(l\) observed positions form a
uniform \(l\)-subset of this list, we are in the setting of
Lemma~\ref{prob:bridge}, where for each initial interval \(J\) the
difference \((A_0-A_1)(D\cap J)\) equals \(S_j/l\) for some \(j\le h\).
Write \(H_h=\max_{0\le j\le h}|S_j|\) and \(a=lA_0(D)\).
If \(h=0\), all these differences between \(A_0\) and \(A_1\) vanish.
Otherwise
\(S_h=2a-h\), so \eqref{prob:bridgetail} implies
\[
 \PP[a<h/4\mid\text{selected occurrences}]\le4e^{-h/32}.
\]
Put \(V=7H_h/(1+\sqrt a)\). On \(a\ge h/4\) the denominator is at least
\(\sqrt h/2\). On \(a<h/4\) the ratio \(H_h/(1+\sqrt a)\) is at most
\(h\). For \(s\ge1\), the probability that this ratio exceeds \(s\) is
therefore at most
\[
 4e^{-s^2/32}+4e^{-s/32}\le8e^{-s/32}.
\]
For the first term use \eqref{prob:bridgetail} at \(s\sqrt h/2\)
when \(h>0\). For the second the event is empty unless \(h>s\).
These bounds hold after averaging over the selection and the rank.
Hence \(\PP[V>t]\le8e^{-t/224}\) for \(t\ge0\), using the trivial
bound one for \(t<7\). Integrating the tail gives
\[
 \E[V^4]=\int_0^\infty4t^3\PP[V>t]\,dt
 \le8\cdot4!\cdot224^4<10^{12}.
\]

Let \(B_D=\sqrt{bA_0(D)}+b\), which is known from the observed group.
Since \(l\ge N/7\),
\[
 \frac{1+\sqrt a}{l}
 =\frac1l+\sqrt{\frac{A_0(D)}l}\le7B_D,
 \qquad H_h/l\le B_D V .
\]
In particular the same \(V\) controls all initial intervals.
For each \(J\), condition on \(\mathcal T\). Both \(B_D\) and
\(A_0\) are known, so
\[
 |(A_0-\Pi)(D\cap J)|
 =\big|\E[(A_0-A_1)(D\cap J)\mid\mathcal T]\big|
 \le B_D\E[V\mid\mathcal T].
\]
The same bound holds simultaneously for all \(J\), since there
are only finitely many initial intervals of the label set. Now
\(P'-\Pi=(A_1-A_0)/2+(A_0-\Pi)\), so we may take
\[
 Z_D=V/2+\E[V\mid\mathcal T].
\]
By convexity of the fourth power,
\[
 \E[Z_D^4]\le8\E[(V/2)^4]+8\E[\E[V\mid\mathcal T]^4]
 \le 9\E[V^4]<10^{16}.\qedhere
\]
\end{proof}

Observe that even when \(W=0\), the lower bound in
\eqref{scs:unshifted} exceeds \(g\) by \((1-1/m)b/2\), where
\(b=1/N\). Thus, when \(g/b=Ng=B/m\) is bounded, we need to
estimate the error in the opposite inequality in terms of \(b\),
whereas for \(Ng\) sufficiently large we can allow an error which is
small with respect to \(g\). Accordingly, we distinguish between
\(Ng\le K_0\) and \(Ng>K_0\), where \(K_0=10^{100}\).

In the case \(Ng>K_0\), we bound the sampling error, up to smaller
terms, by \(10^{11}\sqrt{bg}\), which upon division by \(g\) is at most
\(10^{11}/\sqrt{K_0}=10^{-39}\). This allows us to determine where
most of the rejected proposals occur, and thereby obtain a
contradiction to Theorem~\ref{scs:exchange}.

On the other hand, in the case \(Ng\le K_0\) we need to keep the term
\((1-1/m)b/2\) in \eqref{scs:unshifted}, and in particular the error
\(\tau\) arising from changing the distribution of the word needs to
be small with respect to \(b\) even when \(g=K_0b\). By
Lemma~\ref{scs:rank} it suffices for this purpose that
\(K_0/\log(1/\lambda)\) be small, which explains the exponent
\(10^{120}\) in the following proposition. In addition, in this case
we restrict the sampling estimate to offsets of size at most \(\eta\).
Upon dividing by \(b\), two of the errors are proportional to
\(\sqrt{K_0}\eta^{1/4}\) and \(K_0^2/(N\eta)\), respectively, and
taking \(\eta=10^{-280}\) and \(N\ge10^{500}\) makes both errors small
even with the coefficients appearing in Proposition~\ref{prop:gainbounds}
(see the proof of Proposition~\ref{lem:smallbudget} for the details).

\Needspace{7\baselineskip}
\begin{proposition}\label{scs:initial}%
\leavevmode\pdfbookmark[3]{Proposition \getrefnumber{scs:initial}}{nav.scs.initial}%
Put \(\lowratio=2^{-10^{120}}\) and \(N_0=10^{500}\).
If \(S\in\Ec\) and \(\lambda\le\lowratio\), then \(N<N_0\).
\end{proposition}

\begin{proof}[Proof of Proposition~\ref{scs:initial} assuming Propositions~\ref{lem:smallbudget} and~\ref{prop:location}]%
\leavevmode\pdfbookmark[3]{Proof of Proposition \getrefnumber{scs:initial}}{nav.crossing}%
Assume by contradiction that \(S\in\Ec\), \(\lambda\le\lowratio\) and
\(N\ge N_0\), so that by Proposition~\ref{lem:smallbudget} below we
have \(Ng>K_0\). Fix a median cost \(T\) attained at a label and recall
that \(\Xi\) counts, with respect to the original measure \(\Gamma^0\),
the rejections in the intervals of Theorem~\ref{scs:exchange} for
which \(0\le u_y\le t_i-T\). By Proposition~\ref{prop:location} we get
\[
 0<g<10^{-100},\qquad \Xi>0.95g,\qquad \Gamma^0(v_y>3/2)<g/1000 .
\]
But \(W\le0,\ \lambda<10^{-8}\) and \(Ng>9003\), so
Theorem~\ref{scs:exchange} gives either \(\Xi<g/2\) or
\(\Gamma^0(v_y>3/2)>g/1000\), a contradiction.
\end{proof}

\smallskip
In all the results from here through Proposition~\ref{prop:location}
we assume
\begin{equation}\label{eq:small-standing}
                 S\in\Ec,\qquad \lambda\le\lowratio,\qquad N\ge N_0.
\end{equation}
We obtain two upper bounds for the mean change of phase in
Proposition~\ref{prop:gainbounds}, since in the case \(Ng\le K_0\) we need a
sufficiently small sampling error, whereas in the case \(Ng>K_0\) we need to
distinguish the probability of rejection after deletion from the total mass of the
rejected proposals.

\subsection{The change of phase under deletion}\label{sec:central-ranks}
\par\smallskip
We start with the following estimates, which we use in both cases.
\begin{equation}\label{eq:smallscales}
 0<g<10^{-100},\qquad
 \tau\le6\cdot10^{-120}g+10^{-500}b,\qquad 1/m\le8gb.
\end{equation}
Indeed \(\log 2>1/2\) by integrating \(1/x\) on \([1,2]\), and
\(2^{10}>10^3\) gives \(\sqrt\lambda<10^{-501}\).
Thus Lemma~\ref{scs:rank} gives the bound on \(\tau\).
By \eqref{scs:g} and \(N^{-1/2}\le10^{-250}\),
\[
 g\le12\cdot10^{-120}+\sqrt{2\cdot10^{-1002}+46\cdot10^{-250}}
      <10^{-100}.
\]
Equation~\eqref{scs:beta} gives positivity and the mesh bound.

Retain the ranks \(N/3\le n\le2N\).
The discarded \(\rho\)-mass is at most \(3\tau\), since
on the upper tail \(\rho\le2(\rho-U)\), and on the lower tail
\(\rho\le(U-\rho)/2\).
We restrict all three measures to the same ranks and divide by the
retained marked mass. Put
\[
 \mathcal R=\{n:N/3\le n\le2N\},\qquad
 h_{\mathcal R}=\PP_\rho[n_X\in\mathcal R]\ge1-3\tau .
\]
In parent coordinates \(y=x-\ee_i\) set
\[
 dH=h_{\mathcal R}^{-1}\1_{\{n_y+1\in\mathcal R\}}\,dH^0,
 \quad d\sigma=h_{\mathcal R}^{-1}\1_{\{n_y+1\in\mathcal R\}}\,d\sigma^0,
 \quad d\Gamma=h_{\mathcal R}^{-1}\1_{\{n_y+1\in\mathcal R\}}\,d\Gamma^0 .
\]
We divide by the same number in all three definitions in order to
preserve the identity between the measures on legal and illegal pairs.
Of these measures only \(H\) necessarily has mass one. Since a
replacement preserves the rank and is reversible at each fixed rank
by Lemma~\ref{scb:kernel}, the word law under \(H\), being a mixture
of these stationary laws, is again stationary. Each retained word \(x\)
has probability \(n_x/(mNh_{\mathcal R})\le2/(mh_{\mathcal R})<3/m\)
under the child law of \(H\).
Put \(G=\|\Gamma\|\), \(\delta=\int r_y(1-r_y)\,d\sigma\).
Then
\[
 H+\Gamma=\sigma\mu_y,\qquad
 \|\sigma\|=1+G,\qquad G\le g/(1-3\tau),\qquad \xi_y\le2\beta.
\]
The bound on \(\xi_y\) holds on the support of \(\sigma\), where
\(n_y<2N\). Recall the two counts in Example~\ref{ex:marks}.
Here \(\Gamma\) counts all blocked proposals, using parent weights
\(\sigma(y)\). In a replacement we first delete a mark, so the
parent has law \((1-r_y)\sigma\). The rejected proposals in this
experiment have measure \((1-r_y)\,d\Gamma\) and total mass \(\delta\).
In particular
\[
                  G-\delta=\int r_y^2\,d\sigma .
\]
Expectations under \(H\) include any further choices specified
in the experiment.

Fix a median \(T\) attained at a label as in Proposition~\ref{scs:finite}.
Let the \term{signed offset} \(a_i\) be the representative of \(t_i-T\)
modulo one in \([-1/2,1/2)\). For every word \(x\) and every label
\(i\), whether or not \(i\) occurs in \(x\), set
\[
 R_x=\{u_x+T\},\qquad \Phi(x,i)=\{R_x+a_i\}-R_x,\qquad
 \psi(v,a)=\{v\}-\{v-a\}.
\]
On an accepted pair \(x=y+\ee_i\), we have
\(R_x=\{u_y-a_i\}\) and \(\Phi(x,i)=\psi(v_y,a_i)\).
We abbreviate the marked value to \(\Phi\).
Since \(T\) is a multiple of \(1/m\), \(u\mapsto\{u+T\}\)
permutes the phase grid. In particular \(\E_U[\{u+T\}-u]=0\). Changing
the word law to \(\rho\) costs at most \(\tau\) on this test, whose
oscillation is at most one. Passing from the full marked law to \(H\)
costs at most \(6\tau\) on \(\Phi\), whose oscillation is at most two.
Subtracting the median shift from \eqref{scs:unshifted} therefore gives
\begin{equation}\label{scs:retmargin}
 \E_H[\Phi]\ge g+\tfrac12(1-1/m)b-10\tau.
\end{equation}
The retained child law is within \(3\tau+\tau\) of \(U\) in
total variation. Consequently both \(u_x\) and \(R_x\)
have discrepancy at most \(d_0=4\tau+2/m\) on every circle arc.
Here discrepancy means the absolute difference between probability
and arc length. The bound allows either convention at each endpoint.

When writing \(\sigma(J)\) for an arc \(J\), we mean
\(\sigma\{y:u_y\in J\}\). For a label condition \(D\) we write
\(\Gamma(D)=\Gamma\{(y,i):i\in D\}\).

We collect the notation for the restriction below. A superscript
zero always refers to the original measure.
\begin{center}
\small
\renewcommand{\arraystretch}{1.18}
\begin{tabularx}{\linewidth}{@{}p{.35\linewidth}X@{}}
\hline
Symbol & Meaning in the central-rank comparison\\
\hline
\(b=1/N,\quad\beta=N/d\) & Inverse mean rank and mean rank per label.\\
\(\mathcal R,\ h_{\mathcal R}\) & Retained ranks and their mass under \(\rho\).\\
\(H\) & Retained marked probability law.\\
\(\sigma,\Gamma,\ G=\|\Gamma\|\) & Retained proposal and rejected-proposal measures, with rejected mass \(G\).\\
\(\delta=\int r_y(1-r_y)\,d\sigma\) & Rejection probability after deletion.\\
\(a_i\in[-1/2,1/2)\) & Representative of \(t_i-T\) modulo one.\\
\(R_x=\{u_x+T\}\) & Phase after the median shift.\\
\(\Phi(x,i),\ \psi(v,a)\) & The same shifted gain in child and parent coordinates on accepted pairs.\\
\(\Pi\) & Prediction from the observed half of the word (Lemma~\ref{lem:predictor}).\\
\hline
\end{tabularx}
\end{center}
Note that here we use \(\sigma,\delta\) with a different meaning, as
we no longer need the smoothing length or the lower bound on
\(\lambda\) from Section~\ref{sec:positive}.

Both cases use a parameter \(k\) satisfying
\begin{equation}\label{eq:kscale}
                       \max(g,b)\le k<10^{-20}.
\end{equation}
We take \(k=K_0b\) when \(Ng\le K_0\) and \(k=g\) otherwise.
For every \(k\) satisfying \eqref{eq:kscale}, \eqref{eq:smallscales}, \eqref{scs:beta}
and \eqref{scs:width} give
\[
 d_0\le k,\qquad G\le2k,\qquad \xi_y\le16k,\qquad
 \E_\mu[|a_i|]\le450k.
\]
Indeed \(1/m\le8gb,\ G\le g/(1-3\tau)\), and
\(\xi_y\le2\beta\) on the support of \(\sigma\).
For the last bound use \(|a_i|\le\min(1,|t_i-T|)\).

The next lemma controls the probability that a mark belongs to
a given set of labels and its word has phase in a given arc.
It also compares the parent phases with uniform length on the
circle. Since the parent weights have mass \(1+G\), we give
length the same mass.
For a measure \(\nu\) of mass \(1+G\) on the circle put
\[
 \mathcal D(\nu)=\sup_J\bigl|\nu(J)-(1+G)|J|\bigr|,
 \qquad \widetilde\sigma(J)=\sum_i\mu(i)\sigma(J+a_i),
\]
where \(J\) ranges over arcs, with either convention at each endpoint.

\begin{lemma}\label{lem:arcs}%
\leavevmode\pdfbookmark[3]{Lemma \getrefnumber{lem:arcs}}{nav.lem.arcs}%
Assume \eqref{eq:small-standing} and \eqref{eq:kscale}.
For a label set \(D\), write \(p_D=\PP_\mu[D]\),
\(s_D=\PP_H[i\in D]\), and
\(E_D=\int\xi_y\widehat\mu_y(D)\,d\sigma\).
For every such \(D\) and every arc \(J\),
\begin{equation}\label{scs:oldlabels}
 E_D\le100kp_D+100k^2,\qquad s_D\le2p_D+100k^2.
\end{equation}
\begin{equation}\label{scs:jointlocal}
 \PP_H[i\in D,\ u_x\in J]
 \le2\cdot10^4[(|J|+k)p_D+k^2].
\end{equation}
Moreover,
\begin{equation}\label{scs:roughdiscrep}
 \mathcal D(\widetilde\sigma)\le d_0+G+16k(1+G),\qquad
 \mathcal D(\sigma)<3\cdot10^4 k .
\end{equation}
\end{lemma}
\begin{proof}
Deleting one occurrence at these ranks can at most double the
empirical fraction in \(D\), since \(n/(n-1)\le2\).
Splitting \(\sigma\) into the parent marginals of \(H\) and
\(\Gamma\) therefore gives
\[
 s_D\le(1+G)p_D+E_D,\qquad
 E_D\le16k(2s_D+G).
\]
Solving gives \eqref{scs:oldlabels}.
By Markov's inequality at least three quarters of the labels
have \(|a_i|\le1800k\). Accepted proposals of these labels from \(J\)
have \(R_x\) in its enlargement by \(1800k\) at either end.
The rejected proposals have mass at most \(G\). Since
\(\mu_y\ge(1-16k)\mu\), this gives
\[
 \tfrac34(1-16k)\sigma(J)\le |J|+3600k+d_0+G,
 \qquad \sigma(J)\le2|J|+10^4k .
\]
For an accepted proposal, \(u_x\in J\) requires \(u_y\in J+t_i\)
on the circle. In the uniform part of the proposal law we can
therefore bound the contribution from each \(i\in D\) by
\(\mu(i)\sigma(J+t_i)\). Summing gives at most
\((2|J|+10^4k)p_D\). The empirical part contributes at most
\(E_D\), so \eqref{scs:jointlocal} follows from \eqref{scs:oldlabels}.

To prove \eqref{scs:roughdiscrep}, note that the image of
\(\sigma\mu_y\) by \((y,i)\mapsto\{u_y-a_i\}\)
is the law of \(R_x\) under \(H\) plus a measure of mass \(G\).
The first term has discrepancy at most \(d_0\) from uniform.
The second differs from \(G|J|\) on \(J\) by at most \(G\).
Replacing \(\mu_y\) by \(\mu\) gives \(\widetilde\sigma\) and costs at
most \(16k(1+G)\) on any arc. This proves the first bound.

Translating \(J\) by an offset \(a\) changes its \(\sigma\)-mass by at most
\(4|a|+2\cdot10^4k\), by applying the bound on \(\sigma(J)\) above
to the two boundary intervals of length \(|a|\). Thus
\[
 \mathcal D(\sigma)\le \mathcal D(\widetilde\sigma)
       +4\E_\mu[|a_i|]+2\cdot10^4k<3\cdot10^4 k,
\]
using \(\E_\mu[|a_i|]\le450k,\ d_0\le k\) and \(G\le2k\).
\end{proof}

\par\smallskip
Order labels by \(a_i\). Given the word under \(H\), order its
occurrences uniformly and make the split of Lemma~\ref{scs:globalsample},
independently of the original mark. Let \(A_0,A_1\) be the two empirical laws, with \(A_0\)
observed, and put \(P'=(A_0+A_1)/2\). Conditionally on the word the
mean of \(P'\) is its empirical law, even for odd rank. In particular
for any test \(F\) of the full word and the marked label,
\[
 \E_H[F(X,i)]=\E_H\!\left[\sum_j P'(j)F(X,j)\right].
\]
Write \(\Pi=\E[A_1\mid\mathcal T]\), where \(\mathcal T\) records
the rank, the group assignments and the observed labels. As
Example~\ref{ex:predict} shows, for a test depending on \(X\) we
must estimate the error in replacing \(P'\) by \(\Pi\). Once this
is done, the following lemma lets us pass from \(\Pi\) to the law
of a legal insertion.

It is important here to keep the phase of the \emph{first} word.
The second word is used only to realize the conditional prediction
\(\Pi\). In this way we can apply the prediction even to an interval
whose endpoint is determined by the first word.

\begin{lemma}\label{lem:predictor}%
\leavevmode\pdfbookmark[3]{Lemma \getrefnumber{lem:predictor}}{nav.prediction}%
Given \(\mathcal T\), complete the remaining slots a second time,
independently of the first completion and with the same conditional
law. Let \(Y\) be the parent obtained by deleting a uniform test
slot of this second word. Then \(Y\) has law \((1-r_y)\,d\sigma(y)\)
and, under \eqref{eq:small-standing} and \eqref{eq:kscale},
\[
 \E_H[q_Y(j)\mid\mathcal T,X]=\Pi(j)\quad\text{for each label }j,
 \qquad
 \E_H[\|\widehat\mu_Y-\mu\|_{\mathrm K}]\le60\sqrt b+20k .
\]
\end{lemma}
\begin{proof}
Denote by \(X'\) the second ordered word and by \(J\) the label which
we delete from it, where given \(\mathcal T\) we choose the test slot
uniformly and independently of both completions. Note that in odd
rank the unused slot remains in \(Y\). In order to determine the
marginal law of \(Y\), recall that we keep \(\mathcal T\) and use the
original conditional law given \(\mathcal T\), so the joint law of
the copy and the assignments is the same as for the original word.
Thus, given only the copy, by symmetry the chosen slot is uniform
among all its slots, and deleting it gives \(Y\) the law \((1-r_y)\sigma\).

Given \(\mathcal T\), the law of \(J\) is \(\Pi\).
If we also specify the chosen position and all other labels of
the copy, Lemma~\ref{scb:kernel} gives the law \(q_Y\). Indeed,
these data already include every observed label. Averaging and
using independence of the two completions given \(\mathcal T\) gives
\[
 \E_H[q_Y(j)\mid\mathcal T,X]
 =\E_H[q_Y(j)\mid\mathcal T]
 =\PP_H[J=j\mid\mathcal T]=\Pi(j).
\]
The first equality is why we use a second completion. We may now
multiply by any function of \(X,j\), sum in \(j\) and take means.

By convexity of total variation,
\[
 \E_H[\|\Pi-\mu\|_{\TV}]\le\E_H[\|q_Y-\mu\|_{\TV}]
 \le\E_H[r_Y+\xi_Y]\le\delta+16k .
\]
For the Kolmogorov distance let \(P'_{\rm copy}\) be the empirical
law of the selected slots of \(X'\). Omitting the unused slot, if
present, changes the empirical law by at most \(1/n\). Deleting
the mark from \(X'\) also changes it by at most \(1/n\). Thus
\[
 \|\widehat\mu_Y-\mu\|_{\mathrm K}
 \le 2/n+\|P'_{\rm copy}-\Pi\|_{\mathrm K}+\|\Pi-\mu\|_{\TV}.
\]
The copy has the original distribution and the same observed data.
Apply Lemma~\ref{scs:globalsample} at each retained rank \(n\ge N/3\)
and take means. The bound is \(6b+11\sqrt{3b}+\delta+16k\),
which suffices since \(\delta\le G\le2k\).
\end{proof}

We estimate the error in replacing the empirical law by the
prediction. For \(k\le\eta\le1/2\), put
\[
                    f_x(i)=\Phi(x,i)\1_{\{|a_i|\le\eta\}} .
\]
Taking \(\eta=1/2\) includes all labels. The advantage of a
smaller \(\eta\) is that only phases within \(\eta\) of an endpoint
can contribute a jump. On an interval of length \(r\) near the
endpoint, the fourth moment estimate \eqref{scs:localmoment}
saves a factor of order \(r^{1/4}\). Summing over successively
smaller intervals gives the factor \(\eta^{1/4}\) below.

\begin{lemma}\label{lem:strips}%
\leavevmode\pdfbookmark[3]{Lemma \getrefnumber{lem:strips}}{nav.lem.strips}%
Under \eqref{eq:small-standing} and \eqref{eq:kscale}, for \(k\le\eta\le1/2\) we have
\begin{equation}\label{eq:crossings}
 \left|\E_H\!\left[\sum_i(P'(i)-\Pi(i))f_X(i)\right]\right|
       \le 10^{10}\sqrt{bk}\,\eta^{1/4}.
\end{equation}
\end{lemma}
\begin{proof}
Recall that \(R_x=\{u_x+T\}\). Then
\[
 \Phi(x,i)=a_i-\1_{\{a_i\ge0,\ R_x+a_i\ge1\}}
                  +\1_{\{a_i<0,\ R_x+a_i<0\}} .
\]
The linear part, even after truncation, has the same mean against
\(P'\) and \(\Pi\), since the two halves have the same mean empirical law and
\(\E_H[\Pi]=\E_H[A_1]=\E_H[P']\). To treat the two
indicators, use the distance \(1-R_x\) for positive offsets and
\(R_x\) for negative offsets. Keep the displayed endpoint conventions,
since a phase on the grid may hit an endpoint.

For each sign, partition the distances up to \(\eta\) into
\([0,k)\) and the strips
\([r,2r)\cap[0,\eta]\), where \(r=2^jk\le\eta,\ j\ge0\).
At larger distances a retained offset cannot cross. On a strip starting at \(r\),
let \(D\) be the tail of labels of the given sign with
\(|a_i|\ge r\). Then \(p_D\le450k/r\) by \eqref{scs:width}.
On the first interval \([0,k)\) take \(r=k\) and let \(D\) consist
of all labels, so \(p_D=1\). In either case, if \(E\) is the event that the distance
lies in the interval, then
\[
 \PP_H[E]\le r+d_0\le 2r,\qquad
 \PP_H[i\in D,E]\le2\cdot10^4((r+k)p_D+k^2)\le2\cdot10^7 k .
\]
The first bound uses the discrepancy of the retained phases, and the
second is \eqref{scs:jointlocal} applied to the corresponding arc
of child phases. Here \(d_0\le k\le r\) and \((r+k)p_D\le900k\) in both cases.

On \(E\) the truncated crossing selects the offsets in
\([1-R_X,\eta]\) for the positive sign and in \([-\eta,-R_X)\)
for the negative sign. Each interval lies in the corresponding
fixed tail \(D\), even though its endpoint depends on the word.
Lemma~\ref{scs:localsample} bounds the discrepancy on this interval
by \(2Z_D(\sqrt{bA_0(D)}+b)\), since the interval is the
difference of two initial intervals intersected with \(D\).
Conditional on the word, a uniform observed slot is a uniform mark.
Thus \(\E_H[A_0(D)\1_E]=\PP_H[i\in D,E]\). By Cauchy--Schwarz and
\eqref{scs:localmoment}, the error from this strip is at most
\[
 \begin{aligned}
 &2\big(\E_H[Z_D^2\1_E]\big)^{1/2}
       \big(\sqrt{b\,\PP_H[i\in D,E]}+b\sqrt{\PP_H[E]}\big)\\
 &\qquad\le 2\cdot10^4(2r)^{1/4}
    \bigl(\sqrt{2\cdot10^7bk}+b\sqrt{2r}\bigr)
 \le 2\cdot10^8\sqrt{bk}\,r^{1/4}.
 \end{aligned}
\]
Here \(br\le k\) and \(\sqrt{2\cdot10^7}+\sqrt2<5000\).
For either sign,
including the first interval, the sum of \(r^{1/4}\) is at most
\[
 \eta^{1/4}\left(1+\frac1{1-2^{-1/4}}\right)<8\eta^{1/4}.
\]
Adding the two signs proves \eqref{eq:crossings}.
\end{proof}

The next two upper bounds for the mean gain are used for different
purposes. The first retains the actual probability of rejection
\(\delta\), but has an error of order \(\sqrt{bk}\). In the second
we allow the larger mass \(G\) in order to reduce this error. It
is essential that \(G\) occur with coefficient one. Indeed, when
\(Ng\le K_0\), the lower bound we want to contradict may exceed
\(G\) by only about \(b/2\).

\begin{proposition}\label{prop:gainbounds}%
\leavevmode\pdfbookmark[3]{Proposition \getrefnumber{prop:gainbounds}}{nav.prop.gainbounds}%
Assume \eqref{eq:small-standing} and \eqref{eq:kscale}, and put
\(A_k=64k(60\sqrt b+20k)+8\tau\). Then
\[
     \E_H[\Phi]\le \delta+10^{10}\sqrt{bk}+A_k .
\]
For every \(k\le\eta\le1/2\) we also have
\[
 \E_H[\Phi]\le G+10^{10}\sqrt{bk}\,\eta^{1/4}
              +2\eta k+21\cdot10^6 k^2/\eta+A_k .
\]
\end{proposition}
\begin{proof}
Fix \(k\le\eta\le1/2\) and use the test \(f_x\) of
Lemma~\ref{lem:strips}. For a label law \(\nu\) write
\(\nu(f_x)=\sum_i\nu(i)f_x(i)\).
Take \(Y\) from the second completion in Lemma~\ref{lem:predictor},
independent of the first given \(\mathcal T\). We claim that
\begin{equation}\label{eq:gaincomparison}
 \E_H[f_X(i)]\le\E_H[q_Y(f_X)-\mu_Y(f_X)]
                  +10^{10}\sqrt{bk}\,\eta^{1/4}+A_k .
\end{equation}
Indeed, the marked mean on the left equals \(\E_H[P'(f_X)]\) by
conditioning on the word. Replacing \(P'\) by \(\Pi\) costs the first
error by \eqref{eq:crossings}. Now \(f_X\) depends on the entire word. We condition on
\emph{both} \(\mathcal T\) and \(X\), so \(f_X\) is fixed and
Lemma~\ref{lem:predictor} gives
\[
 \E_H[q_Y(f_X)\mid\mathcal T,X]
   =\sum_j f_X(j)\E_H[q_Y(j)\mid\mathcal T,X]=\Pi(f_X).
\]
Averaging proves the required replacement of \(\Pi\) by \(q_Y\).

It remains to bound \(\E_H[\mu_Y(f_X)]\).
As a function of the signed offset, the untruncated test increases
with slope one and has at most one downward jump, of size one.
Its variation is at most two. Setting it to zero outside the
interval adds at most two jumps of size at most one.
Since \(\xi_y\le16k\), equation~\eqref{prob:ordered} and
Lemma~\ref{lem:predictor} show that replacing \(\mu_Y\) by \(\mu\)
costs at most \(4\cdot16k(60\sqrt b+20k)\). Finally, at each fixed label
the test is zero or a difference of two grid permutations. Its mean
under \(U\) is zero. Passing to the retained child law costs at most
\(8\tau\), since it is within \(4\tau\) of \(U\) in total variation.
This proves \eqref{eq:gaincomparison}. The remaining difference
\(q_y(f_x)-\mu_y(f_x)\) is at most \(r_y\), since the oscillation
of \(f_x\) is at most one. Indeed all test values lie in \([-R_x,1-R_x]\),
even after truncation. The mean difference is therefore at most
\(\E_H[r_Y]=\delta\).
Taking \(\eta=1/2\) proves the first bound.

For the second bound let \(D_>=\{i:|a_i|>\eta\}\). Its mass under \(\mu\) is at most
\(450k/\eta\).
For a fixed offset \(a\), the function \(\psi(\cdot,a)\) has zero
Lebesgue mean on the circle. More precisely, for \(a\ge0\) it is
\(a-\mathbf1_{\{\{v\}<a\}}\), and for \(a<0\) it is
\(a+\mathbf1_{\{\{v\}\ge1+a\}}\). Thus its integral against \(\sigma\)
is, up to sign, \(\sigma(J_a)-(1+G)|J_a|\) for an arc of length
\(|a|\).
For the uniform part of the mixture we may first integrate
against \(\sigma\) with coefficient one. Replacing this coefficient
by \(1-\xi_y\) costs at most \(16k(1+G)p_{D_>}\) on \(D_>\).
By \eqref{scs:roughdiscrep} the integral with coefficient one has
modulus at most \(3\cdot10^4kp_{D_>}\). Adding the cost of the
coefficient change and the empirical part from \eqref{scs:oldlabels}
bounds the full integral by
\(4\cdot10^4kp_{D_>}+100k^2\). Since \(p_{D_>}\le450k/\eta\)
and \(\psi\ge-1\), removing rejected proposals gives
\begin{equation}\label{scs:largesmallbudget}
 \E_H[\mathbf1_{D_>}\Phi]
 \le\Gamma(D_>)+2\cdot10^7 k^2/\eta .
\end{equation}

For the small offsets use \eqref{eq:gaincomparison}. Bounding the
first term by \(\delta\) can count some rejections a
second time, since we already include \(\Gamma(D_>)\) in
\eqref{scs:largesmallbudget}. Instead, at fixed \(x,y\), use
\[
 q_y(f_x)-\mu_y(f_x)
 =\sum_{i:\,y+\ee_i\notin I}\mu_y(i)\big(q_y(f_x)-f_x(i)\big).
\]
Indeed, the legal terms of \(\mu_y(f_x)\) sum to
\((1-r_y)q_y(f_x)\). Since the marginal law of \(Y\) is
\((1-r_y)\,d\sigma(y)\), the rejected proposals in the display have
measure \((1-r_y)\,d\Gamma(y,i)\) on averaging.
For \(i\notin D_>\), the difference in parentheses is at most one
by the same oscillation bound.
These terms therefore contribute at most \(\Gamma(D_>^c)\).

For \(i\in D_>\) we have \(f_x(i)=0\). Put \(\ell_x=\min(R_x,1-R_x)\).
An offset of size less than \(\ell_x\) cannot cross the cut. Thus
\[
 q_y(f_x)\le\eta+\PP_{q_y}[|a_i|\ge \ell_x]
 \le\eta+\PP_\mu[|a_i|\ge \ell_x]+16k+r_y .
\]
For a fixed label \(i\), the event \(\ell_X\le|a_i|\) is a phase arc of
length \(2|a_i|\). Hence the mean of the probability under \(\mu\)
in this display is at most \(2\E_\mu[|a_i|]+d_0\le901k\).
Although \(X,Y\) need not be independent, the proposal mass
on \(D_>\) is uniformly at most \(p_{D_>}+16k\).
Use this bound on all terms except \(\eta\), for which we use
the mean rejected mass \(\delta=\E_H[r_Y]\le G\).
The contribution from \(D_>\) is therefore at most
\[
 \eta G+(p_{D_>}+16k)(901k+16k+\delta)
 \le2\eta k+10^6k^2/\eta,
\]
since \(p_{D_>}\le450k/\eta\) and \(G\le2k\).

Note that \(\Gamma(D_>)\) in \eqref{scs:largesmallbudget} and
\(\Gamma(D_>^c)\) in the comparison for small offsets add up to
precisely \(G\). This gives the coefficient one in the second bound,
which now follows by combining the preceding estimates with
\eqref{eq:gaincomparison} and \eqref{scs:largesmallbudget}.
\end{proof}

\subsection{Comparison according to the size of \texorpdfstring{\(Ng\)}{Ng}}
When \(Ng\le K_0\), the gain required by \eqref{scs:retmargin}
exceeds \(G\) by a fixed fraction of \(b\). We apply the second
inequality of Proposition~\ref{prop:gainbounds} with the cutoff
\(\eta\) discussed before Proposition~\ref{scs:initial}.

\begin{proposition}\label{lem:smallbudget}%
\leavevmode\pdfbookmark[3]{Proposition \getrefnumber{lem:smallbudget}}{nav.lem.smallbudget}%
If \(S\in\Ec,\ \lambda\le\lowratio\) and \(N\ge N_0\),
then \(Ng>K_0\).
\end{proposition}
\begin{proof}
Suppose \(Ng\le K_0\). Then \(k=K_0b\) satisfies
\eqref{eq:kscale}, since \(g\le k\le10^{-400}\).
By \eqref{eq:smallscales},
\(\tau/b\le6\cdot10^{-120}K_0+10^{-500}<10^{-18}\).
Using \(G\le g/(1-3\tau)\) and \eqref{scs:retmargin}, we obtain
\[
 G\le g+10^{-18}b,\qquad \E_H[\Phi]>g+0.49b .
\]
Take \(\eta=10^{-280}\). Then \(k\le\eta\le1/2\).
This choice controls both errors in the second inequality of
Proposition~\ref{prop:gainbounds}. Indeed, after division by \(b\),
we have
\[
 10^{10}\sqrt{K_0}\,\eta^{1/4}=10^{-10},\qquad
 \frac{k^2}{b\eta}=\frac{K_0^2}{N\eta}
                 \le10^{200-500+280}=10^{-20}.
\]
Decreasing \(\eta\) improves the first bound and worsens the second.
The proposition now gives
\[
 \frac{\E_H[\Phi]-G}{b}
 \le 10^{-10}+21\cdot10^6\frac{k^2}{b\eta}
       +2\eta K_0+64K_0(60\sqrt b+20k)+8\tau/b<0.001 .
\]
Here we use \(b\le10^{-500}\), \(k=K_0b\) and \(\tau/b<10^{-18}\).
It follows that \(\E_H[\Phi]<g+0.002b\), contradicting the lower
bound \(g+0.49b\).
\end{proof}

From here through Proposition~\ref{prop:location} assume \(Ng>K_0\).
Then \(b/g<10^{-100}\), so \(k=g\) satisfies \eqref{eq:kscale}.
By \eqref{eq:smallscales},
\[
 \frac{\tau+1/m}g
 \le6\cdot10^{-120}+10^{-500}b/g+8b<10^{-110},
 \qquad d_0<10^{-109}g .
\]
Since the error in the first inequality of Proposition~\ref{prop:gainbounds}
is now small with respect to \(g\), we get that \(\delta\) is close to
\(g\). Recall, however, that in \(\delta\) we only count rejections after
a legal deletion, whereas in \(g\) we count all the blocked extensions
with their depths. Thus very little mass can be lost in restricting
the ranks, in passing from proposals to actual replacements and in
omitting the part of the depth above one, as we make precise in the
following lemma.

\begin{lemma}\label{lem:saturation}%
\leavevmode\pdfbookmark[3]{Lemma \getrefnumber{lem:saturation}}{nav.mass}%
Assume \eqref{eq:small-standing} and \(Ng>K_0\).
Put \(\epsilon=10^{-28}\). For the retained measures we have
\begin{equation}\label{scs:epsbudgets}
 \int r_y^2\,d\sigma\le\epsilon g,\qquad
 \int(D_y-1)\,d\Gamma\le\epsilon g,\qquad |G-g|\le\epsilon g.
\end{equation}
In particular both integrals are small compared with the total
rejected mass. The same estimates hold with \(\sigma^0,\Gamma^0,G_0\) in place
of \(\sigma,\Gamma,G\). The \(\Gamma^0\)-mass at discarded ranks
is at most \(\epsilon g\).
\end{lemma}
\begin{proof}
The first inequality of Proposition~\ref{prop:gainbounds} with
\(k=g\) gives
\[
 \E_H[\Phi]\le \delta+
 10^{10}\sqrt{bg}+64g(60\sqrt b+20g)+8\tau .
\]
Comparing with \eqref{scs:retmargin} gives
\begin{equation}\label{scs:uniformsaturation}
 g-\delta\le10^{11}(\sqrt{bg}+g^2)+20\tau<10^{-33}g .
\end{equation}
For the last inequality divide by \(g\) and use
\(\sqrt{b/g}<10^{-50}\), \(g<10^{-100}\) and
\(\tau/g<10^{-110}\). This explains our choice of \(K_0\).

Write \(h=h_{\mathcal R}\). The quantity \(h\delta\) is the
contribution to \(\delta_0\) from the retained ranks. Thus
\(h\delta\le\delta_0\le g\). Using \(1-h\le3\tau\) and
\eqref{scs:uniformsaturation} gives
\[
 0\le g-h\delta=(1-h)g+h(g-\delta)<2\cdot10^{-33}g .
\]
To see what this controls, use \(hG=\Gamma^0(n_y+1\in\mathcal R)\)
and \(G-\delta=\int r_y^2\,d\sigma\). Thus
\[
 g-h\delta
 = (g-G_0)+\Gamma^0(n_y+1\notin\mathcal R)
      +h\int r_y^2\,d\sigma .
\]
All three terms are nonnegative. In particular this bounds the
rejected mass on the discarded ranks directly.

For the original measures, Lemma~\ref{scb:budgets} gives
\[
 \int(D_y-1)\,d\Gamma^0\le g-G_0,\qquad
 \int r_y^2\,d\sigma^0=G_0-\delta_0\le g-h\delta .
\]
Restricting either nonnegative
integral and dividing by \(h>1/2\) gives the required bound for
the retained measures. Finally \(h\delta\le hG\le G_0\le g\),
so
\[
 (1-10^{-33})g<\delta\le G\le g/h\le(1+\epsilon)g .
\]
Here \(1/h-1\le6\tau<\epsilon\). This proves the estimates on
both masses.
\end{proof}

Throughout the proof up to and including Proposition~\ref{prop:location}
we keep \(\epsilon=10^{-28}\). Recall that the signed offset \(a_i\)
determines \(t_i-T\) only modulo one, whereas in order to apply
Theorem~\ref{scs:exchange} we need the actual difference of the
costs. We first show that most of the labels have costs close to \(T\)
and then bound the rejected mass corresponding to the remaining labels.

More precisely, we need an estimate on an interval of width \(z_0g\),
where \(z_0\) is small. At this width \eqref{scs:width} does not suffice,
but the bound on the second moment of the rejection probability in
the preceding lemma allows us to estimate the frequencies even after
conditioning on a phase interval of length \(z_0g\). The resulting
error in a frequency is at most \(\sqrt{20\epsilon/z_0}\), which we
need to be smaller than \(z_0/2\), and this explains our choice of
\(z_0=10^{-6}\) for \(\epsilon=10^{-28}\).

\begin{lemma}\label{lem:narrow}%
\leavevmode\pdfbookmark[3]{Lemma \getrefnumber{lem:narrow}}{nav.lem.narrow}%
Assume \eqref{eq:small-standing} and \(Ng>K_0\).
Put \(z_0=10^{-6}\) and \(w=z_0g\). Then
\(\PP_\mu[|t_i-T|\le w]\ge1-4z_0\).
\end{lemma}
\begin{proof}
We show that two groups of appreciable size cannot have their
costs separated by \(w\) if there are still many labels above the
more expensive group. Otherwise replacing an expensive summand
by a cheap one near the end of the phase interval produces too
many words of positive depth.

\smallskip
For a set \(A\) of labels use \(F_X,p\) as in \eqref{eq:frequency}.
Here \(Y=X-\ee_i\) is again the parent of the original marked word.
We need the stronger estimate
\begin{equation}\label{scs:wordvariance}
 \E_H[(F_X-p)^2]\le10\epsilon g .
\end{equation}
Apply \(2uv\le u^2+v^2\) to the last term of \eqref{eq:frequency}
and use \(q(1-q)\le1/4\) and \(1/n_X\le3b\) in the first. Since \(|q_Y(A)-p|\le r_Y+\xi_Y\le r_Y+16g\)
and \(Y\) has law \((1-r_y)\sigma\), Lemma~\ref{lem:saturation} gives
\[
 \E_H[(F_X-p)^2]\le\tfrac32 b+\E_H[(q_Y(A)-p)^2]
 \le\tfrac32 b+2\epsilon g+512g^2\le10\epsilon g,
\]
using \(b/g<10^{-100}\) and \(g<10^{-100}\).

\smallskip
List the costs in increasing order and write \(q_-,q,q'\) for
those at the fractions \(z_0,1-2z_0,1-z_0\) of the list, rounding
each position up. Put \(A=\{i:q\le t_i\le q'\}\).
Each of the intervals \((-\infty,q_-]\), \([q,q']\) and
\([q',\infty)\) has \(\mu\)-mass at least \(z_0\).
Suppose \(q-q_-\ge w\).

Let \(E\) be the event \(D_X=0,\ u_X>1-w\).
We first check that \(\PP_H[E]\ge w/2\).
Writing \(J=(1-w,1)\), we have \(\PP_H[u_X\in J]\ge w-d_0\).
To exclude words of positive depth we consider separately those
which admit an extension. Indeed, at any such word \(x\) we have
\(\PP_H[X=x]\le3/m\) and \(\sigma^0(x)\ge d/(mN)\), and so
\[
 \PP_H[X\text{ is active},\ u_X\in J]
 \le 3\beta\,\sigma^0(J)\le 3\beta\cdot10^4(w+g)
\]
by \eqref{scs:arc}. In this comparison we use the original measure
\(\sigma^0\), since the rank restriction on parents concerns \(n_x+1\)
whereas that on children concerns \(n_x\).
An inactive word of positive depth contributes
at least \(d\) to \(B\), so all such words have probability at most
\(3g\beta\). The three losses sum to less than \(w/2\), since
\(\beta\le8g,\ d_0<10^{-109}g,\ g<10^{-100}\) and \(w=10^{-6}g\).

By Cauchy--Schwarz and \eqref{scs:wordvariance},
\[
 \E_H[F_X\mid E]\ge z_0-\sqrt{10\epsilon g/\PP_H[E]}
 \ge z_0-\sqrt{20\epsilon/z_0}>z_0/2 .
\]
In a stationary update, start on \(E\),
delete a mark \(i\in A\), and propose a label \(j\) with
\(t_j\le q_-\). Since \(\mu_y\ge\mu/(1+\lambda)\), the probability
of these choices is at least
\[
 \frac w2\,\frac{z_0}2\,\frac{z_0}{1+\lambda}
 >\frac{z_0^3 g}{8}.
\]

The proposed word has slack \(u_X+t_i-t_j\) strictly between
\(1\) and \(q'\), since \(t_i-t_j\ge w\) and \(1<t_j\).
Thus the parent has slack greater than \(1+t_j>2\).
Rejections here have probability at most
\(\int(D_y-1)\,d\Gamma\le\epsilon g\).
Every accepted word has positive depth and blocks all labels of
cost at least \(q'\). It contributes at least \(z_0d\) to \(B\).
By stationarity the probability of these acceptances is at most
the retained mass of their possible targets, hence at most
\(3B/(mz_0d)=3g\beta/z_0\). But
\[
 \epsilon g+3g\beta/z_0<z_0^3g/8 ,
\]
a contradiction. Thus \(q-q_-<w\). The interval \([q_-,q]\)
contains the median and misses at most \(3z_0\) of the label mass.
In particular
\begin{equation}\label{scs:narrowcore}
 \PP_\mu[|t_i-T|\le w]\ge1-4z_0 .
\end{equation}
\end{proof}

Keeping \(w,z_0\) as in Lemma~\ref{lem:narrow}, we call a label
\term{central} if \(|t_i-T|\le w\). Using these labels we obtain a
more precise estimate for the distribution of the phases of the
parents, which implies that the integral of \(\psi\) over all proposals
is close to zero. On the other hand, by \eqref{scs:retmargin} its
integral over the legal pairs is at least \(g-10\tau\). Since the
rejected pairs have mass close to \(g\) and \(\psi\ge-1\), it follows
that \(\psi\) is close to \(-1\) on most of this mass, and this allows
us to determine where most of the rejections occur.

\begin{lemma}\label{lem:cross}%
\leavevmode\pdfbookmark[3]{Lemma \getrefnumber{lem:cross}}{nav.lem.cross}%
Assume \eqref{eq:small-standing} and \(Ng>K_0\). Then \(\mathcal D(\sigma)<20g\) and
\(\int(1+\psi(v_y,a_i))\,d\Gamma(y,i)<2\cdot10^{-4}g\).
\end{lemma}
\begin{proof}
For an arc \(I'\) of length at most \(w\), central proposals and
Cauchy--Schwarz give
\[
 (1-16g)(1-4z_0)\sigma(I')
 \le3w+d_0+\sqrt{\epsilon g\,\sigma(I')}.
\]
Indeed, accepted central proposals from the arc lead to shifted
child phases in its enlargement of length at most \(3w\).
The rejected mass is at most
\(\int_{I'}r_y\,d\sigma\le\sqrt{\epsilon g\,\sigma(I')}\)
by Lemma~\ref{lem:saturation}. Use \(\sqrt{\epsilon gx}\le x/4+\epsilon g\) to get
\(\sigma(I')<7w\).
We use this estimate to improve the bound on \(\mathcal D(\sigma)\).
By the first inequality of \eqref{scs:roughdiscrep},
\(\mathcal D(\widetilde\sigma)\le d_0+G+16g(1+G)<18g\),
since \(|G-g|\le\epsilon g\) and \(d_0<10^{-109}g\).
Under a central translation the symmetric difference lies in two
closed arcs of length at most \(w\), so the mass changes by at most
\(14w\). For any other translation the change is at most \(2\mathcal D(\sigma)\),
since the arcs have the same length.
Consequently
\[
 \mathcal D(\sigma)\le18g+14w+8z_0\mathcal D(\sigma),\qquad
 \mathcal D(\sigma)\le\frac{18+14z_0}{1-8z_0}g<20g.
\]

As in the proof of Proposition~\ref{prop:gainbounds}, the modulus of the integral of \(\psi(\cdot,a)\) against
\(\sigma\) is the discrepancy on one arc of length \(|a|\), hence
less than \(20g\). For a central offset the sharper bound is
\((1+G)w+7w<9w\). Since the noncentral labels have fraction at most \(4z_0\), it follows that
\[
 \left|\sum_i\mu(i)\int\psi(v_y,a_i)\,d\sigma(y)\right|
 \le9w+80z_0g .
\]
To pass from \(\mu\) to \(\mu_y\), use that \(\psi(v_y,\cdot)\)
has variation at most two and \(\xi_y\le16g\).
Lemma~\ref{lem:predictor} bounds the integrated Kolmogorov distance
for the actual parent law. The remaining parent mass is \(G\le2g\)
and the distance there is at most one. Hence the change is at most
\(32g(60\sqrt b+22g)<2\cdot10^{-6}g\).
The full signed proposal integral is therefore below
\((9+80+2)10^{-6}g<9.2\cdot10^{-5}g\).
On accepted pairs \(\psi=\Phi\). Consequently
\[
 \int(1+\psi)\,d\Gamma
 =G+\int\psi\,d(\sigma\mu_y)-\E_H[\Phi] .
\]
By \eqref{scs:retmargin} and \eqref{scs:epsbudgets}, with
\(s=2\cdot10^{-4}\), this yields
\begin{equation}\label{scs:signedmissing}
 \int(1+\psi)\,d\Gamma<sg.
\end{equation}
Indeed, \(G-\E_H[\Phi]\le\epsilon g+10\tau\), where our choice of
\(s\) ensures that \(2s+2\epsilon<1/1000\), an inequality which we use
to exclude the second alternative of Theorem~\ref{scs:exchange}.

\end{proof}

We must now pass from offsets modulo one to the real cost
differences used in Theorem~\ref{scs:exchange}. Call a pair a
\term{positive crossing} if \(a_i>0\) and \(0\le u_y<a_i\).
There \(1+\psi=a_i\), while elsewhere \(1+\psi\ge1/2\).
Keep \(s=2\cdot10^{-4}\) from \eqref{scs:signedmissing}.

\begin{lemma}\label{lem:realcost}%
\leavevmode\pdfbookmark[3]{Lemma \getrefnumber{lem:realcost}}{nav.lem.realcost}%
Assume \eqref{eq:small-standing} and \(Ng>K_0\). Then \(1<T\le1.02\). The total
\(\sigma\mu_y\)-mass of proposals with \(t_i\ge T+1/2\) is less
than \(0.021g\). For all remaining labels \(a_i=t_i-T\).
\end{lemma}
\begin{proof}
For a parent with \(v_y>1.01\), either \(D_y\ge2\) or \(D_y=1\) and
\(u_y>0.01\). The first alternative has rejected mass at most
\(\epsilon g\) by \eqref{scs:epsbudgets}. On a crossing in the second
alternative, \(1+\psi>0.01\). Thus \eqref{scs:signedmissing} bounds the
rejected mass of these crossings by \(100sg\) and that of all
noncrossings by \(2sg\). We obtain
\[
 \Gamma(v_y>1.01)\le(\epsilon+102s)g.
\]
If \(T>1.02\), every central label at \(v_y\le1.01\) is missing.
Thus \(r_y>0.9\) on parents carrying more than \(0.97g\)
of rejected mass, contrary to
\(\int r_y\,d\Gamma=\int r_y^2\,d\sigma\le\epsilon g\).
We conclude \(1<T\le1.02\).

The interval \(1.2\le v_y\le1.4\) has \(\sigma\)-mass
at least \(0.1\). To see this, use terminal children with
\(0.22\le u_x\le0.34\) and a central mark.
Their parents lie in the indicated interval, since
\(v_y=u_x+t_i\) and \(T-w\le t_i\le T+w\). The parent marginal of \(H\) is bounded by \(\sigma\). Hence
\[
 \sigma(1.2\le v_y\le1.4)
 \ge 0.12-d_0-3(1+g)\beta-(8z_0+100g^2)>0.1 .
\]
Indeed \(d_0=4\tau+2/m\) bounds the discrepancy of the retained
child phases. Each retained word has mass at most \(3/m\), and
\(\PP_U[D>0]\le(1+g)\beta\). The last loss bounds the probability
of a noncentral mark by \eqref{scs:oldlabels}.

All labels with \(t_i\ge T+1/2\) are missing on this interval.
Its rejected mass is at most \(7sg\). Indeed a positive crossing
there has \(a_i>0.2\), so the crossings carry at most \(5sg\)
and the other rejections at most \(2sg\).
Let \(D\) be the set of these labels. Since
\(\mu_y\ge\mu/(1+\lambda)\), we have
\(0.1p_D/(1+\lambda)\le7sg\), and hence \(p_D<100sg=0.02g\).
By \eqref{scs:oldlabels} their full proposal mass is at most
\((1+G)p_D+100gp_D+100g^2<0.021g\).
On the remaining labels, \(-0.02<t_i-T<1/2\), so \(a_i=t_i-T\)
as a real number.
\end{proof}

The following proposition concerns the original measure \(\Gamma^0\).
This is where we use the estimate on discarded ranks in
Lemma~\ref{lem:saturation}.

\begin{proposition}\label{prop:location}%
\leavevmode\pdfbookmark[3]{Proposition \getrefnumber{prop:location}}{nav.prop.location}%
Suppose \(S\in\Ec,\ \lambda\le\lowratio,\ N\ge N_0\)
and \(Ng>K_0\). Then \(0<g<10^{-100}\) and, with \(\Xi\)
as in Theorem~\ref{scs:exchange},
\[
                 \Xi>0.95g,\qquad \Gamma^0(v_y>3/2)<g/1000 .
\]
\end{proposition}
\begin{proof}
The bound on \(g\) is \eqref{eq:smallscales}. By
Lemma~\ref{lem:realcost} we may discard the labels with
\(t_i\ge T+1/2\) at a cost of less than \(0.021g\) in
\(\Gamma\)-mass. On all remaining labels \(a_i=t_i-T\).

By \eqref{scs:signedmissing},
positive crossings with \(a_i\ge1/16\) carry at most \(16sg\).
Those with \(a_i\le10^{12}g\) carry at most
\[
 \sqrt{\epsilon g\,\sigma(0\le u_y\le10^{12}g)}
 <2\cdot10^{-8}g,
\]
by Cauchy--Schwarz, \eqref{scs:epsbudgets} and the discrepancy
bound in Lemma~\ref{lem:cross}, which gives mass at most
\((1+G)10^{12}g+20g<2\cdot10^{12}g\) to this arc.
Noncrossings carry at most \(2sg\).
The intervals \([\ell_j,2\ell_j)\) of Theorem~\ref{scs:exchange}
cover \([10^{12}g,1/16)\). All remaining crossings are therefore
counted in \(\Xi\). Restoring the mass factor \(h_{\mathcal R}\)
and using \(G\ge(1-\epsilon)g\), we obtain
\[
 \Xi\ge h_{\mathcal R}
     (1-\epsilon-0.021-16s-2\cdot10^{-8}-2s)g>0.95g .
\]
On the other hand,
\[
 \Gamma^0(v_y>3/2)\le(2\epsilon+2s)g<g/1000.
\]
Indeed on the retained ranks, depth at least two costs at most
\(\epsilon g\). At depth one, \(v_y>3/2\) implies \(u_y>1/2\),
excluding a positive crossing. This costs at most \(2sg\).
Multiplying by \(h_{\mathcal R}\le1\) and adding at most
\(\epsilon g\) for discarded ranks gives the bound.
\end{proof}

\subsection{A uniform bound on \texorpdfstring{\(Q\)}{Q}}
Combining Proposition~\ref{scs:initial} with the estimate for
\(\lambda\) bounded away from zero gives the first of the two bounds
required in Section~\ref{sec:main}.

\begin{corollary}\label{decision:q}%
\leavevmode\pdfbookmark[3]{Corollary \getrefnumber{decision:q}}{nav.decision.q}%
Let \(\lowratio,N_0\) be as in Proposition~\ref{scs:initial}.
The integer
\[
 R_0=\max\{Y_{\lowratio}^{2000},Z_{\lowratio}^{24000},10^9N_0^2\}
\]
satisfies \(Q<R_0\) on \(\Ec\).
\end{corollary}
\begin{proof}
Indeed, in the case \(\lambda\ge\lowratio\) the assertion follows
from Proposition~\ref{un:positive}, whereas in the remaining case
we have \(\lambda<1\) and so \(\min(d,Q)=Q\), giving the result by
Lemma~\ref{scp:lengthlemma} and Proposition~\ref{scs:initial}.
\end{proof}

\section{Bounding the embedding dimension in terms of \texorpdfstring{\(Q\)}{Q}}\label{sec:count}
In order to conclude the proof of Theorem~\ref{un:main}, it remains
to show that, given an integer \(R\ge3\), we can bound \(d\) in terms
of \(R\) for every \(S\in\Ec\) satisfying \(Q\le R\). Assuming that \(d\)
is sufficiently large with respect to \(R\), we show that almost all
the words in \(I\) have the same rank and consist of distinct labels.
By deleting any one of these labels we get a parent of positive
depth, and so, recalling that \(L\) is the sum of the depths, it
suffices to show that the contribution of the parents is larger
than \(c/e\). The difficulty here is that different deletions can
give the same parent, and hence we need both a lower bound on the
number of distinct parents and an estimate of their depths.

In estimating the depths we make use of the following property of
the Ap\'ery diagram. Given a word in \(I\), the sum of the residues
of its labels, taken modulo \(m\), determines all the labels with
their multiplicities, and since \(I\) is a down-set the same holds
after removing any number of labels. In particular, if we order the
remaining labels in a prescribed manner, a single residue determines
the whole tuple and hence has the same entropy as this tuple. We use
this observation to bound the variation of the costs among
words whose phase is close to one.

\par\smallskip
\pdfbookmark[2]{Entropy as a count}{methods.entropy}%
Let \(X\) be a random variable taking finitely many values and put \(p_x=\PP[X=x]\).
Its \term{entropy} is
\[
             H(X)=-\sum_x p_x\log p_x,\qquad 0\log0=0 .
\]
In particular \(H(X)=\log k\) when \(X\) is uniform on \(k\) points.
The \term{conditional entropy} \(H(X\mid Y)\) is the average, with weights \(\PP[Y=y]\), of
the entropies of the conditional laws of \(X\) given \(Y=y\).

\begin{example}\label{ex:entropy}
Consider the uniform distribution on the five words of
Example~\ref{ex:apery}, so that \(H(X)=\log5\). Since the weight
determines the word, we have \(H(X\mid w(X))=0\), whereas given only
the rank we have a single possibility at rank zero and two equally
likely possibilities at each of the two positive ranks. Thus
\[
 H(X\mid n_X)=\frac15\log1+\frac25\log2+\frac25\log2
             =\frac45\log2 .
\]
\end{example}

Similarly, in our application a subword and its residue determine
one another, and so they have the same entropy. For the convenience
of the reader we recall the chain rule and the fact that conditioning
reduces entropy, together with two consequences which we use in the
proof. The first is the projection inequality of Loomis and Whitney
\cite{LW}, and the second bounds the increase in entropy upon adding
several summands to a given random variable. For more information
we refer the reader to \cite[Ch.~2]{CT}, \cite[Appendix~B]{Yadin}
and, regarding the entropy of sums, to \cite{Mad}.

\begin{lemma}\label{un:entropy}
For finite random variables,
\[
 H(X,Y)=H(Y)+H(X\mid Y),\qquad
 H(X\mid Y,Z)\le H(X\mid Y).
\]
A variable taking at most \(a\) values has entropy at most \(\log a\).
The following assertions hold.
\begin{enumerate}
\item If \(h\ge1\), \(A\) is a nonempty finite set of \(h\)-tuples and \(\pi_i\)
deletes coordinate \(i\), then
\begin{equation}\label{un:projection}
 |A|^{h-1}\le\prod_{i=1}^h|\pi_i A|.
\end{equation}
\item Let \(U,Y_1,\ldots,Y_k\) take values in a finite abelian group,
with \(U\) independent of the tuple \(Y=(Y_1,\ldots,Y_k)\).
The \(Y_j\) may depend on one another. Then
\begin{equation}\label{un:increment}
 H(U+\textstyle\sum_jY_j)-H(U)
 \le\sum_j[H(U+Y_j)-H(U)]+\sum_j H(Y_j)-H(Y).
\end{equation}
\end{enumerate}
\end{lemma}
\begin{proof}
Taking minus the logarithm on both sides of \(p(x,y)=p(y)p(x\mid y)\)
and averaging over the pairs of positive probability gives the
\term{chain rule}, whose conditional version follows by applying
the same equality on each conditioning event and averaging. Moreover,
since the law of \(X\) given \(Y\) is a mixture of the laws given \(Y,Z\),
the second inequality follows from the concavity of \(-p\log p\).
Finally, by Jensen's inequality we have
\(H(X)\le\log\sum_{x:p_x>0}p_x(1/p_x)\le\log a\).

For the first item, we choose a tuple uniformly in \(A\) and expand the entropy of
each projection by the chain rule in coordinate order. In the sum
each coordinate occurs \(h-1\) times, each time conditioned on at
most the preceding coordinates. Thus the sum is at least
\((h-1)\log|A|\) and at most \(\sum_i\log|\pi_i A|\).

For (2), put \(V=(Y_1,\ldots,Y_{j-1})\) and
\(S_j=U+Y_1+\cdots+Y_j\), with \(S_0=U\).
Knowing \(Y_j\), we can pass between \(S_j\) and \(S_{j-1}\).
Consequently
\[
 H(S_j)-H(S_{j-1})
 = H(Y_j\mid S_{j-1})-H(Y_j\mid S_j)
 \le H(Y_j)-H(Y_j\mid S_j,V).
\]
Given \(V\), observing \(S_j\) amounts to observing \(U+Y_j\).
The conditional chain rule and independence give
\[
 \begin{aligned}
 H(Y_j\mid S_j,V)
 &= H(Y_j\mid V)+H(U)-H(U+Y_j\mid V)\\
 &\ge H(Y_j\mid V)+H(U)-H(U+Y_j).
 \end{aligned}
\]
Sum in \(j\), using \(\sum_j H(Y_j\mid Y_1,\ldots,Y_{j-1})=H(Y)\).
\end{proof}

The following lemma is the part of the argument in which we use
the entropy of sums. To explain its meaning, consider two independent
\(h\)-tuples, where we replace any one of the last \(h-k+1\) entries of
the first tuple by any one of the first \(k\) entries of the second.
If the resulting sums take only a few values, then we can estimate
the conditional entropy of the first tuple in two different ways.
The point of the choice of \(h-k+1\) is that we use \(k\) entries of
the second tuple, whereas there are only \(k-1\) entries of the first
tuple which we leave untouched.

\begin{lemma}\label{lem:entropy-exchange}%
\leavevmode\pdfbookmark[2]{Lemma \getrefnumber{lem:entropy-exchange}}{nav.entropy.exchange}%
Let \(X=(\xi_1,\ldots,\xi_h)\) and \(Y=(\zeta_1,\ldots,\zeta_h)\)
be independent tuples in a finite abelian group, with at most \(d\)
possible values in each slot. Fix \(1\le k\le h\). Suppose that
\(\sum_l\xi_l\) determines \(X\) and that \(Z=\sum_{j\le k}\zeta_j\)
determines the first \(k\) entries of \(Y\). Put
\(A_i=\sum_{l\ne i}\xi_l\). If \(C,D\ge0\) satisfy
\[
 \begin{gathered}
 H(X),H(Y)\ge h\log d-C,\\
 H(A_i+\zeta_j)-H(A_i)\le D \qquad (j\le k\le i),
 \end{gathered}
\]
then, writing \(s=h-k+1\), we have
\[
                         \log d\le skD+(2s+1)C .
\]
\end{lemma}
\begin{proof}
The last \(h-k\) slots of \(Y\) contribute at most
\((h-k)\log d\) to its entropy. Hence
\[
 H(Z)=H(\zeta_1,\ldots,\zeta_k)\ge k\log d-C,\qquad
 \sum_{j\le k}H(\zeta_j)-H(Z)\le C .
\]
For \(i\ge k\), apply \eqref{un:increment} with \(U=A_i\). The
independence required there follows from the independence of \(X,Y\).
We obtain
\[
 H(A_i+Z)\le H(A_i)+kD+C\le(h-1)\log d+kD+C.
\]

Consider the single sum \(S'=\sum_l\xi_l+Z\). Given \(Z\), this sum
determines \(X\). Given \(X\), it determines \(Z\). In particular
\(H(S')\ge H(S'\mid Z)=H(X)\), and the chain rule gives
\[
 H(X\mid S')=H(X)+H(Z)-H(S')
          \ge (h+k)\log d-2C-H(S').
\]
For an upper bound we estimate the slots of \(X\) separately.
For \(i\ge k\) we have
\[
 \begin{aligned}
 H(\xi_i\mid S')
 &=H(\xi_i)+H(S'\mid\xi_i)-H(S')\\
 &\le\log d+H(A_i+Z)-H(S')\\
 &\le h\log d-H(S')+kD+C ,
 \end{aligned}
\]
where in the first inequality we subtract the known value of
\(\xi_i\) from \(S'\). Use \(\log d\) for each of the first \(k-1\)
slots. By the conditional chain rule,
\[
 H(X\mid S')\le(k-1)\log d+
       s\big(h\log d-H(S')+kD+C\big).
\]
Comparing the two bounds leaves
\[
 \log d\le(s-1)\big(h\log d-H(S')\big)+skD+(s+2)C .
\]
Since \(H(S')\ge H(X)\ge h\log d-C\), this proves the lemma.
\end{proof}

We now return to the study of the embedding dimension of \(S\). In
order to explain the quadratic exponent in \(D(R)\), note that in the
preceding lemma \(sk\) counts the possible pairs of slots and is at
most \((h+1)^2/4\). Moreover, in our application the loss \(C\) in
entropy is at most linear in a bound for the rank times the logarithm
of \(10^4(R+1)\), and the coefficient of \(C\) is again linear in the
rank. Since the mean rank may be much smaller than \(R\), we keep the
slightly better bound \(J\) in the statement of the theorem.

\begin{theorem}\label{thm:bounded}%
\leavevmode\pdfbookmark[2]{Theorem \getrefnumber{thm:bounded}}{nav.thm.bounded}%
Let \(S\in\Ec\) and \(Q\le R\) for an integer \(R\ge3\). Put
\(J=\min(R,\lceil2N\rceil)\). Then
\[
             d\le[10^4(R+1)]^{5(J+1)^2}\le D(R).
\]
\end{theorem}
\begin{proof}
Put
\[
\begin{gathered}
 A=10^4(R+1),\qquad \epsilon=\frac1{10^6R^2},\qquad p=\frac{\epsilon}{4R},\\
 s_0=2(J+1),\qquad c_*=(Rs_0)^{-J},
\end{gathered}
\]
and suppose, for a contradiction, that \(d>A^{5(J+1)^2}\).

Here \(\epsilon\) is chosen so that the errors of order
\(R^2\epsilon\) in Step~6 are small compared with the surplus
\(1/50\) obtained in Step~5. We
divide by \(4R\) to allow \(R\) exceptional sets of relative size
\(p\) in Step~4. The base \(A\) is convenient because
\[
 1/p=4\cdot10^6R^3<A^3,\qquad R/p<A^4,\qquad
 1/c_*=(Rs_0)^J\le A^{2J}.
\]

The idea of the proof is to find a large family \(\mathcal F\) of
words of the same rank and consider the contribution to \(L\) of the
parents which we obtain by deleting a label from these words. The
costs of the deleted labels give us a first lower bound, to which
we add the contribution coming from the fact that some extensions
of these parents do not belong to \(\mathcal F\). Together these two
estimates give \(dL>c\), contradicting our assumption.

\pdfbookmark[3]{A dominant rank}{nav.count.1}
\smallskip\noindent\emph{Step~1.}
By Markov's inequality at least half of the words have rank at most
\(2N\) and hence at most \(J\), so there exists some \(h\le J\) for which
\(|I_h|\ge m/s_0\). Note that \(h\ge1\), since \(m>d>A>s_0\) and
\(|I_0|=1\).

Given \(j\ge1\) with \(I_j\ne\varnothing\), consider its shadow
\(\partial I_j\) as in Lemma~\ref{scs:rank}. Writing each word of
\(I_j\) as a nondecreasing \(j\)-tuple of labels, we see that upon
deleting any fixed slot we get the nondecreasing tuple corresponding
to an element of \(\partial I_j\). Thus, by the projection inequality
\eqref{un:projection} and since each parent has positive depth, we get
\[
 |I_j|^{1-1/j}\le|\partial I_j|\le L\le c/e<Rm/d .
\]
For \(h\ge2\), substituting \(|I_h|\ge m/s_0\) and raising
to the power \(h\) gives
\[
 m\ge\frac{d^h}{R^h s_0^{h-1}}\ge c_*d^h .
\] For \(h=1\) use \(m>d\).
Also \(|I_h|\le d^h\), so \(m\le s_0d^h\). For \(j>h\) we obtain
\[
 \frac{|I_j|}{m}\le\frac Rd|I_j|^{1/j}
 \le Rs_0d^{h/j-1}\le Rs_0d^{-1/(J+1)} ,
\]
since \(1-h/j\ge1/(h+1)\ge1/(J+1)\).

\pdfbookmark[3]{Terminal words with distinct labels}{nav.count.2}
\smallskip\noindent\emph{Step~2.}
Denote by \(\mathcal F\) the family of terminal words of rank \(h\)
consisting of distinct labels, and write \(|\mathcal F|=(1-\eta)m\).
To estimate \(\eta\), note that there are at most \(2d^{h-1}\)
words of rank smaller than \(h\). Moreover, for \(h\ge2\), a word of
rank \(h\) with a repeated label is determined by its least repeated
label and the multiset which remains upon deleting two occurrences
of this label, and so there are at most \(d^{h-1}\) such words.
Since at most \(L\) words have positive depth, summing the estimate
of Step~1 over the higher ranks gives
\[
 \eta\le\frac{3}{c_*d}+R^2s_0d^{-1/(J+1)}+\frac Rd<\frac\epsilon3 .
\]
Indeed \(1/c_*\le A^{2J}\), \(d>A^{5(J+1)^2}\) and \(Rs_0\le A^2\).
The three terms are at most \(3A^{2J-5(J+1)^2}\),
\(A^{3-5(J+1)}\) and \(A^{1-5(J+1)^2}\), each less than
\(A^{-2}<\epsilon/9\).
In particular, \(1/m<1/d<\epsilon/3\), and we must have \(h\ge2\),
since otherwise the words of \(\mathcal F\) are unit vectors, giving
\(e>d\ge|\mathcal F|>3m/4\) in contradiction to \eqref{un:dense}.

For \(x\in\mathcal F\), list its label costs in increasing order,
\(t_{(1)}(x)<\cdots<t_{(h)}(x)\). In Steps~3, 4 and~6, slot \(k\) refers to this ordering by cost. Since \(p<1-\eta\), we may take \(a_k\) to be the \(\lceil pm\rceil\)-th
smallest value of \(t_{(k)}\) on \(\mathcal F\), counting repetitions.
Thus at least \(pm\) words have \(t_{(k)}\le a_k\), and fewer than
\(pm\) have \(t_{(k)}<a_k\).

\pdfbookmark[3]{Costs at phases near one}{nav.count.3}
\smallskip\noindent\emph{Step~3.}
We claim that for each \(k\), fewer than \(pm\) words \(x\in\mathcal F\)
satisfy both \(u_x>1-\epsilon\) and \(t_{(k)}(x)>a_k+2\epsilon\).
Otherwise the two families
\[
 \mathcal A=\{x\in\mathcal F:u_x>1-\epsilon,\ t_{(k)}(x)>a_k+2\epsilon\},
 \qquad
 \mathcal B=\{y\in\mathcal F:t_{(k)}(y)\le a_k\}
\]
each have at least \(pm\) members. Exchanging a large label of a word
in \(\mathcal A\) for a small label of a word in \(\mathcal B\) then
gives an element below \(c\). We show that the \(L\) possible values
leave too little room for the residues of the two families.

Choose \(X\in\mathcal A\) and \(Y\in\mathcal B\) independently and
uniformly. Write \(\xi_l,\zeta_l\) for the residues modulo
\(m\) of the generators in slot \(l\) of the two words. All sums of
these residues are taken in \(\mathbb Z/m\mathbb Z\).

We apply Lemma~\ref{lem:entropy-exchange} to the two residue tuples.
The residue of each generator determines its label. Moreover the
sum of the residues of any subword determines the subword, since
it still belongs to the diagram. As we order the slots
by cost, the subword determines the corresponding tuple in order.
In particular the two recovery assumptions in the lemma hold.
Identifying words with their ordered residue tuples gives
\[
 H(X),H(Y)\ge\log(pm)\ge h\log d-C,\qquad
 C=\log\frac1{pc_*}\le(2J+3)\log A .
\]
For \(A_i=\sum_{l\ne i}\xi_l\), the same observation gives
\[
 H(A_i)=H((\xi_l)_{l\ne i})\ge H(X)-\log d\ge\log(pm/d).
\]

For \(j\le k\le i\), denote by \(x'\) the vector obtained by replacing
the generator in slot \(i\) of \(X\) by the generator in slot \(j\)
of \(Y\). Although \(x'\) need not belong to the diagram, its weight
belongs to \(S\), and since \(X\) has depth zero we have
\[
 \frac{M-w(x')}{m}
 =u_X+t_{(i)}(X)-t_{(j)}(Y)
 >1-\epsilon+(a_k+2\epsilon)-a_k>1.
\]
Thus \(w(x')<M-m=c-1\), and the residue \(A_i+\zeta_j\) takes at
most \(L\) values, irrespective of whether it determines \(x'\). Since \(L<Rm/d\), we obtain
\[
 H(A_i+\zeta_j)-H(A_i)
 \le\log(Rm/d)-\log(pm/d)=\log(R/p).
\]
Lemma~\ref{lem:entropy-exchange}, with \(D=\log(R/p)\), now gives
\[
                  \log d\le sk\log(R/p)+(2s+1)C,
                  \qquad s=h-k+1 .
\]
Recall that \(R/p<A^4\) and \(C\le(2J+3)\log A\). Now
\(4sk\le(s+k)^2=(h+1)^2\le(J+1)^2\), and
\((2s+1)(2J+3)\le(2J+1)(2J+3)<4(J+1)^2\).
Thus \(\log d<5(J+1)^2\log A\), a contradiction.

\pdfbookmark[3]{The sum of the thresholds}{nav.count.4}
\smallskip\noindent\emph{Step~4.}
At least \(\epsilon m-1\) points of the phase grid exceed \(1-\epsilon\).
At least \((\epsilon-\eta)m-1\ge\epsilon m/3\) of the corresponding
words lie in \(\mathcal F\). By Step~3, at most \(hpm\le\epsilon m/4\)
of them violate \(t_{(k)}(x)\le a_k+2\epsilon\) in any slot. Choose
one of the remaining words. Since \(\sum_k t_{(k)}(x)=Q-u_x>Q-1\),
we have
\begin{equation}\label{eq:sum-ak}
\sum_{k=1}^ha_k\ge Q-1-2h\epsilon .
\end{equation}
Also, by the definition of \(a_k\), fewer than \(hpm\) words of \(\mathcal F\) have \(t_{(k)}(x)<a_k\) for some \(k\).

\pdfbookmark[3]{Counting distinct parents}{nav.count.5}
\smallskip\noindent\emph{Step~5.}
Let \(\partial\mathcal F\) be the set of all words obtained by deleting one label
from any member of \(\mathcal F\). Each child has \(h\) distinct
parents and each parent has at most \(d\) extensions. Write
\[
 d|\partial\mathcal F|=h|\mathcal F|(1+\gamma),\qquad \gamma\ge0 .
\]
Since \(h\ge2\) and the labels in each word of \(\mathcal F\) are
distinct, extending a parent by one of its own labels gives a word
outside \(\mathcal F\), and hence \(\gamma>0\). For our purpose we
need the stronger inequality \(h\gamma>1/50\). To see this we compare
the residues obtained from \(\mathcal F\) with those obtained by
choosing \(h\) labels independently.
Let \(\mathcal O\) be the set of all orderings of the words of
\(\mathcal F\). Then \(|\mathcal O|=h!|\mathcal F|\), and deleting
any fixed slot gives at most \((h-1)!|\partial\mathcal F|\) ordered tuples.
The projection bound \eqref{un:projection} gives
\[
 \Lambda:=\frac{h!|\mathcal F|}{d^h}
 \ge\left(\frac{h|\mathcal F|}{d|\partial\mathcal F|}\right)^h=(1+\gamma)^{-h}.
\]
Thus it suffices to bound \(\Lambda\) away from one.

Choose \(h\) independent uniform labels \(J_1,\ldots,J_h\). Their
tuple belongs to \(\mathcal O\) with probability \(\Lambda\).
Conditionally on this event the word is uniform on \(\mathcal F\),
and its cost is \(Q-u\) with \(u\) uniform on the phases of
\(\mathcal F\). Thus, conditional on membership in \(\mathcal O\),
\(Q-\sum_i t_{J_i}\) has distance \(\eta<10^{-4}\) from the
uniform phase grid, since only the fraction \(\eta\) of phases
is omitted. As \(h\ge2\), Lemma~\ref{prob:frequencies}(2) gives
\(\Lambda<49/50\). Consequently
\[
 h\gamma\ge h\log(1+\gamma)\ge-\log\Lambda\ge1-\Lambda>1/50 .
\]

\pdfbookmark[3]{Counting depth}{nav.count.6}
\smallskip\noindent\emph{Step~6.}
Assigning to each pair \((y,j)\) with \(y\in\partial\mathcal F\) and
\(1\le j\le d\) the weight \(D_y\), we get a total weight of
\(d\sum_{y\in\partial\mathcal F}D_y\le dL\). We estimate this sum from below by considering first the \(h|\mathcal F|\) pairs for
which \(x=y+\ee_j\in\mathcal F\) and then the remaining pairs.
For a pair of the first kind, if \(j\) occupies slot \(k\) of \(x\), then
\[
 D_y=\lfloor u_x+t_{(k)}(x)\rfloor
      \ge\lfloor u_x+a_k\rfloor
 \quad\text{whenever }t_{(k)}(x)\ge a_k.
\]
For each \(k\), the average of the last floor over the full phase grid is
\[
 \frac1m\sum_{r=0}^{m-1}\lfloor r/m+a_k\rfloor
 =a_k ,
\]
since \(ma_k\) is an integer and the remainders of \(r+ma_k\)
permute the grid indices. Each floor is at most \(R+1\), since
\(a_k\) is a generator cost and hence \(a_k\le Q\le R\). By Step~4, discarding words outside
\(\mathcal F\) and those with \(t_{(j)}<a_j\) for some \(j\) costs at most
\((R+1)(\eta+hp)\) in this average.

Exactly \(d|\partial\mathcal F|-h|\mathcal F|=h|\mathcal F|\gamma\)
pairs satisfy \(y+\ee_j\notin\mathcal F\). This count includes
extensions outside the diagram and legal extensions outside
\(\mathcal F\). It excludes all pairs in the preceding count, even
those discarded there. Each contributes at least one, since every
\(y\in\partial\mathcal F\) is a parent. Combining both counts with
\eqref{eq:sum-ak} gives
\[
 \frac{dL}m\ge Q-1-2h\epsilon
                -h(R+1)(\eta+hp)+h(1-\eta)\gamma .
\]
By Step~5 the last term exceeds \((1-\eta)/50\). Since \(h\le R\),
\(\epsilon=10^{-6}R^{-2}\), \(\eta,1/m\le\epsilon/3\) and
\(hp\le\epsilon/4\), we have
\[
 \begin{aligned}
 2h\epsilon+1/m+h(R+1)(\eta+hp)
 &\le \big(2R+1/3+7R(R+1)/12\big)\epsilon\\
 &<4R^2\epsilon<10^{-4}.
 \end{aligned}
\]
It follows that \(dL/m>Q-1+1/m=c/m\), contradicting \(eL\le c\).
\end{proof}

This gives the second estimate in Section~\ref{sec:reduction}.
Together with Corollary~\ref{decision:q} and
Proposition~\ref{decision:enumeration} it gives part~(1) of
Theorem~\ref{un:main}. Since parts~(2) and~(3) follow from the
arguments in Sections~\ref{sec:prelim} and~\ref{sec:four},
respectively, this completes the proof of the theorem.
\section{Quantitative bounds}\label{sec:quant}

In bounding \(m\) by \(U_R\) we count the possible factorizations
of the Ap\'ery elements of a given semigroup. In order to bound the
number of semigroups themselves, we now count the possible choices
of their minimal generators. With \(D(R)\) and \(U_R\) as in
\eqref{eq:stopping}, denote
\begin{equation}\label{eq:trials}
 H_R=\sum_{d=3}^{D(R)}
       \left(\binom{U_R}{d+1}-1\right)(R-1)^d
 \qquad (R\in\mathbb Z,\ R\ge3).
\end{equation}

\begin{proof}[Proof of Theorem~\ref{decision:absolute}]%
\leavevmode\pdfbookmark[2]{Proof of Theorem B}{nav.proofb}%
By Lemma~\ref{lem:axis-deficit} we have \(c\le M<m^3\). Given
\(R\ge3\), the remaining bounds on \(e,m,c\) for \(S\in\Ec\) with
\(Q(S)\le R\) follow from Theorem~\ref{thm:bounded},
\eqref{eq:countwords} and \eqref{eq:stop}. In order to count the
possible minimal systems of generators, recall that \(4\le e<m\)
by the definition of \(\Ec\), and fix \(d=e-1\).
Apart from \(m\), the generators are Ap\'ery elements,
so they lie strictly between \(m\) and \(Rm\). Their residues are
distinct and nonzero. Hence there are at most
\(\binom{m-1}{d}(R-1)^d\) possibilities, obtained by choosing the
residues and then the quotient of each generator on division by \(m\).
Since \(d+2\le m\le U_R\), Pascal's identity gives
\begin{equation}\label{eq:candidatecount}
 \sum_{m=d+2}^{U_R}\binom{m-1}{d}
 =\binom{U_R}{d+1}-1 .
\end{equation}
Here we use \(U_R\ge D(R)+2\), which follows from \(R\ge3\), and we
subtract the term corresponding to \(m=d+1\), as in this case \(e=m\).
Multiplying by \((R-1)^d\) and summing over \(3\le d\le D(R)\) gives
precisely the expression \(H_R\).

It remains to give an explicit numerical bound on the integer \(R_0\)
appearing in Corollary~\ref{decision:q}. Note that the largest
contribution to \(\log_2 R_0\) comes from raising \(1/\lowratio\)
successively to the powers \(400\) and \(24000\), whose product is
\(9\,600\,000<10^7\). This explains the passage from \(120\) to \(127\)
in the exponent. To include the remaining factors in the estimate, denote
\(B_0=10^{120}\) and \(P=2^{B_0}=\lowratio^{-1}\), and note
that since \(10<2^4\) we have
\[
 \highratio=10^{10^{30}}<2^{4\cdot10^{30}}<P/2 .
\]
In particular \(1+\highratio+P<2P\), and so, denoting
\(Y=Y_{\lowratio}\) and \(Z=Z_{\lowratio}\) and noting that the
expressions in the ceilings in Proposition~\ref{un:positive}
are already integers in this case, we get
\[
 \begin{aligned}
 P<Y&=10^6(1+\highratio+P)<2^{21}P,\\
 Y^{400}<Z&=Y+10^6Y^{400}<2^{21}Y^{400},
 \end{aligned}
\]
using \(2\cdot10^6<2^{21}\). Also
\(10^9N_0^2=10^{1009}<2^{4036}<P\). Therefore
\(R_0=Z^{24000}\). It follows that
\[
 \begin{aligned}
 \log_2 R_0
 &<24000\bigl(21+400(B_0+21)\bigr)\\
 &<24000\cdot401 B_0<10^7B_0=10^{127}.
 \end{aligned}
\]
Thus \(R_0<R_*\), and consequently \(Q<R_*\) on \(\Ec\).

\end{proof}

For completeness, we give numerical bounds on the conductor and on
the cardinality of \(\Ec\) which do not involve \(D(R)\) or \(H_R\).

\begin{corollary}\label{cor:absolute-numbers}
The conductors of the elements of \(\Ec\) and the cardinality of this
set satisfy
\[
 c(S)<2^{\,2^{\,10^{128}}}\quad(S\in\Ec),\qquad
 |\Ec|<2^{\,2^{\,2^{\,10^{128}}}}.
\]
\end{corollary}
\begin{proof}
By Theorem~\ref{decision:absolute} we have \(c(S)\le C_0\) for every \(S\in\Ec\).
In order to bound this integer, pad a sorted list of at most \(R-1\)
labels in \(\{1,\ldots,D(R)\}\) by zeros. This gives
\(U_R\le(D(R)+1)^{R-1}\). For \(R\ge32\) we have
\(10^4(R+1)\le2^R\), by induction starting at \(32\). Hence
\[
 \log_2((R-1)U_R)\le R+(R-1)(1+5R(R+1)^2)<R^5
 \qquad(R\ge64).
\]
Since \(R_*^5=2^{5\cdot10^{127}}<2^{10^{128}}\), this yields
\(C_0=(R_*-1)U_{R_*}<2^{\,2^{\,10^{128}}}\).

Finally, we can bound \(H_R\) directly by the binomial theorem.
Omitting the subtracted ones in its definition and completing the
sum, we get
\[
 (R-1)H_R\le\sum_{j=0}^{U_R}\binom{U_R}{j}(R-1)^j=R^{U_R}.
\]
Since \(R\le2^{R-1}\), we have \(H_R\le2^{(R-1)U_R}\).
Taking \(R=R_*\) and using the preceding estimate on the conductor gives
\[
 |\Ec|\le H_{R_*}
 \le2^{(R_*-1)U_{R_*}}
 <2^{\,2^{\,2^{\,10^{128}}}}.\qedhere
\]
\end{proof}

We conclude with the description of the algorithm based upon the
minimal generators. Given a choice of \(m\), residues \(J\) and
quotients \(k_r\), denote \(p_r=k_rm+r\). We compute the Ap\'ery set by means of the shortest path computation on the residue
classes (see \cite{BHNW}). More precisely, denote by \(V_l(j)\) the
smallest sum in residue \(j\) of at most \(l\) of the \(p_r\)'s, allowing
repetitions, where we only consider sums at most \(Rm\) and put
\(V_l(j)=\infty\) if no such sum exists. Starting with \(V_0(0)=0\) and
\(V_0(j)=\infty\) for \(j\ne0\), by removing the last summand we get
\begin{equation}\label{eq:residue-step}
 V_{l+1}(j)=\min\left\{V_l(j),\
       \min_{r\in J}\big(p_r+V_l((j-r)\bmod m)\big)\right\},
\end{equation}
where we replace every value larger than \(Rm\) by \(\infty\) and take
all entries on the right hand side from the same table. Since
\(p_r>m\), the table stabilizes by \(l=R-1\), and if all entries of
\(V=V_{R-1}\) are finite, they give us the Ap\'ery set. In particular,
as we explain below, they allow us to check both the minimality of
the generators and the sign of \(W\).

\Needspace{8\baselineskip}
\begin{example}\label{ex:residues}
Consider, for example, \(R=3\) and the choice \(m=5\), \(J=\{1,2,3\}\)
and \(k_1=k_2=k_3=1\), corresponding to \(P=\{5,6,7,8\}\). Writing
the entries in the order of the residues \(0,\ldots,4\), we get
\[
 (0,\infty,\infty,\infty,\infty)
 \ \longrightarrow\ (0,6,7,8,\infty)
 \ \longrightarrow\ (0,6,7,8,14).
\]
Here the last entry comes from \(6+8=7+7\), and since all the
generators are smaller than \(2m\) they are all minimal. Moreover,
the table gives \(c=14-5+1=10\) and \(L=10-(0+1+1+1+2)=5\), and so
the semigroup belongs to neither list, as \(4L>c\).
\end{example}

\begin{algorithm}{Enumeration by minimal generators}\label{alg:residues}%
\pdfbookmark[2]{Algorithm 2. Enumeration by minimal generators}{nav.residues}%
\algio{Input}{An integer \(R\ge3\).}
\algio{Output}{The members of \(\Ec_-\) and \(\Ec_0\) with \(Q\le R\),
represented by their minimal generating sets.}
\algstart
\aline{Start with two empty lists \(\mathcal L_-,\mathcal L_0\).}
\aline{\kw{For} \(m=5,\ldots,U_R\) and \(d=3,\ldots,\min(D(R),m-2)\) \kw{do}}
\aline[1.3]{\kw{For each} \(d\)-element set \(J\subseteq\{1,\ldots,m-1\}\) and each
\((k_r)_{r\in J}\in\{1,\ldots,R-1\}^J\) \kw{do}}
\aline[2.6]{Set \(p_r=k_rm+r\) for \(r\in J\) and \(P=\{m\}\cup\{p_r\colon r\in J\}\).}
\aline[2.6]{Compute \(V=V_{R-1}\) by \eqref{eq:residue-step}.}
\aline[2.6]{Skip this \(P\) if any entry of \(V\) is infinite.}
\aline[2.6]{Skip this \(P\) if there are \(a,p\in P\) with \(a<p\) and
\(p-a\ge V((p-a)\bmod m)\).}
\aline[2.6]{Compute \(c=\max_j V(j)-m+1\) and
\(L=c-\sum_{j=0}^{m-1}\lfloor V(j)/m\rfloor\).}
\aline[2.6]{\kw{If} \((d+1)L<c\), append \(P\) to \(\mathcal L_-\).
\kw{If} \((d+1)L=c\), append \(P\) to \(\mathcal L_0\).}
\aline{\kw{Return} \(\mathcal L_-\) and \(\mathcal L_0\).}
\end{algorithm}

\begin{proposition}\label{prop:residues}%
\leavevmode\pdfbookmark[2]{Proposition \getrefnumber{prop:residues}}{nav.tuplecount}%
Algorithm~\ref{alg:residues} returns the indicated lists without
repetitions, testing \(H_R\) tuples. For each given tuple the test
uses \(O(Rmd)\) arithmetic operations and comparisons on
integers of \(O(\log(Rm))\) bits, excluding computation of the
search limits and writing the output.
\end{proposition}
\begin{proof}
Equation~\eqref{eq:candidatecount} counts exactly the choices in the
two outer loops after multiplication by \((R-1)^d\) and summation
over \(d\). The proof of Theorem~\ref{decision:absolute} shows that
they include the generators of every \(S\in\Ec\) with \(Q\le R\).

By induction, \eqref{eq:residue-step} gives the smallest sum in
each residue subject to the indicated restrictions, since the summands
are positive and hence we can discard sums exceeding \(Rm\) at every
stage. As a least representative never needs \(m\) as a summand,
an infinite entry after the last round rules out a semigroup with
\(Q\le R\).

If all entries are finite, every residue occurs, so \(P\) generates
a numerical semigroup and \(V\) is its Ap\'ery table. In particular,
\(z\ge0\) belongs to the semigroup precisely when \(z\ge V(z\bmod m)\).
Thus the test on \(p-a\) rejects exactly the redundant generating sets.
Indeed, a factorization of \(p-a\) cannot involve \(p\), and conversely,
given an expression for \(p\) in the other generators, we can take
any one of its summands for \(a\).

Since \(M=\max_jV(j)\le Rm\) and \(\lfloor V(j)/m\rfloor\) counts
the gaps in residue \(j\), we get \(Q\le R\) and the stated formulas
for \(c\) and \(L\). Moreover, from the minimal generating set of
each semigroup in either list we recover \(m\) as its smallest member
and then \(J\) and the \(k_r\)'s by division by \(m\), which proves
that there are no repetitions.

Finally, each round uses \(O(d)\) operations per residue, and the
remaining tests take \(O(d^2+m)\) operations. Representing infinity
by a separate flag, the trial sums are at most \(2Rm\), the sum of
the gap counts is at most \(mR\), and the final product \((d+1)L\)
is at most \(Rm^2\), giving the asserted bound since \(d<m\).
\end{proof}

Thus taking \(R=R_0\), or simply \(R=R_*\), gives both complete
lists. In either algorithm we may also apply \eqref{fixed:axes} and
\eqref{fixed:size} once we know \(m\) and \(e\). If we only seek the
elements of \(\Ec_-\), by part~(3) of Theorem~\ref{un:main} we may start
Algorithm~\ref{alg:residues} at \(d=4\) and discard any choice
with fewer than five generators below \(c\) as soon as we know \(c\).
For \(\Ec_0\) we retain \(d=3\), where \eqref{eq:four-size} allows
us to restrict \(m\) to at most \(76\,683\,146\).

Even for fixed \(R\), the bound on \(Q\) restricts the quotients
of the generators upon division by \(m\) while leaving a large
number of choices for their residues. It is thus natural to ask
whether one can bound directly the number of possible sets of
residues for the semigroups in \(\Ec\).

\renewcommand{\bibliofont}{\small}

\end{document}